\documentclass[a4paper, 11pt, twoside]{amsart} 
\usepackage[T1]{fontenc}
\usepackage[utf8]{inputenc}
\usepackage{textcomp}
\usepackage[english]{babel}
\usepackage{amsmath}
\usepackage{amssymb}
\usepackage{braket}
\usepackage{amsthm}
\usepackage{xfrac}
\usepackage{verbatim}
\usepackage{mathtools}
\usepackage{dsfont}
\usepackage{mathabx}
\usepackage{bigints}
\usepackage{enumitem}
\usepackage{graphicx}
\usepackage{multicol}
\usepackage{yfonts}

\usepackage[a4paper,left=2.5cm,right=2.5cm]{geometry}
\usepackage{pgfplots}
\pgfplotsset{compat=1.18}

\usepackage{bm}

\DeclareMathOperator\supp{supp}

\usepackage{hyperref}

\numberwithin{equation}{section}

\makeatletter
\newcommand{\myitem}[1]{%
	\item[#1]\protected@edef\@currentlabel{#1}%
}
\makeatother

\theoremstyle{plain}

\newtheorem{thm}{Theorem}[section]

\newtheorem{prop}[thm]{Proposition}

\newtheorem{cor}[thm]{Corollary}

\newtheorem{lem}[thm]{Lemma}
\newcommand{\loc}{\mathrm{loc}}

\theoremstyle{definition}

\newtheorem{remark}[thm]{Remark}

\newtheorem{defin}[thm]{Definition}

\newcommand{\abs}[1]{\left|#1\right|}
\newtheorem*{theorem*}{Teorema di struttura 1}
\newtheorem*{theorem**}{Teorema di struttura 2}
\newtheorem*{theorem***}{Teorema di struttura 3}
\newtheorem*{theorem****}{Theorem (Kato-Nelson-Faris)}
\newtheorem*{theorem*****}{Theorem (Kato-Nelson-Faris)}
\DeclareMathOperator{\sgn}{sgn}
\DeclareMathOperator{\Ran}{Ran}

\DeclareMathOperator{\re}{Re}
\usepackage{url} 

\title{Kato potentials and Schrödinger operators on Lie groups}
\author{Anna Mc Court}

\address{Università degli Studi di Genova\\
	Dipartimento di Matematica\\
	Via Dodecaneso 35\\
	16146 Genova, Italy}

\email{anna.mccourt@edu.unige.it}
\begin{document}

	\begin{abstract}
		We introduce and study Kato classes of positive order on a connected Lie group, generalizing   characterizations classical in the Euclidean setting. We also relate  Kato  potentials   to   those  small with respect to the fractional sub-Laplacian, for instance  satisfying  Trudinger's subordination property.  Within this framework, we  extend Kato's well-known theorem on selfadjointness of the associated Schrödinger operator.  For the proofs, we introduce suitable families of cut-off functions.
	\end{abstract}
	\maketitle
	
	\tableofcontents
	\section{Introduction}
	Motivated by its relevance in mathematical physics, the
	subject of selfadjointness of Schrödinger operators has been extensively studied. The problem concerns finding sufficient conditions on potentials  which uniquely determine a domain of selfadjointness for the associated Schrödinger operator. In this respect,  in the Euclidean setting,  classical results  were obtained  by Kato  \cite{KatoNF:tesi}, Nelson  \cite{KNelsonF:tesi}, Faris  \cite{KNFaris:tesi} and Simon  \cite{Simon:tesi}  for potentials  either belonging to  appropriate   $L^p+L^\infty$  spaces or  locally square integrable and bounded from below.  In his widely acknowledged work~\cite{Kato:tesi}, Kato  considered  suitable potentials, which do not  necessarily satisfy global   integrability conditions    and  are  allowed to be unbounded from below. Today, these potentials are known as Kato potentials or potentials in the Kato class and have  received a lot of attention, proving to be   suitable for the analysis of different problems of the associated Schrödinger operator. In  \cite{BrownianMotionAizenmanSimon}, Aizenman and Simon derived  characterizations of the Kato class, through which they studied  Harnack inequalities, while Simon  described  properties of the generated semigroup in  \cite{SimonSchrodSemigr}. More recently,  Davies and Hinz  \cite{KatoClassDaviesHinz} and  Yao and Zheng  \cite{HigherOrderKclassZhengYao}  have introduced higher order Kato classes,  and specifically in \cite{HigherOrderKclassZhengYao} the authors obtain   characterizations in line with \cite{BrownianMotionAizenmanSimon}.

	The problem of selfadjointness of Schrödinger operators has also been widely studied  on  manifolds  \cite{ManifoldsDonnellyGarofalo, Shubin, GuneysuSelfadj}  and  appropriate extensions  of  the Kato class  have appeared, see   in particular   \cite{ManifoldsBravMilatShub, GuneysuHeatK} and the very recent \cite{ NewArxivRef}.  Moreover, on the Euclidean space  endowed with a sub-Riemannian structure,  Harnack's inequality for the Schrödinger operator associated to a potential in the Kato class has been considered  \cite{GarofaloPotentials}.
	
	In this work, we delve into these subjects in the setting of a connected Lie group $\mathcal{G}$. We   define   Kato classes of positive order on $\mathcal{G}$, extending \cite{Kato:tesi, HigherOrderKclassZhengYao, KatoClassDaviesHinz} and we also introduce Schechter and Trudinger classes,  inspired by \cite{Spectra:tesi}, \cite{Stummel} and \cite{Trudinger, MazyaVerb}. Through relations  to  Schechter classes, we are able to extend to $\mathcal{G}$ the classical characterizations of (higher order) Kato classes on $ \mathbb{R}^d$ in \cite{BrownianMotionAizenmanSimon} and  \cite{HigherOrderKclassZhengYao}. Motivated by  \cite{BrownianMotionAizenmanSimon} and \cite{KatoClassDaviesHinz}, we prove that potentials in the Trudinger class   belong to the Kato class and we also show that an appropriate  converse of this statement holds.  Further, we    refine  and  extend  to $\mathcal{G}$  an  an inequality by Schechter \cite[Theorem 7.3]{Spectra:tesi}, main tool used in \cite{Kato:tesi} to prove that   a potential in the (original) Kato class  is form bounded, with relative bound zero, with respect to the  Laplacian. In this context, we extend Kato's theorem \cite{Kato:tesi} to $\mathcal{G}$, proving  selfadjointness of the Schrödinger operator associated to a potential made up of the sum of a contribution $q_1$,  satisfying an appropriate unboundedness  from below condition, and a contribution  $q_2$, in the Kato class. In a way that reflects the geometry of the group, we are able to relax the assumptions on the dependence of the local $L^2$-norm of $q_2$ on the radius, allowing exponential growth rather than requiring it to be at most polynomial.
	\subsection{Setting and notation}Let $\mathcal{G}$ be a    Lie group of dimension $n \in \mathbb{N}$ with identity $e$. Throughout, we  assume $\mathcal{G}$ to be connected. Fix  a left Haar measure $ \lambda$ on $\mathcal{G}$ and denote by $\delta$ the associated modular function. We consider $\mathcal{G}$ endowed with a $\lambda$-absolutely continuous measure determined as follows.  We say  $\chi $  is a character on  $\mathcal{G}$ if it is a smooth group homomorphism from $\mathcal{G}$ to $(0, \infty)$. Then
	\begin{align*}
		d\mu_\chi = \chi d\lambda
	\end{align*}
	defines a measure on $\mathcal{G}$ as desired.     Notice that, if $\chi$ is a character on  $\mathcal{G}$, so is $\chi^\alpha$ for every $\alpha \in \mathbb{R}$, and if $\chi_1$ and $ \chi_2$ are characters on  $\mathcal{G}$, so is  $\chi_1 \chi_2$. Thus, for instance, $\mu_\chi = \lambda$ if $\chi \equiv 1$ while $\mu_\chi$ is a right Haar measure if we take $\chi = \delta^{-1}$.     For $p \in [1, \infty)$, we  define $L^p(\mu_\chi) = L^p(\mathcal{G},\mu_\chi)$ and if $f \in L^p(\mu_\chi)$ we denote by $\lVert f \rVert_{p,\chi}$ the associated $L^p$-norm.
	When $\chi \equiv 1$, we use the notation  $L^p(\lambda)$ and write $\lVert f \rVert_p$ for the norm of $f \in L^p(\lambda)$. Further, with  $L^p_{\loc}$ we indicate the space of (equivalence classes of) complexvalued  functions $f$ on $\mathcal{G}$  for which $|f|^p$ is integrable on every compact set of $\mathcal{G}$.  We denote by $L^\infty$  the space of (equivalence classes of)  measurable functions which are $\mu_\chi$-essentially bounded and by $\lVert \cdot \rVert_\infty$ the usual norm. We do not stress the dependence on $\chi$ since the $L^\infty$-space in question is independent of the character. Finally,  we write $\langle \cdot, \cdot \rangle_\chi$ for the scalar product of $L^2(\mu_\chi)$.

	Suppose $\textbf{X} = \set{ X_1, \dots, X_\ell}$   forms a Hörmander basis of left-invariant vector fields on  $\mathcal{G}$,  where $\ell \in \mathbb{N}$ and $\ell \leq n$, and define
	the sub-Laplacian    \begin{align}\label{definition of Deltachi}
		\Delta_\chi = -    \sum_{j=1}^{\ell} (X_j^2 + c_jX_j), \qquad c_j := X_j (\chi\delta) (e) \quad \forall j \in \set{1,\dots, \ell}.
	\end{align}
	The measure space $(\mathcal{G},\mu_\chi)$ with the second order differential operator defined in \eqref{definition of Deltachi} is the natural generalization to a  Lie group of $\mathbb{R}^d$ with Lebesgue measure and  Laplacian, as we now explain (see  \cite[Proposition 3.1]{LaplacianWithDrift}).     We have that $\Delta_\chi$ is symmetric  on  the space $C^\infty_c(\mathcal{G})$ of smooth functions with compact support  on $\mathcal{G}$ as an operator on $L^2(\mu_\chi)$. Moreover,  this property is satisfied by a sub-Laplacian  with drift on $\mathcal{G}$ endowed with a positive measure only if,  for some character $\chi$, the measure is $\mu_\chi$ and the operator is as in \eqref{definition of Deltachi}. We also have that  $\Delta_\chi$ is nonnegative and essentially selfadjoint on $C^\infty_c(\mathcal{G})$ and the domain of the selfadjoint closure of $\Delta_\chi$ is $L^2_2(\mu_\chi)$, the Sobolev space defined in \cite{TB:Sobolev Embeddings}.
	
	The Hörmander basis \textbf{X} on $\mathcal{G}$   determines a left-invariant Carnot--Carathéodory distance $d$ on  $\mathcal{G}$, which induces the manifold topology  (see e.~g.~\cite{Montgomery}). We set $|x| := d(x,e)$ for $x \in \mathcal{G}$. Given $r>0$, we denote by $B_r$ the ball of radius $r$ centered at $e$ with respect to $d$ so that, for $x \in \mathcal{G}$, $xB_r$ is the ball of radius $r$ centered at $x$.
	Let $V(r)$ be the volume of $B_r$  with respect to $\lambda$. It is known  \cite{Polynomial growth, Varopoulos} that the relation between metric and measure is as follows. There exist $C, d ,D >0$ such that
	\begin{align}\label{local volume growth}
		C^{-1}    r^d \leq V(r) \leq C  r^d, \quad \forall  r \in (0,1]
	\end{align}
	and
	\begin{align}\label{global volume growth}
		V(r) \leq C e^{Dr}, \quad  \forall r \geq 1,
	\end{align}
	where $d$ is called local dimension of $\mathcal{G}$. The number $d$ depends on the Hörmander basis $\textbf{X}$, while $D$ does not and $D \geq d \geq n$.
	
	\subsection*{Discussion of main results} We  call potential   a realvalued $\lambda$-locally integrable function on  $\mathcal{G}$. As mentioned above,  pursuing  selfadjointness of the Schrödinger operator leads to studying potentials in the Kato class. In $\mathbb{R}^d$,   this  class is defined in terms of the Bessel kernel associated to the Laplacian (see \cite[Section 1.2.2]{GrafakosM:tesi}), which motivates us to give Definition \ref{Definition of Kato class} as follows. First of all, let $s  >0$ and consider
	\begin{equation*} 
		\omega_s(x) :=
		\begin{cases*}
			|x|^{s-d} & if $s<d$ \\
		[	\log(1/|x|)  ]^+ &  if $s=d$\\
			1 & if $s>d$
		\end{cases*} , \qquad \forall x \in \mathcal{G} \setminus \set{e},
	\end{equation*}
	which is a function in $L^1_{\loc}$,  representing the behavior on $B_1$ of the Bessel kernels $G_{s,\chi}^c$ ($c>0$) associated to $\Delta_\chi$ (see \eqref{definition of Bessel kernels} and Proposition \ref{BoundsAboveBelowG} later). Whenever it makes sense,   we define the convolution of functions $f$
	and $g$  on $\mathcal{G}$ as
	\begin{align*}
		f*g(x) = \int_\mathcal{G} f(y)g(y^{-1}x)\,d\lambda(y), \quad \forall x \in \mathcal{G}.
	\end{align*}
	\begin{defin}\label{Definition of Kato class}
		A measurable function $V$ on $\mathcal{G}$ is said to belong to the \textit{Kato class}  $\mathcal{K}_s$ if
		\begin{align*}
			\lim_{r \to 0^+}    \sup_{x \in \mathcal{G}}\hspace{1mm} [    \abs{V} * (\omega_s \mathds{1}_{B_r}  )](x) = 0, \quad \text{for }0< s \leq  d,
		\end{align*}
		and
		\begin{align}\label{KatoConditionslargerthand}
			\sup_{x \in \mathcal{G}}\hspace{1mm} [    \abs{V} * (\omega_s \mathds{1}_{B_1}  )](x)< \infty \text{ or equivalently } \sup_{x \in \mathcal{G}} \int_{x B_1} |V| d \lambda < \infty,
		\end{align}
		for $s >d$.
		If $V \in \mathcal{K}_s$ for some $s >0$, 	we    say that $V$ is a \textit{Kato potential} of order $s$.
	\end{defin}
	If $\mathcal{G }= \mathbb{R}^d$, Definition \ref{Definition of Kato class} generalizes existing definitions. Specifically,  $\mathcal{K}_2$ is the class studied in \cite{BrownianMotionAizenmanSimon} and in \cite{SimonSchrodSemigr}, which differs from the original Kato class of \cite{Kato:tesi} only when $d=1$, in which case  condition \eqref{KatoConditionslargerthand} is weaker. Further, for $s \in (0,d)$  and $s >0$, $\mathcal{K}_s$ are the classes defined in \cite{KatoClassDaviesHinz} and  \cite{HigherOrderKclassZhengYao} respectively. 
	
	Observe that  Coulomb potentials ($d=3$) belong to  $\mathcal{K}_2$  and, more generally, $-|\cdot|^{-\alpha} \in \mathcal{K}_s$, if $\alpha < \min (s,d)$.
	\bigskip
	
	Our first main result is  Theorem \ref{KnownKatoCharThm} below, which is proved  in Section \ref{Section Kato, Schechter, Trudinger} and naturally extends to $\mathcal{G}$ the characterizations first obtained in \cite{BrownianMotionAizenmanSimon}  for $s=2$ via Brownian motion and path integral techniques (see also \cite[Proposition A.2.3]{SimonSchrodSemigr}), and later generalized to $s>0$ in \cite[Section 2]{HigherOrderKclassZhengYao} through properties of the Fourier transform of finite Borel measures.  For the character $\chi$,  denote by $\lVert T \rVert_{p \to p,\chi}$ and by $\lVert T \rVert_{\infty \to \infty
	}$ the norms of   operators $T$ bounded on $L^p(\mu_\chi)$ for $p \in [1,\infty)$ and on $L^\infty$ respectively.
	\begin{thm}\label{KnownKatoCharThm}
		Let     $s >0$. Given   a measurable function $V$ on  $\mathcal{G}$,  the following are equivalent.
		\normalfont{
			\begin{enumerate}
				\item \label{Item 1 K}$V \in \mathcal{K}_{s}$;
				\item \label{Item 2 K}$\lim_{c \to +\infty } \lVert (\Delta_\chi  + cI)^{-s/2} \abs{V} \rVert_{\infty} = 0 $;
				\item \label{Item 3 K}$\lim_{c \to +\infty } \lVert (\Delta_\chi + cI)^{-s/2} V \rVert_{\infty \to \infty} = 0 $;
				\item \label{Item 4 K} $\lim_{c \to +\infty } \lVert V(\Delta_\chi + cI)^{-s/2}  \rVert_{1 \to 1,\chi} = 0 $;
				\item \label{Item 5 K}For every $\epsilon \in (0, \infty)$ there exists $C_\epsilon \in (0, \infty)$ such that
				\begin{align*}
					\lVert V \psi \rVert_{1,\chi} \leq \epsilon \lVert \Delta_\chi^{s/2} \psi \rVert_{1,\chi} + C_\epsilon \lVert \psi \rVert_{1,\chi},
				\end{align*}
				for all $\psi \in \set{ \phi \in L^1(\mu_\chi) \colon \Delta_\chi^{s/2}\phi \in L^1(\mu_\chi)}$.
		\end{enumerate}}
	\end{thm}
	In the above statement, we use the notation
	\begin{align*}
		((\Delta_\chi + cI)^{-s/2} V) (f) := (\Delta_\chi + cI)^{-s/2} (Vf), \quad \forall f \in L^\infty
	\end{align*}
	and
	\begin{align*}
		V    (\Delta_\chi + cI)^{-s/2} (f) := V[(\Delta_\chi  + cI)^{-s/2} f], \quad \forall f \in  L^1(\mu_\chi).
	\end{align*}
	Other than relying on the auxiliary Schechter class (see Definition \ref{Definition Schechter class}),     the proof of Theorem \ref{KnownKatoCharThm} makes use of  bounds on the Bessel kernels $G_{s,\chi}^c$ (Propositions \ref{BoundsAboveBelowG} and \ref{BoundsOnDerivativesLandRofG}), on functional calculus for closed operators \cite{Komatsu} and on properties of the semigroup generated by $\Delta_\chi$, described in Section \ref{Subsection kernels related to subLaplacian}.
	
	In Section \ref{Section Kato, Schechter, Trudinger} we  also  relate Kato potentials to potentials which are form bounded with respect to the fractional sub-Laplacian, firstly showing that Trudinger potentials are in the Kato class of same order (see   Definition \ref{Definition Trudinger class} and  Proposition  \ref{Proposition Trudinger implies Kato}).	As mentioned above,  a significant result in this theory is  Theorem \ref{MainTheoremBessel}, an extension  to $\mathcal{G}$ of   an   inequality  by Schechter  on $\mathbb{R}^d$ \cite[Theorem 7.3]{Spectra:tesi}, by which (the square   of) a potential in the Schechter class is form bounded with respect to the fractional sub-Laplacian.    Versions of such an inequality have also been used in other settings, e.~g.~on $\mathbb{R}^d$ endowed with Lebesgue measure and sub-Laplacian with no drift  \cite[Lemma 3.1]{GarofaloPotentials} and  on
	Riemannian manifolds  \cite{GuneysuFormBounded}.   In \cite{Spectra:tesi}, Schechter makes strong use of the   Fourier transform and of Plancherel's theorem, while here we make up for the absence of these tools through a careful integration by parts method based on Lemmata \ref{MovingDiffInConv} and \ref{LemMovimentoProdScal}. In the proof, we separately treat  the singularity  of the Bessel kernel at $e$,   by truncating it with an appropriate  family of localized cut-off functions introduced in Definition \ref{Defin smooth loc cut-off f}. These arguments allow us  to obtain a more precise estimate than \cite{Spectra:tesi}. Subsequently, in Lemma \ref{Lem Kato potentials are form bounded} we prove that a Kato potential is form bounded with relative bound zero with respect to  the fractional sub-Laplacian and  end the section   with Theorem \ref{Consequences of key estimate},  which completes  the   relation between Kato and  Trudinger classes:  a Kato  potential is in the Trudinger class of strictly higher order.
	\bigskip
	
	Let us now turn to selfadjointness results for Schrödinger   operators.     If  $V$ is a potential,  we   define the associated Schrödinger operator on $L^2(\mu_\chi)$ as
	\begin{align}\label{definition of Schrod oper}
		\mathcal{    L}_\chi = \Delta_\chi + V,
	\end{align}
	where $\Delta_\chi$ is taken in the distributional sense and we still denote by $V$  the  multiplication operator determined by  $V$. Since by Lemma \ref{Lem Kato potentials are form bounded} a  potential in $\mathcal{K}_2$ has quadratic form bound zero with respect to $\Delta_\chi$, by    \cite[Theorem X.17]{vonNeumann:tesi}    the associated  Schrödinger   operator can be defined  as selfadjoint  on some domain in $L^2(\mu_\chi)$. Our second main result is Theorem \ref{New Katothm For qstar General}, proved in Section  \ref{Section second extension of Kato thm}, which is a selfadjointness result for the Schrödinger operator extending \cite{Kato:tesi} and \cite{Kato2}. To the best of our knowledge, in the setting of Lie groups, the only result available in this direction is in \cite{Schrödinger operators on Lie groups with purely discrete spectrum}, where however the potentials considered are bounded from below and locally square integrable. Such potentials satisfy the assumptions of our Theorem \ref{New Katothm For qstar General}, which reads as follows.
	\begin{thm}\label{New Katothm For qstar General}
		Assume $V$ is  such that $ V = q_1 + q_2$, where
		\begin{itemize}
			\myitem{$\mathrm{(K1)}$}\label{General q* condition} $q_1 \in L^1_{\loc}$ and
			\begin{align*}
			 q_1 (x)\geq -q^*(|x|), \quad \forall x \in \mathcal{G}\setminus \set{e},
			\end{align*}   for   a positive function   $q^*$,  defined on    $[0, \infty)$, monotone non-decreasing and such that $q^*(r) = O(r^2)$ for $ r \to \infty;$
			\myitem{$\mathrm{(K2)}$}\label{condition2} $q_2 \in L^2_{\loc} \cap \mathcal{K}_2$ and there exist $K,s >0$ such that
			\begin{align}\label{condition2.1}
				\int_{B_R} \abs{q_2}^2\,d\lambda \leq K^2e^{2sR}, \quad  R \geq 1.
			\end{align}
		\end{itemize}
		Then $\mathcal{L_\chi}$ is selfadjoint on
		its maximal domain    \begin{align}\label{definition of Dchi}
			\mathcal{D_\chi} := \set{u \in L^2(\mu_\chi) \colon \mathcal{L_\chi} u \in L^2(\mu_\chi)\text{ and }Vu \in L^1_{\loc}}
		\end{align}
		and
		\begin{align*}
			\mathcal{D}_\chi \subset    L^2_1(\mu_\chi) \cap \mathcal{D}((q_1 + q^*)^{1/2}),
		\end{align*}
		where $\mathcal{D}((q_1 + q^*)^{1/2})$ denotes the domain of the selfadjoint multiplication operator $(q_1 + q^*)^{1/2}$ on $L^2(\mu_\chi)$ and $L^2_1(\mu_\chi) $ is the first order Sobolev space on $L^2(\mu_\chi) $ associated to $\Delta_\chi$, defined in \eqref{Def of Sob spaces}.
		
		Condition \ref{condition2} can be replaced by:
		\begin{itemize}
			\myitem{$\mathrm{(K2')}$}\label{condition2'} Supposing $d \geq 5 $, take $q_2 \in L^{d/2}(\lambda).$\end{itemize}
	\end{thm}
	The assumptions of Theorem \ref{New Katothm For qstar General} differ  substantially from the corresponding in \cite{Kato2} and \cite{Kato:tesi} only in condition \eqref{condition2.1}, which is  weaker   and  more natural in the setting of a general Lie group, considering  the volume growth \eqref{global volume growth}. As done in \cite{Kato2, Kato:tesi},  to prove  Theorem \ref{New Katothm For qstar General}, we firstly treat   the case of   $q^*$   constant (Theorem \ref{teoKato}) and then   use it    to obtain Theorem \ref{New Katothm For qstar General}. For the proof of Theorem \ref{teoKato}, which occupies Section \ref{Section first extension of Kato theorem}, we 	need theory of sesquilinear forms \cite[Chapter VI]{KatoLI:tesi},  Lemma \ref{Lem Kato potentials are form bounded},  Kato's distributional inequality and the Sobolev embeddings   \cite{TB:Sobolev Embeddings}.  As a consequence of Theorem \ref{teoKato}, we  also obtain   an extension to $\mathcal{G}$ of essential selfadjointness results in \cite{KatoNF:tesi, KNelsonF:tesi, KNFaris:tesi, Simon:tesi}, stated in Theorem \ref{KatoNelsonFaris thm}.   The strategy used to refine Theorem \ref{teoKato} and derive Theorem  \ref{New Katothm For qstar General}  consists of a limiting argument, by which  we approximate $\mathcal{L}_\chi$  via   Schrödinger   operators $\mathcal{L}^{(n)}_\chi   $ ($n \in \mathbb{N}$) satisfying the assumptions of Theorem \ref{teoKato}. This step requires the introduction of   another    family of cut-off functions  (see Definition \ref{defin regular exhaustion couple}).

	It is noteworthy that,      while  the properties satisfied by the potentials we consider  do not show dependence on the character  $\chi$,  our main theorems  hold for every character. This reflects the local property of Kato classes.
	
	Finally, in light of this work,  we believe that it would be interesting to approach   topics as  semigroup properties of (higher order) Schrödinger operators associated to potentials in  Kato classes, Harnack's inequality and characterizations for  potentials only depending on the distance from the identity, see \cite[Theorem 4.11]{BrownianMotionAizenmanSimon}. These will be the object of further investigations.

	\subsection*{Structure of this work}
	\begin{itemize}
		\item Section \ref{Section Preliminaries} is devoted to preliminary results. Firstly, we study Hölder and Young inequalities and give  a covering lemma. Then, we introduce  differential operators of interest to us and start laying the ground for the integration by parts technique used in the proof of Theorem \ref{MainTheoremBessel}. We also  recall  properties  of the semigroup generated by the sub-Laplacian and derive  bounds on  heat and Bessel kernels.
		\item Section \ref{Section smooth cut-off functions}: We define  two families of cut-off functions. The first is localized and is used  to truncate the Bessel kernels in the proof of Theorem \ref{MainTheoremBessel}. The second is made up of functions with increasingly large supports and is needed to prove Theorem \ref{New Katothm For qstar General}.
		\item Section \ref{Section Kato, Schechter, Trudinger}: Here, we analyze  Kato classes, related to Schechter and Trudinger classes. In Subsection \ref{Subsection Kato and Schechter}, we study properties of Kato and Schechter classes and prove  Theorem \ref{KnownKatoCharThm}. In Subsection \ref{Small potentials wrt sub-Lapl}, we define Trudinger potentials  and prove Proposition  \ref{Proposition Trudinger implies Kato}, by which a potential in the Trudinger class is in the Kato class. To obtain this, we also show that the Sobolev norms of the heat kernel for small times are bounded by appropriate powers of the time variable (see Corollary \ref{Bound via powers of t of Sobolev norm of pt}). Finally, in Subsection \ref{SectionKeyEstimate}, we prove Theorem \ref{MainTheoremBessel}, Lemma \ref{Lem Kato potentials are form bounded} and   as a consequence Theorem \ref{Consequences of key estimate}.
		\item Section \ref{Section first extension of Kato theorem} is dedicated to the proof of  Theorem \ref{teoKato}.
		\item Section \ref{Estimates for  q1 bounded from below}: We prove estimates which hold under the assumptions of Theorem \ref{teoKato} and are used to prove Theorem \ref{New Katothm For qstar General}.
		\item Section \ref{Section second extension of Kato thm} contains the proof of Theorem \ref{New Katothm For qstar General}.
	\end{itemize}
	
	\section{Preliminaries}\label{Section Preliminaries}
	Before coming to our first statements, let us fix some more notation used throughout this work. From this point forward, given two nonnegative functions $f$ and $g$, we  write $
	f \lesssim g$
	if there exists a constant $C >0$  such that $f \leq Cg$. We also use the notation $f \lesssim_{\alpha_1, \dots, \alpha_k } g$  to emphasize the dependence of the constant on  parameters $\alpha_1, \dots, \alpha_k$,  for  $k \in \mathbb{N}$. Similarly, by $
	f \simeq_{\alpha_1, \dots, \alpha_k} g $ we 
	mean that $ f \lesssim_{\alpha_1, \dots, \alpha_k} g$ and $g \lesssim_{\alpha_1, \dots, \alpha_k} f$ and, along the same lines, we  indicate with      $C_{\alpha_1,\dots ,\alpha_k}$ (or   $K_{\alpha_1,\dots,\alpha_k}$)   constants depending on the parameters $\alpha_1,\dots,\alpha_k$.
	
	For $p \in [1,\infty]$, we denote by $L^{p, \infty}(\lambda)$ the weak $L^p$-space on $(\mathcal{G},\lambda)$ and by $\lVert f \rVert_{p, \infty}$ the quasi-norm of $f \in L^{p, \infty}(\lambda)$. Specifically, for $p < \infty$, a measurable function $f$ on $\mathcal{G}$ is said to belong to $L^{p, \infty}(\lambda)$ if
	\begin{align}\label{weak Lp norm def}
		\inf \left\{C>0 \colon \lambda (\set{x \in \mathcal{G} \colon \abs{f(x)}> \alpha})\leq \frac{C^p}{\alpha^p} \quad\forall \alpha >0\right\}
	\end{align}
	is finite and in this case we denote \eqref{weak Lp norm def} by $    \lVert f \rVert_{p, \infty}$. On the other hand, by definition,  $
	L^{\infty, \infty}(\lambda)$ coincides with $ L^\infty$ as a normed space.  
	
	For a function $f$ on $\mathcal{G}$ let  $f^\vee$ be the function defined by $    f^\vee (x) = f (x^{-1}) $ for every $ x \in \mathcal{G}$.

	In anticipation of Proposition \ref{Prop Holder Young}, which contains Hölder and Young inequalities, observe that, if $r >0$, the closure $\overline{B_r}$ is compact, so  $\mathcal{G}$ is a $\sigma-$compact space.
	\begin{prop}\label{Prop Holder Young} \normalfont{ The following hold. \begin{enumerate}    [label=(\roman*)]
				\item \label{first item YoungHolder} Consider $q,p,s \in \mathbb{R}$ satisfying
				\begin{align*}
					1\leq q \leq \infty, \quad 1 \leq p\leq  s \leq  \infty, \quad 1 + \frac{1}{s} =\frac{1}{p}+ \frac{1}{q}.
				\end{align*}
				If $f \in L^q(\lambda)$ and $g, g^\vee \in L^p(\lambda)$, then  $f*g \in L^{s}(\lambda)$ and
				\begin{align} \label{Young's inequ Llambda}
					\lVert f*g \rVert_s \leq \lVert f \rVert_q \lVert g \rVert_p^{p/s} \lVert g^\vee \rVert_p^{(s-p)/s}.
				\end{align}
				Assuming 	  that $q,p < \infty$ and  $s>1$,  		if $f \in L^{q}(\lambda)$ and $g, g^\vee \in L^{p, \infty}(\lambda)$, then  $f*g \in L^{s,\infty}(\lambda)$ and
				\begin{align}\label{Thm Young's inequality for weak type spaces}
					\lVert f * g \rVert_{s, \infty} \leq C_{p,q,s} \lVert f \rVert_q \lVert g \rVert_{p,\infty}^{p/s} \lVert g^\vee \rVert_{p,\infty}^{(s-p)/s}.
				\end{align}
				\item \label{HolderYoung}    Let $p,p',q \in \mathbb{R}$ be such that
				\begin{align*}
					2< p < \infty, \quad \frac{1}{p} + \frac{1}{p'} = 1, \quad p' < q < p.
				\end{align*}
				Then, if $h \in L^{p, \infty}(\lambda)$, $g, g^\vee \in L^{p', \infty}(\lambda)$ and $f \in L^q(\lambda)$,  $h(f*g) \in L^q(\lambda)$ with
				\begin{align*}
					\lVert h(f*g) \rVert_{q} \leq C_{p,q} \lVert h \rVert_{p,\infty} \lVert f \rVert_{q} \lVert g \rVert_{p', \infty}^{\frac{p-q}{q(p-1)}} \lVert g^\vee \rVert_{p', \infty}^{\frac{p(q-1)}{q(p-1)}}.
				\end{align*}
			\end{enumerate}
		}
	\end{prop}
	\begin{proof}
		Relation \eqref{Young's inequ Llambda}, also found in \cite[eq. (2.2)]{BPVNonlinearAnal},  can be obtained as \cite[Corollary (20.14) and Theorems (20.16) and (20.18)]{HewittRoss}. Similarly, \eqref{Thm Young's inequality for weak type spaces} follows by arguing as  in \cite[Theorem 1.2.13]{GrafakosC:tesi}. 
		
		Let $p, p', q$ and $h,g,f$ be as in item \ref{HolderYoung}. 	By \eqref{Thm Young's inequality for weak type spaces}, since $ q< p$, we have that $f*g$ exists $\lambda$-a.~e.~as well as $h(f*g)$.  Consider $q_1, q_2 \in \mathbb{R}$ such that
		$$p' < q_1 < q < q_2 < p.$$
		Since the map $u \mapsto h(u*g)$ is a linear operator defined on $L^{q_1}(\lambda) + L^{q_2}(\lambda) $ taking values in the space of measurable functions on  $\mathcal{G}$, by interpolation, it suffices to show that, for $i \in \set{1,2} $, if $f \in L^{q_i}(\lambda)$,
		\begin{align} \label{weakHolder+weakYoung}
			\lVert h(f*g) \rVert_{q_i, \infty} \leq C_{p,q_i} \lVert h \rVert_{p,\infty} \lVert f \rVert_{q_i} \lVert g \rVert_{p', \infty}^{\frac{p'}{s_i}} \lVert g^\vee \rVert_{p', \infty}^{\frac{s_i - p'}{s_i}},
		\end{align}
		where, for $i \in \set{1,2}$, $s_i \in \mathbb{R}$ and satisfies
		\begin{align}\label{relation_s_i}
			\frac{1}{q_i} =\frac{1}{p} + \frac{1}{s_i}.
		\end{align}
		Fix $ i \in \set{1,2}$ and $f \in L^{q_i}(\lambda)$. By Hölder's inequality for weak type spaces,
		\begin{align*}
			\lVert h(f*g) \rVert_{q_i, \infty} \lesssim \lVert h \rVert_{p, \infty} \lVert f* g \rVert_{s_i, \infty},
		\end{align*}
		where $s_i$ is as in \eqref{relation_s_i}. 
		To obtain our conclusion, we want to apply  \eqref{Thm Young's inequality for weak type spaces} to the second norm on the right. Note that, since $ p' < q_i < p$, we have $1 < s_i < \infty$. Also,
		\begin{align*}
			1 + \frac{1}{s_i} =\frac{1}{p'} + \frac{1}{q_i}.
		\end{align*}
		Considering the assumptions on $p'$, we have that $f$ and $g$ satisfy the hypotheses of item \ref{first item YoungHolder}, where the index $p'$ plays the role of $p$ and, specifically by \eqref{Thm Young's inequality for weak type spaces},
		\begin{align*}
			\lVert f*g \rVert_{s_i, \infty} \leq C_{s_i,q_i,p'} \lVert f \rVert_{q_i} \lVert g \rVert_{p', \infty}^{\frac{p'}{s_i}} \lVert g^\vee \rVert_{p', \infty}^{\frac{s_i - p'}{s_i}},
		\end{align*}
		which implies \eqref{weakHolder+weakYoung} and ends the proof.
	\end{proof}
	\begin{remark}\label{Remark decomposition of function in Lp}
		Let $p \in [1, \infty]$ and suppose $f \in L^p(\mu_\chi)$. For every  $\alpha >0$, the functions $f_1 = f \mathds{1}_{\set{x \in \mathcal{G} \colon |f(x)| \leq \alpha}}$ and $f_2 = f \mathds{1}_{\set{x \in \mathcal{G} \colon |f(x)| > \alpha}}$ are such that $f = f_1 + f_2$,   $f_1 \in L^\infty$ and $f_2 \in L^p(\mu_\chi)$, with $\lVert f_2 \rVert_{p,\chi} \to 0$ as $\alpha \to+ \infty$.
	\end{remark}
	The following lemma gives a geometric property of a Lie group $\mathcal{G}$ that we  will strongly make use of throughout this work. In particular, we will later need to cover an  arbitrarily large ball in $\mathcal{G}$ with a certain number of small balls.
	
	\begin{lem}\label{pallecubi}
		Suppose $ R,r \in \mathbb{R}$, with $ r < R $ and $0 < r \leq 1$. Then, there exists a covering of $B_R$ made up of (at most)
		\begin{equation}\label{SRr}
			S_{R,r} =
			\begin{cases*} C_\mathcal{G}r^{-d}e^{D(R+r)} & if $R+r > 1$\\
				C_\mathcal{G}(\frac{R+r}{r})^d & if $R+r \leq 1$.
			\end{cases*}
		\end{equation}
		balls of radius $r$, where $C_\mathcal{G}$ is a constant only depending on $\mathcal{G}$.     Moreover, $B_R$ contains the disjoint union of the same number of balls of radius $r/2$.
	\end{lem}
	Note that, for fixed $r$, $S_{R,r}$ depends on the dimensions of  $\mathcal{G}$, both local and at infinity, and exponentially on $R$ for large $R$.
	\begin{proof}
		Take $R$ and $r$ as in the assumptions and notice that $B_r$ is a subset of $\mathcal{G}$ with nonvoid interior and compact closure. Also, $\overline{B}_{r/2}$ is a compact neighborhood of $e$ in $\mathcal{G}$ such that $B_{r/2} B_{r/2}^{-1} = B_{r/2}^2 \subset    B_r$. Then, by \cite[Lemma 1]{CoveringLemma:NewKato} and its proof,
		$$ B_R \subset    \bigcup_{x \in X} xB_r,$$
		where $X$ is a maximal subset of $\mathcal{G}$ such that the sets $xB_{r/2} $, $x \in X$, are pairwise disjoint and intersect $B_R$. Since this implies that $x \in \overline{B}_{R+r/2}$ for every $x \in X$,
		$$ \bigcup_{x \in X} xB_{r/2}\subset    B_{R+r},$$
		where the union is disjoint. Observe that, since $B_{R+r}$ is compact, the cardinality $|X|$ of $X$ is finite. We then have
		$$ \lambda\left(\bigcup_{x \in X} xB_{r/2}\right) = \sum_{x \in X} \lambda(xB_{r/2}) = |X| V(r/2)\leq V(R+r),$$
		where we have used that $\lambda$ is left invariant. By \eqref{local volume growth}, it follows that, if $R+r \leq 1$,    \begin{align*}
			|X| \leq C (r/2)^{-d}(R+r)^d,
		\end{align*}
		while  \eqref{global volume growth} implies that, if $R+r > 1$,
		\begin{align*}
			|X| \leq C (r/2)^{-d}e^{D(R+r)},
		\end{align*}
		where $C>0$ does not depend on $r$ nor on $R$.
	\end{proof}
	
	\begin{remark}\label{Remark on Covering of translated ball}
		Consider $y \in \mathcal{G}$ and take $R, r \in \mathbb{R}$ as in Lemma \ref{pallecubi}. Then,  $yB_R$ admits a covering with the same properties as $B_R$. In fact, it is sufficient to consider left translations by $y$ of the covering of $B_R$. Similarly, $yB_R$ contains the same number of disjoint balls of radius $r/2$.
	\end{remark}
	\subsection{Differential operators}    	From this point forward, we  indicate with $C^\infty$  the space of smooth functions on $\mathcal{G}$   and  with $C^\infty_c \subset   C^\infty$  the space of smooth functions with compact support. We also  write  $\mathcal{    D}'$ for the space of distributions on $\mathcal{G}$.

	Let $\bm{\ell}$ denote the set $\set{1,\dots,\ell}$. Then  $\bm{\ell}^m$ is the set of multiindices of length $m$,  for $m \in \mathbb{N}$. If $J= (j_1, \dots, j_m) \in \bm{\ell}^m$, we denote by $X_J$ the left-invariant differential operator
	\begin{align*}
		X_{j_1}\cdots X_{j_m}.
	\end{align*}
	For every $j \in \bm{\ell}$, we indicate with $X_j^R$ the unique right invariant vector field on $\mathcal{G}$ which coincides with $X_j$ at $e$. As before, if $J =(j_1,\dots,j_m)\in \bm{\ell}^m$, $X_J^R$ is the right invariant differential operator obtained from $X_J$ by replacing every $X_j$ in $X_J$ with the corresponding $X_j^R$:
	\begin{align*}
		X_J^R = X_{j_1}^R \cdots X_{j_m}^R.
	\end{align*}
	Given a multiindex $J$, we will sometimes denote by $|J|$ its length. Suppose that $k \in \mathbb{N}$, consider $J_i$  multiindices of length $m_i \in \mathbb{N}$ for every $i \in \set{1,\dots,k}$ and set $m = \max\set{m_1,\dots,m_k}$.
	We call \textit{left-invariant operator of order    {\rm(}at most\,{\rm)} $m$} an $\mathbb{R}$--linear combination of the differential operators $X_{J_i}$.
	Similarly, a \textit{right-invariant operator of order  {\rm(}at most\,{\rm)} $m$} is an $\mathbb{R}$--linear combination of the operators $X_{J_i}^R$.   We will use the following without further comment:  if $m \in \mathbb{N}$, $J \in \bm{\ell}^m$ and $f,g \in C^\infty_c$, then
	\begin{align*}
		X_J(f*g) = f* (X_Jg) \qquad X_J^R(f*g) = (X_J^Rf) *g.
	\end{align*}
	
	Now, fix a character $\chi$.  For every  $p \in [1,\infty)$,  we have that $
	C^\infty_c \subset   L^p(\mu_\chi)$
	and the inclusion is dense. Moreover, $C^\infty_c \subset L^\infty$. For $f,g \in C^\infty_c$,
	\begin{align*}
		\chi(f*g) = (\chi f) * (\chi g).
	\end{align*}
	Given a left( or right)-invariant  operator $D$,  we denote by $D^\flat$ the left( or right)-invariant  operator of same order as $D$ defined by $ $
	\begin{align}\label{TildeOperator}
		D^\flat f :=  \chi^{-1} D(\chi f), \quad \forall f \in C^\infty,
	\end{align}
	that is
	\begin{align*}
		D(\chi f) = \chi D^\flat f,  \quad \forall f \in C^\infty.
	\end{align*}
	Notice that, if $D_1$ and $D_2$ are differential operators and $\alpha, \beta \in \mathbb{R}$, then  $
	(\alpha D_1 + \beta D_2)^\flat = \alpha D_1^\flat + \beta D_2^\flat.$
	
	Lemma \ref{Lem 4 conditions left and right vect fields} below can be easily proved   by induction and its proof is omitted.
	\begin{lem}\label{Lem 4 conditions left and right vect fields}
		The following hold.
		\normalfont{
			\begin{enumerate}
				\item\label{Bemolle of single vect field} $ \forall j \in \bm{\ell}$,     $X_j^\flat = X_j + (X_j \chi) (e)$ and $(X_j^R)^\flat = X_j^R + (X_j \chi) (e)$;
				\item\label{equTildeOfOpIsOpOfTilde} $\forall m \in \mathbb{N} \setminus\set{0}$ and  $\forall (j_1,\dots,j_m) \in \bm{\ell}^m$,
				\begin{align*}
					(    X_{j_1}\cdots X_{j_m})^\flat = X_{j_1}^\flat\cdots X_{j_m}^\flat
				\end{align*}
				and
				\begin{align*}
					(    X_{j_1}^R\cdots X_{j_m}^R)^\flat = (X_{j_1}^R)^\flat\cdots (X_{j_m}^R)^\flat;
				\end{align*}
				\item\label{LeftDiffOfInverse}  $\forall m \in \mathbb{N} \setminus \set{0}$ and $\forall J \in\bm{\ell}^m$
				\begin{align*}
					(X_Jf)^\vee = (-1)^m X_J^R (f ^\vee), \quad \forall f\in C^\infty;
				\end{align*}
				\item\label{InverseLeftTranslates} $\forall m \in \mathbb{N}\setminus \set{0}$, $\forall (j_1,\dots,j_m) \in \bm{\ell}^m$ and $\forall c_1, \dots, c_m \in \mathbb{R}$,
				\begin{align*}
					[    (X_{j_1} + c_1) \dots (X_{j_m} + c_m) f ]^\vee = (-1)^m (X_{j_1}^R - c_1) \dots (X_{j_m}^R - c_m) (f^\vee), \quad \forall f \in C^\infty.
				\end{align*}
		\end{enumerate}}
	\end{lem}
	Take $k \in \mathbb{N}$ and, for every $i \in \set{1,\dots, k}$, consider $a_i \in \mathbb{R}$  and a multiindex $J_i$ of length $m_i$.  By linearity and by item \eqref{LeftDiffOfInverse} in Lemma \ref{Lem 4 conditions left and right vect fields}, the left-invariant operator $D := \sum_{i=1}^{k} a_i X_{J_i}$ satisfies
	\begin{align*}
		(Df)^\vee = \sum_{i=1}^{k} a_i (X_{J_i}f)^\vee = \sum_{i=1}^{k} a_i (-1)^{m_i} X_{J_i}^R(f^\vee ),\quad \forall f \in C^\infty.    \end{align*}
	We define
	\begin{align}\label{DefofDRviaD}
		D^R =\sum_{i=1}^{k} a_i (-1)^{m_i} X_{J_i}^R,
	\end{align}
	so that for $f \in C^\infty$
	\begin{align*}
		(    Df)^\vee = D^R(f^\vee).
	\end{align*}
	We will need Lemmata \ref{MovingDiffInConv} and \ref{LemMovimentoProdScal} below  for the integration by parts method in Proposition \ref{CENTRALPROP}, through which we will obtain Theorem \ref{MainTheoremBessel}. For $x \in \mathcal{G}$, we denote by $L_x$ the left translation by $x$, meaning that, for every function $f$ on  $\mathcal{G}$, $L_xf$ is the function on $\mathcal{G}$ defined by $ L_xf(y) = f(xy)$ for every $y \in \mathcal{G}$.
	\begin{lem}\label{MovingDiffInConv}
		Let $f,g \in C^\infty_c$ and suppose $m \in \mathbb{N} $ and $J\in \bm{\ell}^m$. Then, if $X_J = X_{j_1} \cdots X_{j_m}$,
		\begin{align}\label{Movement of Left Diff in Convolution from left to right}
			(X_Jf) * g = f * [(X_{j_m}^R - d_{j_m}) \cdots (X_{j_1}^R - d_{j_1})g]
		\end{align}
		and
		\begin{align*}
			f* (X_J^Rg) = [(X_{j_m} + d_{j_m})\cdots(X_{j_1} + d_{j_1})f] * g,
		\end{align*}
		where $d_{j} =( X_j\delta)(e)$ for $j \in \bm{\ell}$.
	\end{lem}
	\begin{proof} By symmetry, it is sufficient to prove that \eqref{Movement of Left Diff in Convolution from left to right} holds.
		If $j \in \bm{\ell}$, the formal  adjoint of $X_j$ on $L^2(\lambda)$ is $$-(X_j + d_j).$$ Then,  the formal adjoint of $X_J$ on $L^2(\lambda)$, which we denote by $X_J^{*,\lambda}$, is $$(-1)^m(X_{j_m} + d_{j_m}) \cdots (X_{j_1} + d_{j_1}).$$  Notice that $X_J$ and $X_J^{*,\lambda}$ are well defined on $C^\infty_c$.    Assume $f,g$ and $J$ to be as above and let $x \in \mathcal{G}$.    Then
		\begin{align*}
			(X_Jf ) * g(x) &= \int_\mathcal{G} X_Jf(y) L_{x^{-1}}(g^\vee)(y)\,d\lambda(y) = \int_\mathcal{G} f(y)X_J^{*,\lambda}L_{x^{-1}}(g^\vee) (y) \,d\lambda(y).
		\end{align*}
		Since $X_J^{*,\lambda}$ is made up of left-invariant vector fields,
		\begin{align*}
			(       X_Jf )* g(x) &= \int_\mathcal{G} f(y)X_J^{*,\lambda}(g^\vee) (x^{-1}y) \,d\lambda(y)\\
			&= \int_\mathcal{G} f(y)[X_J^{*,\lambda}(g^\vee)]^\vee (y^{-1}x) \,d\lambda(y)\\
			&=  \int_\mathcal{G} f(y) [(X_{j_m}^R - d_{j_m}) \cdots (X_{j_1}^R - d_{j_1})g ](y^{-1}x) \,d\lambda(y)\\
			&= f*[(X_{j_m}^R - d_{j_m}) \cdots (X_{j_1}^R - d_{j_1})g] (x),
		\end{align*}
		also by item  \eqref{InverseLeftTranslates} in Lemma \ref{Lem 4 conditions left and right vect fields}.
	\end{proof}
	\begin{lem}\label{LemMovimentoProdScal}
		Suppose $f,h, g\in C^\infty_c$ and  that $g^\vee = \chi g$. Then, for every $m \in \mathbb{N}$ and for any multiindex $J \in \bm{\ell}^m$,
		\begin{align*}
			\langle f *X_Jg, h \rangle_\chi = (-1)^m \langle f , h *(X_J^R)^\flat \overline{g} \rangle_\chi
		\end{align*}
		and
		\begin{align}\label{Integration by parts right in scalar product}
			\langle f* X_J^R g, h\rangle_\chi =  (-1)^m    \langle f, h* X_J^\flat \overline{g}\rangle_\chi.
		\end{align}
		In particular, if $g$ is realvalued,
		\begin{align}\label{MovementOfGScalProduct}
			\langle f *g, h \rangle_\chi =     \langle f,  h *g\rangle_\chi.
		\end{align}
	\end{lem}
	\begin{proof}
		Let $f,h$ and $g$ be as in the assumptions and let $J \in \bm{\ell}^m$ for some $m \in \mathbb{N}$. Then, by Fubini's theorem,
		\begin{align*}
			\langle f *X_Jg, h \rangle_\chi &= \int_\mathcal{G}( f *X_Jg)(y) \overline{h}(y) \chi(y) \,d\lambda(y) \\
			&= \int_\mathcal{G} \int_\mathcal{G} f(z) X_Jg(z^{-1}y) \,d\lambda(z) \overline{h}(y) \chi(y) \,d\lambda(y) \\
			&= \int_\mathcal{G} f(z) \int_\mathcal{G}  (X_Jg)^\vee(y^{-1}z)  \overline{h}(y) \chi(y) \,d\lambda(y) \,d\lambda(z).
		\end{align*}
		By item \eqref{LeftDiffOfInverse} in Lemma \ref{Lem 4 conditions left and right vect fields} and since $g^\vee = \chi g$,
		\begin{align*}
			(X_Jg)^\vee = (-1)^m X_J^R (g^\vee) = (-1)^m X_J^R ( \chi g ) =(-1)^m \chi ((X_J^R)^\flat g ).
		\end{align*}
		Then
		\begin{align*}
			\langle f *X_Jg, h \rangle_\chi &= \int_\mathcal{G} f(z) \int_\mathcal{G}  (-1)^m (X_J^R)^\flat g(y^{-1}z) \chi(y^{-1}) \chi (z) \overline{h}(y) \chi(y) \,d\lambda(y) \,d\lambda(z) \\
			&=\int_\mathcal{G} f(z) \int_\mathcal{G}  (-1)^m (X_J^R)^\flat g(y^{-1}z) \overline{h}(y) \,d\lambda(y) \chi (z)\,d\lambda(z)\\
			& = (-1)^m \langle f, h * (X_J^R)^\flat \overline{g} \rangle_\chi.
		\end{align*}
		Through similar arguments, \eqref{Integration by parts right in scalar product}  follows too.
	\end{proof}
	\subsection{Kernels related to the sub-Laplacian}\label{Subsection kernels related to subLaplacian}
	As mentioned in the introduction, $\Delta_\chi$ is nonnegative and essentially selfadjoint on $C^\infty_c$ as an operator on $L^2(\mu_\chi)$. If we still denote by $\Delta_\chi$ the unique selfadjoint extension, by functional calculus it generates a strong contraction semigroup $(e^{-t \Delta_\chi})_{t \in( 0, \infty)}$ on $L^2(\mu_\chi)$. By Schwartz's theorem (see \cite[Chapter 5]{Hormander:tesi}), for every $t >0$, there exists an integral kernel $P_t^\chi$, i.~e.~a distribution on $\mathcal{G}\times \mathcal{G}$ satisfying
	\begin{align}\label{expression integral kernel of semigroup}
		e^{-t\Delta_\chi} f(x) = \int_\mathcal{G} P_t^\chi(x,y) f(y)  \,d\mu_\chi(y), \qquad \forall f \in L^2(\mu_\chi), \quad \forall x \in \mathcal{G}.
	\end{align}
	Since $\Delta_\chi$ is left-invariant, it admits a right convolution kernel, the heat kernel $p_t^\chi$ associated to $\Delta_\chi$, such that
	\begin{align}\label{expression convolution kernel of semigroup}
		e^{-t\Delta_\chi} f(x) = f * p_t^\chi (x) = \int_\mathcal{G} f(y) p_t^\chi(y^{-1}x)\,d\lambda(y),\qquad \forall f \in L^2(\mu_\chi), \quad \forall x \in \mathcal{G}.
	\end{align}
	Hörmander's theorem in \cite{HormanderHypoell} implies that $\Delta_\chi$  is  hypoelliptic and so  $p_t^\chi$  is smooth on the open set $(0, \infty) \times \mathcal{G}$.
	Comparing \eqref{expression integral kernel of semigroup} and \eqref{expression convolution kernel of semigroup}, it follows that $P_t^\chi$ and $p_t^\chi$ are related by
	\begin{align}\label{Relation between Integral and convolution kernel}
		P_t^\chi (x,y) \chi(y) = p_t^\chi(y^{-1}x), \quad \forall x, y \in \mathcal{G},
	\end{align}
	which implies that  $P_t^\chi$ is smooth on $(0, \infty) \times \mathcal{G} \times \mathcal{G}$.      Since $\Delta_\chi$ is selfadjoint, the kernel $P_t^\chi$ is symmetric, whence by \eqref{Relation between Integral and convolution kernel}
	\begin{align}\label{InversionPt}
		(p_t^\chi)^\vee  (x) =\chi(x) p_t^\chi(x),\quad \forall x \in \mathcal{G}.
	\end{align}
	The semigroup $(e^{-t \Delta_\chi})_{t \in( 0, \infty)}$ on $L^2(\mu_\chi)$ extends to a contraction semigroup on $L^p(\mu_\chi)$ for every $p \in [1, \infty)$ by \cite[Proposition 3.1(ii)]{LaplacianWithDrift}, with infinitesimal generator we still denote by $\Delta_\chi$. Then, by the Hille--Yosida Theorem, $\Delta_\chi$ is densely defined, closed, with resolvent set containing  $( -\infty, 0)$ and, for all $p \in [1, \infty)$,
	\begin{align}\label{Bounded resolvent lambda ineq}
		\lVert c I (\Delta_\chi +c I  )^{-1} \lVert_{p \to p,\chi} \leq 1, \quad \forall c>0.
	\end{align}
	
	In \cite[Section 3]{TB:Sobolev Embeddings},  $L^p$-Sobolev spaces on $\mathcal{G}$ for $p \in (1, \infty)$ are defined as follows.   For $s \geq 0$ the $L^p$-Sobolev space $L^p_s(\mu_\chi) \subset   L^p(\mu_\chi)$ of order $s$ is
	\begin{align}\label{Def of Sob spaces}
		L^p_s(\mu_\chi) :=    \set{f \in L^p(\mu_\chi) \colon \Delta_\chi^{s/2}f \in L^p(\mu_\chi)},
	\end{align}
	where the fractional powers of the closed operator $\Delta_\chi$ are defined as in \cite[Section 4]{Komatsu}. The Sobolev norm of $f \in L^p_s(\mu_\chi)$ is defined to be
	\begin{align*}
		\lVert f \rVert_{L^p_s(\mu_\chi)} =     \lVert f \rVert_{p, \chi} +  \lVert \Delta_\chi ^{s/2} f \rVert_{p, \chi}.
	\end{align*}
	The domain of selfadjointness of $\Delta_\chi$ is $L^2_2(\mu_\chi
	)$. According to the previously introduced notations, if $ \chi \equiv 1$,  we denote by $L^p_s(\lambda)$ the  $L^p$-Sobolev space of order $s$ and by $\lVert f \rVert_{L^p_s(\lambda)}$ the norm of $f \in L^p_s(\lambda)$.

	Unlike what is done in \cite{TB:Sobolev Embeddings}, here we express    the measure on $\mathcal{G}$  in terms of a left rather than a right Haar measure. This is also motivated by the fact that $\lambda$ is most suitable for \cite[Theorem 1.1]{TB:Sobolev Embeddings},  which we   use to prove Theorem \ref{teoKato}, specifically in Proposition \ref{EstimateBesselForqconstant}. As a consequence,   the kernels  we denote by $P_t^\chi$ and $p_t^\chi$  correspond to $P_t^{\chi\delta}$ and $p_t^{\chi \delta}$   in \cite{TB:Sobolev Embeddings}.

	Before giving estimates for $p_t^\chi$, which will be  very useful, we recall  \cite[Proposition 5.7 (ii)]{LaplacianWithDrift}, by which, for every character $\eta$, there exists  $\Gamma>0$ such that
	\begin{align}\label{Prop on exponential bound of character}
		e^{-\Gamma \abs{x}}    \lesssim \eta (x) \leq e^{\Gamma \abs{x}}, \quad \forall x \in \mathcal{G}.
	\end{align}
	\begin{lem}\label{Bounds on ptchi}
		Let $m \in \mathbb{N}$ and $J \in  \bm{\ell}^m$.      There exist $ \omega, b, c_1,c_2>0$ such that, for every $x \in \mathcal{G}$ and $t >0$,
		\begin{enumerate}
			\myitem{$\mathrm{(p 1)}$}  \label{Bounds on left deriv of pt} $    \abs{
				X_J p_t^\chi
				(x)    } \lesssim (\chi \delta)^{-1/2} (x) t^{-(d+m)/2} e^{\omega t} e^{-b \abs{x}^2/t};$
			\myitem{$\mathrm{(p2)}$} \label{Bounds on right deriv of pt}    $\abs{
				X_J^R p_t^\chi
				(x)    } \lesssim  (\chi \delta^{-1})^{-1/2} (x) t^{-(d+m)/2} e^{\omega t} e^{-b \abs{x}^2/t};$
		\end{enumerate}
		while, for $x \in \mathcal{G}$ and $t \in (0,1]$,
		\begin{enumerate}
			\myitem{$\mathrm{(p3)}$} \label{Small time left derivative bounds} $    \abs{
				X_J p_t^\chi
				(x)    } \lesssim  t^{-(d+m)/2}  e^{-b \abs{x}^2/t}$ and $\abs{
				X_J^R p_t^\chi
				(x)    }  \lesssim  t^{-(d+m)/2}  e^{-b \abs{x}^2/t};$
			\myitem{$\mathrm{(p4)}$} \label{Lemma pt estimates}    $C_\chi^{-1}t^{-d/2} e^{-c_1\abs{x}^2/t}    \leq     p_t^\chi (x) \leq C_\chi t^{-d/2} e^{-c_2\abs{x}^2/t}.$
		\end{enumerate}
	\end{lem}
	\begin{proof}
		Inequality \ref{Bounds on left deriv of pt}  is the content of \cite[Lemma 2.3 (iii)]{TB:Sobolev Embeddings}. To see that \ref{Bounds on right deriv of pt} holds, let $m \in \mathbb{N}$ and $J \in  \bm{\ell}^m$.  Notice that  \eqref{LeftDiffOfInverse} in Lemma \ref{Lem 4 conditions left and right vect fields} and  \eqref{InversionPt} imply that
		\begin{align*}
			X_J^R p_t^\chi = (-1)^m [X_J[(p_t^\chi)^\vee]]^\vee = (-1)^m [X_J(\chi p_t^\chi)]^\vee = (-1)^m \chi^{-1} (X_J^\flat p_t^\chi)^\vee.
		\end{align*}
		Then, since $X_J^\flat$ is a left invariant operator of order $m$, \ref{Bounds on right deriv of pt} follows by the triangle inequality and by  \ref{Bounds on left deriv of pt}.
		
		Now, let $t \in (0,1]$. By \ref{Bounds on left deriv of pt} and \eqref{Prop on exponential bound of character}, for every $x \in \mathcal{G}$,
		\begin{align*}
			\abs{    X_J p_t^\chi (x)    } \lesssim (\chi \delta)^{-1/2} (x) t^{-(d+m)/2}  e^{-b \abs{x}^2/t} \lesssim e^{\Gamma \abs{x}} t^{-(d+m)/2}  e^{-b \abs{x}^2/t}.
		\end{align*}
		Since $t \in (0,1]$, for sufficiently small $\delta >0$,
		\begin{align*}
			\Gamma \abs{x} - b \frac{\abs{x}^2}{t} \leq \frac{1}{2} \left(\Gamma^2\delta^2\frac{\abs{x}^2}{t} + \frac{t}{\delta^2}\right) - b \frac{\abs{x}^2}{t} \leq -b_\delta \frac{\abs{x}^2}{t}  + C_\delta,
		\end{align*}
		where $b_\delta,C_\delta >0$, which implies that
		\begin{align*}
			\abs{    X_J p_t^\chi (x)    } \lesssim  t^{-(d+m)/2}  e^{-b_\delta \abs{x}^2/t}.
		\end{align*}
		We can argue similarly for $\abs{X_J^Rp_t^\chi}$, so  \ref{Small time left derivative bounds}  follows.
		
		Combining the estimates in \cite[page 127]{Varopoulos} with  \eqref{Prop on exponential bound of character}, we obtain that, for appropriate $c_1, \Gamma >0$,
		\begin{align*}
			p_t^\chi (x) \geq (\chi \delta)^{-1/2}(x) t^{-d/2} e^{-c_1 \abs{x}^2/t} \gtrsim e^{-\Gamma \abs{x}}   t^{-d/2} e^{-c_1 \abs{x}^2/t}.
		\end{align*}
		Since there exists $K >0$ such that
		\begin{align*}
			\Gamma \abs{x} +c_1 \frac{\abs{x}^2}{t} \leq (\Gamma +  c_1 )\frac{\abs{x}^2}{t} + K,
		\end{align*}
		we have that
		\begin{align*}
			p_t^\chi (x) \gtrsim t^{-d/2} e^{-(c_1 + \Gamma) \abs{x}^2/t}.
		\end{align*}
		This ends the proof of the lemma.
	\end{proof}
	
	We now introduce the Bessel kernels.    Let $c , s>0$. The operator $(\Delta_\chi + cI)^{-s/2}$  is bounded on $L^2(\mu_\chi)$, since the associated multiplier is a bounded function.  Moreover, since $\Delta_\chi$ is left invariant, $(\Delta_\chi + cI)^{-s/2}$  admits a right convolution kernel $G_{s,\chi}^c$, called Bessel kernel. By      the spectral theorem,  $G_{s,\chi}^c$
	agrees with
	\begin{align}\label{definition of Bessel kernels}
		\frac{1}{\Gamma(s/2)} \int_0^\infty t^{s/2-1 } e^{-ct} p_t^\chi(x) dt, \quad \forall x \in \mathcal{G}\setminus \set{e}.
	\end{align}
	Throughout the rest of this subsection, we examine properties of the Bessel kernel which will be of great use to us all through this work. We begin by noting that $    G_{s,\chi}^c$ is nonnegative and smooth on $ \mathcal{G} \setminus \set{e}$. Further, by \eqref{InversionPt}, $G_{s,\chi}^c$ satisfies the same relation:
	\begin{align}\label{InversionG}
		(    G_{s,\chi}^c)^\vee (x) = \chi(x)     G_{s,\chi}^c (x), \quad \forall x \in \mathcal{G}\setminus \set{e}.
	\end{align}
	Observe that $G_{s,\chi}^c \in L^1(\mu_\chi)$, since the heat kernel has total mass one. Thus, by \eqref{InversionG} and \eqref{Young's inequ Llambda}, $(\Delta_\chi + cI)^{-s/2}$ can be extended to a bounded operator on $L^p(\mu_\chi)$ for $p \in [1, \infty)$. This implies, together with \cite[Theorem 6.4]{Komatsu}, that for $s >0$ and $p \in [1,\infty)$ there exists $C>0$ such that
	\begin{align}\label{Sobolev norm equiv to norm of translated Lapl}
		C^{-1}     \lVert    (\Delta_\chi + cI)^{s/2} f \rVert_{p,\chi}  \leq \lVert f \rVert_{L^p_s(\mu_\chi)} \leq     C    \lVert    (\Delta_\chi + cI)^{s/2} f \rVert_{p,\chi}, \quad \forall f \in L^p_s(\mu_\chi).
	\end{align}
	In particular, \cite[page 311]{Komatsu} states that,     for appropriate $K>0$ depending on $c$,
	\begin{align}\label{Bound equivalence of Sob norm and translated Laplacian}
		\lVert    (\Delta_\chi + cI)^{s/2} f \rVert_{p,\chi} \leq 2\lVert \Delta_\chi^{s/2}f \rVert_{p,\chi} + 2K \lVert f \rVert_{p,\chi}, \quad \forall f \in L^p_s(\mu_\chi).
	\end{align}
	For future use, observe that, on the right hand side of \eqref{Bound equivalence of Sob norm and translated Laplacian}, there is no dependence on $c$ in the term involving $ \Delta_\chi^{s/2}f$.  By  \cite[Theorem 13]{BPVGAHA}, we also have that for every $s>0$ and $p \in (1, \infty)$, if $c>0$ is large enough, the map
	\begin{align}\label{Lem convolution with G one to one}
		(\Delta_\chi + cI)^{s/2} \colon L^p_s(\mu_\chi) \to L^p(\mu_\chi)
	\end{align}
	is a surjective isomorphism with inverse given by right convolution with $	G_{s,\chi}^c$.
	
	We will later need  bounds on $G_{s,\chi}^c$ and its derivatives, which we now proceed to obtain as a consequence of the heat kernel estimates in Lemma \ref{Bounds on ptchi}. We separately consider $G_{s,\chi}^c$ on $B_1$, and  $G_{s,\chi}^c$, together with its  derivatives, outside of small balls centered at $e$. For the next computations, it is useful to observe the following. Consider $c >0$, $\alpha \in \mathbb{R}$ and $\epsilon \in (0,1]$. Then
	\begin{align}\label{Integral of power and exponential bounds}
		\int_0^1 t^\alpha e^{-c\epsilon^2/t} dt = \epsilon^{2\alpha + 2} \int_0^{1/\epsilon^2}u^\alpha e^{-c/u}du \simeq \epsilon^{2\alpha+2}\left[K_{\alpha,c} + \int_1^{1/\epsilon^2}u^\alpha du\right],
	\end{align}
	by the change of variables $\epsilon^2/t = 1/u$ and since $1/\epsilon^2 \geq 1$.
	\begin{prop}\label{BoundsAboveBelowG} Let $s>0$.
		Suppose $\omega >0$  satisfies  \ref{Bounds on left deriv of pt} where $m =0$. Then, if  $c > \omega$,
		\begin{align*}
			C'_{\chi,c,s} \omega_s \mathds{1}_{B_1} \leq G_{s,\chi}^c \mathds{1}_{B_1} \leq C_{\chi,c,s}    \omega_s \mathds{1}_{B_1}.
		\end{align*}
		Moreover, if $s >d$,
		\begin{align}\label{NewLocBoundonG}
			G_{s,\chi}^c \mathds{1}_{B_1} \leq  \frac{C_{s,d}}{(c-\omega)^{(s-d)/2}} \mathds{1}_{B_1} .
		\end{align}
	\end{prop}
	\begin{proof}
		The fact that  $G_{s,\chi}^c \mathds{1}_{B_1} \leq C_{\chi,c,s}    \omega_s \mathds{1}_{B_1}$ is shown in \cite[Lemma 4.1]{TB:Sobolev Embeddings}. Specifically, when $s >d$, by definition of $G_{s,\chi}^c$ and by \ref{Bounds on left deriv of pt} we have
		\begin{align*}
			G_{s,\chi}^c(x) \lesssim \int_0^\infty t^{(s-d)/2 -1 } e^{-(c-\omega)t} \, dt, \quad \forall x \in \mathcal{G}.
		\end{align*}
		By the change of variables $u = (c- \omega) t$, 
		\begin{align*}
			G_{s,\chi}^c(x) \lesssim (c- \omega)^{-(s-d)/2} \int_0^\infty u^{(s-d)/2 -1 }  e^{-u} \, du, \quad \forall x \in \mathcal{G}.
		\end{align*}
		As the integral on the right is convergent,  \eqref{NewLocBoundonG} follows.
		
		Let $x \in B_1$.  Since the integrand is nonnegative,  \begin{align}\label{G local bounded from below with dep on c}
			G_{s,\chi}^c (x) \simeq \int_0^\infty t^{s/2-1} e^{-ct} p_t^\chi(x) \,dt \geq \int_0^1 t^{s/2-1} e^{-ct} p_t^\chi(x) \,dt.
		\end{align}
		By the bounds on the heat kernel  in \ref{Lemma pt estimates} and by \eqref{Integral of power and exponential bounds},
		\begin{align}\label{G bounded from below by omega}
			G_{s,\chi}^c(x) & \gtrsim    \int_0^1 t^{(s-d)/2-1}  e^{-c_1\abs{x}^2/t}\,dt \geq |x|^{s-d}\left[K_{s,c_1} + \int_1^{1/|x|^2}u^{(s-d)/2-1} du\right].
		\end{align}
		If $s=d$,
		\begin{align*}
			G_{s,\chi}^c(x)    \gtrsim K_{s,c_1} +    \int_1^{1/\abs{x}^2} u^{-1}   \,du \gtrsim \omega_s(x).
		\end{align*}
		Otherwise, we have that
		\begin{align*}
			\int_1^{1/\abs{x}^2} u^{(s-d)/2-1}   \,du \simeq \frac{|x|^{-(s-d)} -1}{s-d} 
		\end{align*}
		and	 by \eqref{G bounded from below by omega}  we obtain that $	G_{s,\chi}^c(x)    \gtrsim \omega_s \mathds{1}_{B_1}$.
	\end{proof}
	\begin{remark}\label{Remark on local bounds on G depending on c}
		Assume $s \leq d$ and take $c \geq 1$. In the proof of Theorem \ref{KnownKatoCharThm}, we will need to keep track of the dependence on $c$ in the local bound from below on $G_{s,\chi}^c$. If we argue as in the proof of Proposition \ref{BoundsAboveBelowG},  starting from \eqref{G local bounded from below with dep on c} and bounding the Bessel kernel  through the integral on $[0,1/c]$, we obtain for $x \in B_{1/c}$
		\begin{align*}
			G_{s,\chi}^c (x) \gtrsim\begin{cases}
				-	\log(c|x|^2)  \gtrsim \omega_s(x), & \text{if } s=d \\
				\omega_s(x), & \text{if } s<d.
			\end{cases}
		\end{align*}
	\end{remark}

	Now, let  $\epsilon \in (0,1]$ and consider  $G_{s,\chi}^c$ and its derivatives outside of $B_\epsilon$. Since $G_{s,\chi}^c$ is smooth on $ \mathcal{G} \setminus \set{e}$, its derivatives on $\overline{B_\epsilon}^c$ taken in the classical sense exist and are smooth functions. We will be interested in  the explicit dependence on $\epsilon$ in the bounds we are about to compute. This is captured by the following function: for $\epsilon \in (0,1]$ and $m \in \mathbb{N}$ let
	\begin{align*}
		\kappa_m(\epsilon) :=\begin{cases}
			\epsilon^{s-d-m}, & \text{if } s-d-m < 0 \\
			\log(1/\epsilon), & \text{if } s-d-m =0\\
			1, & \text{if } s-d-m >0.
		\end{cases}
	\end{align*}
	Considering the regularity order $s$ fixed,  $\kappa_m(\epsilon)$ depends on $m$ and becomes larger with $m$.    \begin{prop}\label{BoundsOnDerivativesLandRofG}
		Let  $s>0$, $m \in \mathbb{N}$ and take a multiindex $J \in \bm{\ell}^m$. Then, if $c$ is large enough depending on $J$ and on $\chi$, there exists $c' \in (0, \infty)$ so that, for $x \in B_{\epsilon}^c$,
		\begin{align*} 
			\abs{    X_J G_{s,\chi}^c(x)}  \leq C_J  e^{-c'\abs{x}} \kappa_m(\epsilon)
		\end{align*}
		and
		\begin{align*}
			\abs{    X_J^R G_{s,\chi}^c(x)} \leq C'_J  e^{-c' \abs{x}} \kappa_m(\epsilon).
		\end{align*}
		Moreover, $c'  \to \infty$ as $c \to \infty$, in the sense that as $c$ grows, $c'$   can be taken larger and  can be taken arbitrarily large for large enough $c$.
	\end{prop}
	\begin{proof}
		Let $m \in \mathbb{N}
		$ and suppose $J \in \bm{\ell}^m$. We claim it is sufficient to prove that, if $c$ is large enough depending on $J$, there exists $c'  \in (0, \infty)$ so that for $x \in B_{\epsilon}^c$
		\begin{align*}
			\abs{    X_J G_{s,\chi}^c(x)}   \leq C_J (\chi\delta)^{-1/2} (x) e^{-c'\abs{x}}  \kappa_m(\epsilon)
		\end{align*}
		and
		\begin{align*}
			\abs{    X_J^R G_{s,\chi}^c(x)}   \leq C_J' (\chi\delta^{-1})^{-1/2} (x) e^{-c'\abs{x}}  \kappa_m(\epsilon),
		\end{align*}
		where $c'  \to \infty$ as $c \to \infty$ as described in the statement. Indeed, suppose this is the case. By   \eqref{Prop on exponential bound of character} there exist $\Gamma_1, \Gamma_2 >0$ such that
		\begin{align*}
			(\chi \delta)^{-1/2} \leq e^{\Gamma_1 \abs{\cdot}}
		\end{align*}
		and
		\begin{align*}
			(\chi \delta^{-1})^{-1/2} \leq e^{\Gamma_2\abs{\cdot}}.
		\end{align*}
		Combining this with the claim, we obtain the proposition.     We now concentrate on proving the claim. Take $x \in B_\epsilon^c$ and  consider $X_J G_{s,\chi}^c$. By  \ref{Bounds on left deriv of pt},
		\begin{align*}
			\abs{    X_J G_{s,\chi}^c (x)} &\lesssim  \int_0^\infty t^{s/2 -1} e^{-ct} \abs{X_J p^\chi_t (x)} \,dt \leq (\chi\delta)^{-1/2} (x) \int_0^\infty t^{s/2 -1} e^{-ct} t^{-(d+m)/2} e^{\omega t} e^{-b \abs{x}^2/t} \,dt\\
			&= (\chi\delta)^{-1/2} (x) \int_0^\infty t^{(s-d-m)/2 -1} e^{-at}   e^{-b \abs{x}^2/t} \,dt,
		\end{align*}
		where $\omega,b>0$ depend on $J$ and we have set $a:= c-\omega$. Observe that the integral is convergent as soon as $a >0$ and, if $c$ is large enough, this condition is met. Since $\abs{x} > \epsilon$ (by which  $-b \abs{x}^2/(2t) \leq -b\epsilon^2/(2t)$),     \begin{align*}
			-at -b \abs{x}^2/t =      \frac{-at -b \abs{x}^2/t }{2} +   \frac{-at -b \abs{x}^2/t }{2} \leq  -\frac{at}{2} - \frac{b \epsilon^2}{2t} - \sqrt{ab}\abs{x}.
		\end{align*}
		Then
		\begin{align}\label{BoundOnLDerivativeOfGWithInt}
			\abs{    X_J G_{s,\chi}^c (x)} \lesssim (\chi\delta)^{-1/2} (x) e^{-\sqrt{ab}\abs{x}}\int_0^\infty t^{(s-d-m)/2 -1} e^{-at/2}  e^{-b \epsilon^2/(2t)}  \,dt.
		\end{align}
		Thus, we can take $c' = \sqrt{ab}$  and note that $c' \to \infty$ as $c \to \infty$. This means that, to obtain the desired conclusion, we only need to bound the  integral in \eqref{BoundOnLDerivativeOfGWithInt}    with $\kappa_m(\epsilon)$ up to multiplicative constants depending on $a$ and $b$.
		Set $\alpha := (s-d-m)/2 -1$. We denote by $K,K'$ positive constants independent of $\epsilon$ (so of no interest) that appear in the following computations. By \eqref{Integral of power and exponential bounds},
		\begin{align*}
			\int_0^\infty t^\alpha e^{-at/2}  e^{-b \epsilon^2/(2t)}  \,dt &\leq \int_0^1 t^\alpha  e^{-b \epsilon^2/(2t)}  \,dt + \int_1^\infty t^\alpha e^{-at/2}   \,dt = \int_0^1 t^\alpha  e^{-b \epsilon^2/(2t)}  \,dt + K\\
			& \leq \epsilon^{2\alpha+2}\left[K' + \int_1^{1/\epsilon^2} u^\alpha  \,du\right] +K.
		\end{align*}
		If $\alpha = -1$, i.~e.~if $s-d-m =0,$
		\begin{align*}
			\int_1^{1/\epsilon^2} u^{\alpha}  \,du = -2\log(\epsilon) .
		\end{align*}
		Otherwise,
		\begin{align*}
			\int_1^{1/\epsilon^2} u^{\alpha}  \,du = \left[\frac{u^{\alpha+1}}{\alpha+1}\right]_1^{1/\epsilon^2} = \frac{\epsilon^{-2\alpha -2} -1 }{\alpha + 1}.
		\end{align*}
		We have obtained that
		\begin{align*}
			\int_0^\infty t^{(s-d-m)/2 -1} e^{-at/2}  e^{-b \epsilon^2/(2t)}  \,dt
			&\lesssim  \kappa_m(\epsilon).
		\end{align*}
		Going back to \eqref{BoundOnLDerivativeOfGWithInt}, we have that, for $c$ sufficiently large so that $a= c-\omega >0$,
		\begin{align*}
			\abs{    X_J G_{s,\chi}^c (x)} \lesssim (\chi\delta)^{-1/2} (x) e^{-c'\abs{x}}  \kappa_m(\epsilon), \quad \forall x \in B_\epsilon^c,
		\end{align*}
		where $c' = \sqrt{ab} \to \infty$ as $c \to \infty$. The right derivatives $X_J^R G_{s,\chi}^c$ can be treated in the same way (see \ref{Bounds on right deriv of pt}), so the claim follows.
	\end{proof}
	We now point out a few   consequences of 	Propositions \ref{BoundsAboveBelowG} and \ref{BoundsOnDerivativesLandRofG} and of \eqref{Prop on exponential bound of character}. Let $s>0$. Then, for any  character $\eta$, we have that  $G_{s,\chi}^c \in L^1(\mu_\eta)$ for sufficiently large $c$. Moreover, if $c$ is large enough, there exist $K,k >0$ satisfying
	\begin{align}\label{convolution of psi and G bounded by exp}
		\psi * G_{s, \chi }^c (x) \leq K C_{\psi,k} e^{-k|x|}, \qquad \forall x \in \mathcal{G}, \quad \forall \psi \in C^\infty_c, \psi \geq 0,
	\end{align}
	where  $k \to \infty$   as $c \to \infty$.

	Another consequence  of 	Propositions \ref{BoundsAboveBelowG} and \ref{BoundsOnDerivativesLandRofG} and of \eqref{Prop on exponential bound of character} is the following, which we will use without further comment in Section \ref{SectionKeyEstimate}.  Observe  that Lemma \ref{LemMovimentoProdScal} still holds   for  more general choices of $f,h$ and  $g$, not necessarily in $C^\infty_c$, on the condition that Fubini's theorem holds. Thanks to \eqref{Young's inequ Llambda} and the previous comments, this is the case e.~g.~if $m=0$,  $f,h \in   L^2(\mu_\chi)$  and   $g=G_{s,\chi}^c$, for large enough $c$. 
	In the same way, Lemma \ref{MovingDiffInConv} also holds under more general assumptions: for instance, if the  convolution  is well defined, the functions considered belong to $L^2(\lambda)$ and the action of the differential operators in question  (and of their adjoints)  takes values in $L^2(\lambda)$.

	\section{Families of cut-off functions}\label{Section smooth cut-off functions}
	We will later need two different kinds of families of cut-off functions on  $\mathcal{G}$, which we now introduce.
	\begin{defin}\label{Defin smooth loc cut-off f}
		A family $(\psi_\epsilon)_{0< \epsilon \leq 1}$ of smooth functions on $\mathcal{G}$ is a \textit{localized family} of cut-off functions if it satisfies the following properties. For every $ \epsilon \in (0,1] $
		\begin{itemize}
			\item $0 \leq \psi_\epsilon \leq 1$ and, for some $\sigma \in (0,1/2)$, $\psi_\epsilon = 1$ on $B_{ \epsilon\sigma}$ and $\psi_\epsilon = 0$ on $B_{\epsilon/2}^c$;
			\item $\psi_\epsilon$ is symmetric on $G$;
			\item for every $m \in \mathbb{N}$ and $J  \in \bm{\ell}^m$,
			\begin{align}\label{BoundsOnDerivatOfPsiepsilon}
		 |X_J \psi_\epsilon  | \leq C_J \epsilon^{-m},
			\end{align}
			and
			\begin{align}\label{BoundsOnRightDerivatOfPsiepsilon}
			 | X_J^R \psi_\epsilon  |  \leq  C_J' \epsilon^{-m}.
			\end{align}
			for appropriate constants $C_J, C_J' \in (0, \infty)$.
		\end{itemize}
	\end{defin}
	The existence of a family of smooth cut-off functions on $\mathcal{G}$ with uniformly bounded supports and satisfying \eqref{BoundsOnDerivatOfPsiepsilon} was firstly studied in \cite[Lemma 2.3]{CutoffFunctionsLem23ElstRobinson} and \cite[Proposition 6.1]{CutoffFunctionsProp61ElstRobinson}. Following an idea in \cite[page 14]{CutoffFunctionsHeatKElstRobinsonSik}, a family of functions with the above properties can be constructed as follows.
	For any character $\eta$ and for every $\epsilon \in (0,1]$, define
	\begin{align*}
		u_\epsilon  = \frac{p_{\epsilon^2}^\eta + (p^\eta_{\epsilon^2})^\vee }{2p_{\epsilon^2}^\eta(e)}.
	\end{align*}
	Note that $u_\epsilon$ is smooth,  nonnegative and symmetric.
	Since $\epsilon^2 \leq 1$, by  \ref{Lemma pt estimates} there exist $C, c_1, c_2 \in (0, \infty)$, where $C>1$ and $c_1 > c_2$, such that
	\begin{align*}
		C^{-1} \epsilon^{-d} e^{-c_1(\abs{x}/\epsilon)^2} \leq p^\eta_{\epsilon^2}(x) \leq C \epsilon^{-d} e^{-c_2(\abs{x}/\epsilon)^2},\quad \forall  x \in \mathcal{G}.
	\end{align*}
	This implies that, for $x \in \mathcal{G}$, setting $K = C^2$,
	\begin{align*}
		K^{-1} e^{-c_1(\abs{x}/\epsilon)^2} \leq u_{\epsilon}(x) \leq K  e^{-c_2(\abs{x}/\epsilon)^2}.
	\end{align*}
	Now, take a function $\phi \in C^\infty(\mathbb{R})$ such that $0 \leq \phi \leq 1$ and $\phi = 1$ on $[-1/(2K), 1/(2K)]^c$ and $\phi = 0$ on $[ -1/(4K), 1/(4K) ]$. Then, for every $\epsilon \in (0,1]$, the functions $f_\epsilon = \phi \circ u_\epsilon
	$ satisfy
	\begin{itemize}
		\item $f_\epsilon \in C^\infty$;
		\item $0 \leq f_\epsilon \leq 1$;
		\item $f_\epsilon = 1$ on $B_{\alpha_\epsilon}$, where $\alpha_\epsilon := \epsilon \sqrt{\frac{\log2}{c_1}}$;
		\item $f_\epsilon = 0$ on $B_{\beta_\epsilon}^c$, where $\beta_\epsilon := \epsilon \sqrt{\frac{\log(4K^2)}{c_2}}$;
		\item $f_\epsilon$ is symmetric on $\mathcal{G}$.
	\end{itemize}
	To obtain the desired family $(\psi_\epsilon)_{0< \epsilon \leq 1}$, it suffices to take for every $\epsilon \in (0,1]$
	\begin{align*}
		\psi_\epsilon = f_{\gamma \epsilon}, \text{ where }\gamma := \frac{1}{2}\sqrt{\frac{c_2}{\log(4K^2)}},
	\end{align*}
	as we now show.
	Note that $K$ can be taken larger if necessary, so that $(\gamma \epsilon)^2 \leq 1$ and the Gaussian bounds on the heat kernel from above and below apply.
	We then have that
	\begin{itemize}
		\item $\psi_\epsilon \in C^\infty$;
		\item $0 \leq \psi_\epsilon \leq 1$, $\psi_\epsilon = 1$ on $B_{\epsilon \sigma}$ where $\sigma
		:= \frac{1}{2} \sqrt{\frac{c_2 \log2}{c_1 \log(4K^2)}} \in (0, 1/2)$, and $\psi_\epsilon = 0$ on $B_{\epsilon/2}^c$;
		\item  $\psi_\epsilon$ is symmetric on $\mathcal{G}$.
	\end{itemize}
	Observe that the derivatives of $\phi$ of any order are bounded,  since $\phi$ is constant outside of a compact set. This means that, to obtain \eqref{BoundsOnDerivatOfPsiepsilon} and \eqref{BoundsOnRightDerivatOfPsiepsilon}, it is sufficient to prove that the same estimates are satisfied by $u_{\gamma \epsilon}$, or simply by $u_{ \epsilon}$. Let $m \in \mathbb{N}$ and $J  \in \bm{\ell}^m$. By \ref{Lemma pt estimates}
	\begin{align*}
		|X_Ju_\epsilon| \leq \frac{|X_Jp^\chi_{\epsilon^2}|+ |X_J[ (p^\chi_{\epsilon^2})^\vee]|}{2p_{\epsilon^2}(e)} \lesssim \frac{|X_Jp^\chi_{\epsilon^2}|+ |X_J[ (p^\chi_{\epsilon^2})^\vee]|}{\epsilon^{-d}}.
	\end{align*}
	By item \eqref{LeftDiffOfInverse} in Lemma \ref{Lem 4 conditions left and right vect fields} we have  $|X_J[ (p^\chi_{\epsilon^2})^\vee]| = |X_J^R p^\chi_{\epsilon^2} |$, so \ref{Small time left derivative bounds}  implies that
	\begin{align*}
		\abs{X_Ju_\epsilon(x)} \lesssim \frac{\epsilon^{-(d+m)}e^{-b(\abs{x}/\epsilon)^2}}{\epsilon^{-d}} \leq \epsilon^{-m},
	\end{align*}
	which is \eqref{BoundsOnDerivatOfPsiepsilon}. Similar arguments lead to   \eqref{BoundsOnRightDerivatOfPsiepsilon}. This proves that any Lie group $\mathcal{G}$ admits a smooth localized family of cut-off functions.  Later, we will use such a family to  truncate the Bessel kernel $G^c_{s,\chi}$, so to separately examine its behavior close and outside the singularity at  $e$. Moreover,  we will study the dependence on   the continuous parameter $\epsilon$, as it tends to $0$, of quantities involving the truncation of $G^c_{s,\chi}$ (see Theorem \ref{MainTheoremBessel}).
	
	We also need another family of regular cut-off functions, this time with arbitrarily large supports.
	\begin{defin}\label{defin regular exhaustion couple}
	A family $(\phi_n)_{n \in \mathbb{N}}$ of smooth functions on $\mathcal{G}$ is called \textit{exhaustion family} of cut-off functions if  for every $n \in \mathbb{N}$
	\begin{itemize}
		 \item  $\phi_n\in C^\infty;$
		 \item 	 $0 \leq \phi_n \leq 1$,  $\phi_n = 1$ on $B_n$ and     $\phi_n = 0$ on $B_{2n+ C}^c$ for some $C \in \mathbb{N}$;
	\end{itemize}
	and	
	\begin{itemize}
		\item  there exists $K_1>0$ such that, for every $i \in \bm{\ell}$,
		\begin{align}\label{Bound on Xiphin in infinitynorm}
		\lVert X_i \phi_n \rVert_\infty \leq  \frac{K_1}{n}, \qquad \forall n \in \mathbb{N};
		\end{align}
		\item there exists $K_2>0$ satisfying
		\begin{align}\label{Deltaphin bounded}
\lVert \Delta_\chi \phi_n  \rVert_\infty \leq K_2, \qquad \forall n \in \mathbb{N}.
		\end{align}
	\end{itemize}
	\end{defin}
	Note that, for \eqref{Deltaphin bounded} to hold, if we have \eqref{Bound on Xiphin in infinitynorm}, it suffices that, for every $i \in \bm{\ell}$, 
	\begin{align*}
	\lVert X_i^2 \phi_n  \rVert_\infty  \leq  K_2,  \qquad \forall n \in \mathbb{N},
	\end{align*}
	for appropriate $K_2>0$.
 
	A sequence $(\phi_n)_{n \in \mathbb{N}} $ as in Definition \ref{defin regular exhaustion couple} differs substantially from the sequence $(\psi_\epsilon)_{0< \epsilon \leq 1}$ of Definition  \ref{Defin smooth loc cut-off f} in the fact that the supports of the functions $\phi_n$ become arbitrarily large. At the same time, we assume \eqref{Deltaphin bounded}, which is weaker than \eqref{BoundsOnDerivatOfPsiepsilon}. When studying  selfadjointness of the Schrödinger operator, we will need  a regular exhaustion family to truncate a potential with specific properties (see Theorem \ref{New Katothm For qstar General}). This will give us a family of Schrödinger operators with potentials bounded from below,  pointwise converging (a.~e.) to the original potential.
	
	We now show how an exhaustion family of cut-off functions can be constructed on $\mathcal{G}$ in such a way that  
	\begin{align}\label{better bound than nec}
	 \lVert X_i^2 \phi_n  \rVert_\infty  \leq \frac{K_2}{n}, \qquad \forall n \in \mathbb{N},\quad \forall i \in \bm{\ell},
	\end{align}
	for appropriate $K_2>0$. We proceed inspired by \cite{HeatKernelUsedToRegDist},   regularizing  the Carnot--Carathéodory  distance through the heat kernel. Consider $\rho := |\cdot| * p_1$, where $p_1 := p_1^\chi$ and $\chi \equiv 1.$  The properties of $p_1$ imply that  $\phi_n$ is smooth for every $n \in \mathbb{N}$ and that there exists $M\in \mathbb{N}$ satisfying
	\begin{align*}
		|\cdot| - M \leq \rho   \leq |\cdot| + M.
	\end{align*} 
	Take  $\phi \in C^\infty_c(\mathbb{R})$  such that  $0 \leq \phi \leq 1$, $\phi = 1$ on $[0,1]$ and $\phi = 0$ on $[0,2]^c$ and define the sequence of smooth functions
	\begin{align}\label{phin in terms of rho}
		\phi_n = \phi  \left( \frac{\rho+ M}{n + 2M} \right), \quad \forall n \in \mathbb{N}.
	\end{align}
	For every $n \in \mathbb{N}$, we have    $0 \leq \phi_n \leq 1$, $\phi_n = 1$ on $B_n$ and $\phi_n = 0$ on $(B_{2n+4M})^c$.  We now show that $  X_J\rho  $ is bounded for every $J \in \bm{\ell}^m$ and for every $m \in \mathbb{N}$.  This  will imply exactly that $(\phi_n)_{n \in \mathbb{N}}$ is an exhaustion family   of cut-off functions and that \eqref{better bound than nec} holds. Let $m \in \mathbb{N}$ and fix $J \in \bm{\ell}^m$.  Since $p_1$ is symmetric (see \eqref{InversionPt}), by   Lemma \ref{Lem 4 conditions left and right vect fields} item \eqref{LeftDiffOfInverse} 
	\begin{align*}
	X_J \rho = |\cdot | * (X_J p_1) =  ( -1 )^m[   |\cdot | *( (X_J^Rp_1)^\vee) ].
	\end{align*} 
Moreover, 	as $X_i^R$ is skew-adjoint on $L^2(\lambda)$   for every $i \in \bm{\ell}$,
	\begin{align*}
		\int_\mathcal{G}X_J^Rp_1\, d\lambda = 0.
	\end{align*}
Indeed, this follows  by definition of   action of  right invariant vector field and by the dominated convergence theorem.
 Then, by the change of variables $z=x^{-1}y$, 
\begin{align*}
 |	X_J \rho(x)| = \abs{ \int_\mathcal{G} |y|X_J^Rp_1(x^{-1}y)\, d\lambda(y)} = \abs{ \int_\mathcal{G} |xz|X_J^Rp_1(z)\, d\lambda(z)} = \abs{ \int_\mathcal{G}[|x|- |xz|] X_J^Rp_1(z)\, d\lambda(z)},
\end{align*}
 for every $x \in \mathcal{G}$. Finally, by the triangle inequality,
\begin{align*}
|	X_J \rho(x) | \leq \int_\mathcal{G}||x|- |xz|| |X_J^Rp_1(z)|\, d\lambda(z) \leq \int_\mathcal{G}|z||X_J^Rp_1(z)|\, d\lambda(z),
\end{align*}
where the last integral  is independent of $x $ and is convergent by   \ref{Bounds on right deriv of pt}. This implies that $(\phi_n)_{n \in \mathbb{N}}$  as in \eqref{phin in terms of rho} is an  exhaustion family of cut-off functions satisfying  \eqref{better bound than nec}.
	
	 Going through the construction of a   localized family of cut-off functions, we see that it cannot give rise to an exhaustion family   simply  if small $\epsilon$ is replaced by a large parameter $n$. Indeed, estimates \ref{Lemma pt estimates} only hold for small times. Moreover,  smooth cut-off functions with arbitrarily large supports and derivatives satisfying ``strong bounds'' corresponding to \eqref{BoundsOnDerivatOfPsiepsilon} only exist on local direct products of connected compact Lie groups and
	connected nilpotent Lie groups (see  \cite[Theorem 4.5,  condition $5_s$]{CutoffFunctionsHeatKElstRobinsonSik}).
	\section{Kato, Schechter and Trudinger potentials}\label{Section Kato, Schechter, Trudinger}
	In this section we introduce further classes of potentials on $\mathcal{G}$ with the aim of studying some of their
	properties and to relate them to the Kato class $\mathcal{K}_s$.
	\subsection{Kato and Schechter classes}\label{Subsection Kato and Schechter}
	In this subsection, we     define  and analyze  Schechter classes, highlighting properties needed to prove Theorem \ref{KnownKatoCharThm} and which  will be useful throughout the rest of this work.
	\begin{defin}\label{Definition Schechter class}    For $s>0$ and $\epsilon \in (0,1]$, given a realvalued measurable function $q$ on  $\mathcal{G}$, we define
		\begin{align*}    \mathcal{N}_{s,\epsilon}(q) =\sup_{ x \in \mathcal{G}} [\abs{q}^2 * (\omega_s \mathds{1}_{B_\epsilon})](x).
		\end{align*}
		We denote by $\mathcal{N}_{s ,\epsilon}$    the set of measurable functions $q$ which satisfy $$\mathcal{N}_{s,\epsilon}(q) < \infty$$
		and     call it \textit{Schechter class} (of order $s$ and parameter $\epsilon$). A function $q \in \mathcal{N}_{s,\epsilon}$  is  called \textit{Schechter potential} (of order $s$ and parameter $\epsilon$) and we  use the notation  $\mathcal{N}_s := \mathcal{N}_{s,1}$.
	\end{defin}
	In the case of  $\mathbb{R}^d$, classes closely related to these have been studied e.~g.~in \cite{Spectra:tesi} and \cite{Stummel}.
	
	Lemma \ref{lemma basic inclusions kato and schechter} below describes properties of the Kato and Schechter classes which follow from the definitions.
	\begin{lem}\label{lemma basic inclusions kato and schechter}\normalfont{The following holds. 
			\begin{enumerate}
				\item \label{InclusionNss} Let $s , \epsilon_1, \epsilon_2\in (0, \infty)$ where $ 0 < \epsilon_1 \leq \epsilon_2 \leq 1$. Then, $\mathcal{N}_{s,\epsilon_2}\subset   \mathcal{N}_{s,\epsilon_1}$ and, for every $q \in \mathcal{N}_{s,\epsilon_2}$, we have $
				\mathcal{N}_{s,\epsilon_1}(q) \leq \mathcal{N}_{s,\epsilon_2}(q).$
				\item \label{Inclusions of Kato and Schechter classes}     If $d \geq s' \geq s >0$, then $
				\mathcal{K}_{s} \subset   \mathcal{K}_{s'}.$
				\item \label{Inclusions of Schechter classes}     If $s' \geq s >0$ and $\epsilon$ is small enough  $\left(0< \epsilon \leq \mathrm{e}^{-1}\right)$, then $\mathcal{N}_{s,\epsilon} \subset   \mathcal{N}_{s',\epsilon}$.
				\item \label{inclusion and bounds of Ks} Suppose that $0<s <d$ and $s' >s$. Then, there exists $\alpha = \alpha(s,s')>0$ such that, for every $V \in \mathcal{K}_{s}$,
				\begin{align*}
					\sup_{x \in \mathcal{G}} [\abs{V} * (\omega_{s'} \mathds{1}_{B_r})] (x) = o(r^\alpha), \quad r \to 0^+.
				\end{align*}
				\item  Suppose that $0<s <d$ and $s' >s$. Then, for every  $q \in \mathcal{N}_{s, \epsilon} $, we have that $|q|^2 \in \mathcal{ K}_{s'}$ and for  $\alpha >0$ as in \eqref{inclusion and bounds of Ks},  for every $q \in \mathcal{N}_{s, \epsilon} $,
				\begin{align*}
					\sup_{x \in \mathcal{G}} [|q|^2 * (\omega_{s'} \mathds{1}_{B_r})] (x) = O(r^\alpha), \quad r \to 0^+.
				\end{align*}
		\end{enumerate}}
	\end{lem}
	\begin{proof}
		Item \eqref{InclusionNss}  follows from the fact that, in the assumptions on $s,\epsilon_1$ and $\epsilon_2$, we have  that $    \omega_{s} \mathds{1}_{B_{\epsilon_1}} \leq     \omega_{s} \mathds{1}_{B_{\epsilon_2}}$. For items \eqref{Inclusions of Kato and Schechter classes} and \eqref{Inclusions of Schechter classes},   notice that, if $s' \geq s >0$ and $r \in (0, \mathrm{e}^{-1}]$, then $
		\omega_{s'} \mathds{1}_{B_r} \leq     \omega_{s} \mathds{1}_{B_r}.$
		Now, suppose $0<s <d$ and $s' >s$. Then, there exists $\alpha >0$ such that
		\begin{align}\label{omega leseq omega ralpha}
			\omega_{s'} \mathds{1}_{B_r} \leq r^\alpha     \omega_{s} \mathds{1}_{B_r}.
		\end{align}
		Indeed, one can take $\alpha :=     d-s $,  if $s' > d$,  and $\alpha :=     s'-s $, if $s' < d$. When $s'=d$, it suffices to take $\alpha$ such that $d- s- \alpha >0$.      Consider $V \in \mathcal{K}_s$. By  item  \eqref{Inclusions of Kato and Schechter classes}, $V \in \mathcal{K}_{s'}$. In this case,     by \eqref{omega leseq omega ralpha}, we further have that
		\begin{align*}
			\sup_{x \in \mathcal{G}} [\abs{V} * (\omega_{s'} \mathds{1}_{B_r})] (x) \leq r^\alpha    \sup_{x \in \mathcal{G}} [\abs{V} * (\omega_{s} \mathds{1}_{B_r})] (x) = o(r^\alpha), \quad r \to 0^+.
		\end{align*}
		We can argue similarly for the Schechter class. If $q \in \mathcal{N}_{s,\epsilon}$,
		\begin{align}\label{Inequality Schechter implies Kato}
			\mathcal{    N}_{s',\epsilon} (q) =    \sup_{x \in \mathcal{G}} [    \abs{q}^2 * (\omega_{s'} \mathds{1}_{B_\epsilon}  )](x) \leq \epsilon^\alpha    \sup_{x \in \mathcal{G}} [    \abs{q}^2 *
			(\omega_{s} \mathds{1}_{B_\epsilon}  )](x) \leq  \epsilon^\alpha \mathcal{N}_{s,\epsilon}(q).
		\end{align}
		Take  $ 0 < r < \epsilon$. Replacing $\epsilon$ with $r$ in \eqref{Inequality Schechter implies Kato}, we obtain, by   item  \eqref{InclusionNss},
		\begin{align}\label{Ns'r leq Nseps}
			\mathcal{    N}_{s',r} (q) =    \sup_{x \in \mathcal{G}} [    \abs{q}^2 * (\omega_{s'} \mathds{1}_{B_r}  )](x) \leq  r^\alpha \mathcal{N}_{s,r}(q) \leq  r^\alpha \mathcal{N}_{s,\epsilon}(q).
		\end{align}
		Since $r^\alpha \mathcal{N}_{s,\epsilon}(q) \to 0$ as $r \to 0^+$,    it follows that $\abs{q}^2 \in \mathcal{K}_{s'}$ with
		\begin{align*}
			\sup_{x \in \mathcal{G}} [    \abs{q}^2 * (\omega_{s'} \mathds{1}_{B_r}  )](x) =    O(r^\alpha), \quad r\to 0^+.
		\end{align*}
	\end{proof}
	Let us now proceed with the following definition.
	\begin{defin}
		Let $p \in [1, \infty
		)$.
		A measurable function $q$ on $\mathcal{G}$ is said to be in $u$-$L^p_{\loc}$   if the $L^p$-norm of $q$ on any ball of a given radius is uniformly bounded, namely if, for every $R>0$, there is a constant $C_R > 0$ such that
		\begin{align*}
			\lVert q \rVert_{L^p(xB_R,\lambda)}^p = \int_{xB_R} \abs{q} ^pd\lambda\leq C_R, \quad \forall  x \in \mathcal{G}.
		\end{align*}
	\end{defin}
	Then we have the following.
	\begin{prop} 
		Let $s >0$, $\epsilon \in (0,1]$. Then
		\begin{align*}
			\mathcal{N}_{s, \epsilon} \subset   u\text{-}L^2_{\loc}.
		\end{align*}
		
	\end{prop}
	\begin{proof}
		Notice that, for every $s, \epsilon >0$, there exists $m \in \mathbb{N}$ such that
		\begin{align}\label{omegasIncreasingOnB1}
			\omega_s  \geq 1 \text{ on } B_{\epsilon/m}.
		\end{align}
		Let $q \in \mathcal{N}_{s,\epsilon}$.     By Lemma \ref{lemma basic inclusions kato and schechter} item \eqref{InclusionNss}, $q \in \mathcal{N}_{s,\epsilon/m}$.
		To conclude the proof we show that,  if $R > \epsilon$,
		\begin{align}\label{L2locBoundSchechterPot}
			\int_{xB_R} \abs{q}^2 \,d\lambda \leq S_{R,\epsilon/m} \mathcal{N}_{s,\epsilon/m}(q) < \infty, \quad \forall x \in \mathcal{G}.
		\end{align}
		Suppose  $R >\epsilon$ and  let $x \in \mathcal{G}$.   By Remark \ref{Remark on Covering of translated ball} the ball of center $x$ and radius $R$ may be covered by $S_{R,\epsilon/m}$ balls of appropriate centers $x x_i$, for $i \in \set{1, \dots, S_{R,\epsilon/m}}$ and radii  $\epsilon/m$. Then, setting $\beta = \epsilon/m$, by \eqref{omegasIncreasingOnB1}
		\begin{align*}
			\int_{xB_R} \abs{q}^2 \,d\lambda & \leq \sum_{i=1}^{S_{R,\beta}}     \int_{xx_iB_\beta} \abs{q}^2 \,d\lambda \leq \sum_{i=1}^{S_{R,\beta}}     \int_{xx_iB_\beta} \abs{q(y)}^2  \omega_s(y^{-1}xx_i) \mathds{1}_{B_\beta}(y^{-1}xx_i) \,d\lambda(y) \\&=\sum_{i=1}^{S_{R,\beta}}     \abs{q}^2 *( \omega_s \mathds{1}_{B_\beta}) (xx_i) \leq S_{R,\beta} \mathcal{N}_{s,\beta}(q),
		\end{align*}
		which is \eqref{L2locBoundSchechterPot}.
	\end{proof}
	Arguments similar to those in the previous    proof show that, for $s >d$, we have   $\mathcal{K}_s = u\text{-}L^1_{\loc}$ and that item \eqref{Inclusions of Kato and Schechter classes} in Lemma \ref{lemma basic inclusions kato and schechter} holds for any $s' \geq s >0$.

	In general,  $q \in \mathcal{N}_{s}$ does not imply that $\abs{q}^2 \in \mathcal{K}_{s}$, as  explained in \cite[Appendix 1, Example 1]{BrownianMotionAizenmanSimon}. Indeed, for instance on $\mathbb{R}^3$, one can construct a potential $q  =\sum_n q_n\in \mathcal{N}_2$, where the $q_n$ are negative contributions  with disjoint supports accumulating at the origin, satisfying the following: for fixed $C>0$, given any  small scale $r \in (0,1)$, there exists $n_r \in \mathbb{N}$ such that $\mathcal{N}_{2,r}(q_{n_r}) \geq C$. On the other hand,  we have Lemma \ref{KatoImpliesSchechter}.
	\begin{lem}\label{KatoImpliesSchechter}
		Let $s >0$.    If $V \in \mathcal{K}_{s}$, then $\sqrt{\abs{V}} \in \mathcal{N}_s$, {\rm(}so $V \in u$-$L^1_{\loc}$\,{\rm)}.
	\end{lem}
	\begin{proof}
		If $s >d$, there is nothing to prove. Assume $s \leq d$.		We want to show that, for every $x \in \mathcal{G}$,
		\begin{align*}
			[\abs{V}* (\omega_s \mathds{1}_{B_1})](x) \leq C,
		\end{align*}
		where $C$ is a positive constant which does not depend on $x$. If  $V \in \mathcal{K}_{s}$, there exists $r \in (0, 1)$ such that, for appropriate constant $C'$,
		\begin{align*}
			[\abs{V}* (\omega_s \mathds{1}_{B_r})](x) \leq C', \quad \forall x \in \mathcal{G}.
		\end{align*}
		Since $\omega_s\mathds{1}_{B_1}$ is symmetric and by Lemma \ref{pallecubi}, for $x \in \mathcal{G}$,
		\begin{align*}
			[\abs{V}* (\omega_s \mathds{1}_{B_1})](x)
			&= \int_{B_r}  \abs{V(xy)} \omega_s(y) \,d\lambda(y) + \int_{B_1\setminus B_r}  \abs{V(xy)} \omega_s(y) \,d\lambda(y) \\
			&\leq \abs{V} * (\omega_s \mathds{1}_{B_r}) (x) + \sum_{i=1}^{S_{1,r'}} \int_{x_iB_{r'}} \abs{V(xy)} \omega_s(y)\, d\lambda(y)\\
			& \leq C' + \sum_{i=1}^{S_{1,r'}} \int_{x_iB_{r'}} \abs{V(xy)} \omega_s(y)\, d\lambda(y),
		\end{align*}
		for any $ r' \in (0,r)$ and where we may assume that $\abs{x_i} \geq r - r'.$
		By the change of variables $y = x_i z$,
		\begin{align*}
			\int_{x_iB_{r'}} \abs{V(xy)} \omega_s(y)\, d\lambda(y) = \int_{B_{r'}} \abs{V(xx_i z)} \omega_s(x_i z)\, d\lambda(z).
		\end{align*}
		Observe that $\abs{x_i z} \geq \abs{x_i} - \abs{z} \geq r - r' -  r' \geq r' \geq \abs{z}$, if $r' \leq r/3$. Then, since $\omega_s$ is radially  decreasing,
		\begin{align*}
			\int_{B_{r'}}& \abs{V(xx_i z)} \omega_s(x_i z)\, d\lambda(z) \\
			&\leq \int_{B_{r'}} \abs{V(xx_i z)} \omega_s( z)\, d\lambda(z) = \abs{V} * (\omega_s \mathds{1}_{B_{r'}} ) (x x_i) \leq \abs{V} * (\omega_s \mathds{1}_{B_{r}} ) (x x_i) \leq C'.
		\end{align*}
		Thus, we have that for every $x \in \mathcal{G}$,
		\begin{align*}
			[\abs{V}* (\omega_s \mathds{1}_{B_1})](x) \leq C'(1 + S_{1,r'}),
		\end{align*} which ends the proof.    \end{proof}
	As mentioned in the introduction, by direct computation we obtain   $|\cdot|^{-\alpha} \in \mathcal{K}_s$ if $\alpha < \min(s,d)$. Other examples of Kato  potentials include the following.
	\begin{lem}\label{Lem on integrable functions in Kato}
		Suppose $s >0$ and $p \in (1, \infty)$ are such that $sp>d$. If $V \in u$-$ L^p_{\loc}$, then $V \in \mathcal{K}_{s}$.
	\end{lem}
	\begin{proof}
		Let $x \in \mathcal{G}$ and $r \in (0,1]$. By Hölder's inequality
		\begin{align*}
			[\abs{V}* (\omega_s \mathds{1}_{B_r})](x) &= \int_\mathcal{G} \abs{V(xy)} \omega_s(y) \mathds{1}_{B_r} (y) \,d\lambda(y) \\
			&\leq \left(  \int_\mathcal{G} \abs{V(xy)}^p \mathds{1}_{B_r} (y) \,d\lambda(y)\right)^{1/p} \left(  \int_\mathcal{G} \omega_s^{p'}(y) \mathds{1}_{B_r} (y) \,d\lambda(y)\right)^{1/p'} \\
			&= \lVert V \rVert_{L^p(xB_r,\lambda)} \left(  \int_\mathcal{G} \omega_s^{p'}(y) \mathds{1}_{B_r} (y) \,d\lambda(y)\right)^{1/p'} \leq \lVert V \rVert_{L^p(xB_1,\lambda)} \left(  \int_{B_r} \omega_s^{p'}  \,d\lambda\right)^{1/p'}\\
			& \leq C_1 \left(  \int_{B_r} \omega_s^{p'}  \,d\lambda\right)^{1/p'}
		\end{align*}
		for some $C_1>0$    since $V \in u$-$L^p_{\loc}$.
		Note that the right hand side does not depend on $x$. Thus, to conclude it is sufficient to show that $\omega_s^{p'}$ is integrable on $B_r$. This is straightforward if $ s\geq d$. If $ s<d$, for $y \in B_r$
		\begin{align*}
			\omega_s(y)^{p'} = \abs{y}^{(s-d)p'},
		\end{align*}
		so that the integral is convergent if and only if
		\begin{align*}
			\frac{sp -d}{p-1}=     (s-d)p' +d> 0.
		\end{align*}
		This is the case, since we are assuming $sp >d$.
	\end{proof}
	Lemma \ref{Lem on integrable functions in Kato} is sharp, as $u$-$ L^{d/2}_{\loc} \nsubseteq  \mathcal{K}_2$. Indeed, if $\mathcal{G}= \mathbb{R}^d,$ the function $|\cdot|^{-2}(\ln|\cdot|)^{-\alpha}$ belongs to $L^{d/2}(\lambda)$ close to the identity if and only if $\alpha d/2 >1$, while it is in $\mathcal{K}_2$ if and only if for instance $\alpha >1$ and $d>2$ or if $\alpha > 2$ and $d=2$, see \cite[Theorem 4.11]{BrownianMotionAizenmanSimon}.
	\begin{lem}\label{primaUsata}
		Take $s, \epsilon, c>0$, where $\epsilon \in (0,1]$, and suppose that $c > 2D$. Then, there exist constants $K_{s}, K_{\epsilon, c}>0$ such that
		\begin{align}\label{TwoPointOfViewBound}
			\sup_{ x \in \mathcal{G}} [\abs{q}^2 * (e^{-c\abs{.}} \mathds{1}_{B_\epsilon^c}) (x)] \leq \mathcal{N}_{s,\epsilon}(q)K_{s} K_{\epsilon,c}, \qquad \forall q \in \mathcal{N}_{s,\epsilon}
		\end{align}
		and such that, for fixed $\epsilon \in (0,1]$,
		\begin{align}\label{Kepsctendsto0withc}
			K_{\epsilon,c}\to 0,\quad c\to \infty,
		\end{align}
		while for fixed $c > 2D$,
		\begin{align}\label{KepscDependenceOneps}
			K_{\epsilon,c} \lesssim \epsilon^{-(d+1)}, \quad \epsilon \to 0^+.
		\end{align}
	\end{lem}
	\begin{proof}
		Fix $s,\epsilon$ and $c$ as in the assumptions. For every $x \in \mathcal{G}$,
		\begin{align*}
			\abs{q}^2 * (e^{-c\abs{.}} \mathds{1}_{B_\epsilon^c}) (x) &= \int_{B_\epsilon^c} \abs{q(xy)}^2 e^{-c\abs{y}}\,d\lambda(y)\\
			&=  \sum_{j=0}^{\infty} \int_{B_{\epsilon2^{j+1}}\setminus B_{\epsilon2^j}} \abs{q(xy)}^2 e^{-c\abs{y}} \,d\lambda(y)\\
			&\leq  \sum_{j=0}^{\infty} e^{-c\epsilon 2^j} \int_{B_{\epsilon2^{j+1}}\setminus B_{\epsilon2^j}} \abs{q(xy)}^2  \,d\lambda(y) \leq \sum_{j=0}^{\infty} e^{-c\epsilon 2^j} \int_{xB_{\epsilon2^{j+1}}} \abs{q(y)}^2  \,d\lambda(y).
		\end{align*}
		By \eqref{L2locBoundSchechterPot}, for appropriate $m \in \mathbb{N}$,
		\begin{align*}
			\int_{xB_{\epsilon2^{j+1}}} \abs{q(y)}^2  \,d\lambda(y) \leq S_{\epsilon2^{j+1},\epsilon/m} \mathcal{N}_{s,\epsilon/m}(q) \leq S_{\epsilon2^{j+1},\epsilon/m} \mathcal{N}_{s,\epsilon}(q).
		\end{align*}
		This gives that
		\begin{align*}
			\abs{q}^2 * (e^{-c\abs{.}} \mathds{1}_{B_\epsilon^c}) (x)  \leq \mathcal{N}_{s,\epsilon}(q) \sum_{j=0}^{\infty} e^{-c\epsilon 2^j} S_{\epsilon2^{j+1},\epsilon/m}.
		\end{align*}
		By definition of $S_{\epsilon 2^{j+1},\epsilon/m}$  (see \eqref{SRr})
		\begin{align*}
			\sum_{j=0}^{\infty} e^{-c\epsilon 2^j} S_{\epsilon2^{j+1}, \epsilon/m} &\leq    \sum_{j=0}^{\infty} e^{-c\epsilon 2^j}C_\mathcal{G}(\epsilon/m)^{-d}e^{D(\epsilon2^{j+1}+\epsilon/m)} \\
			&=C_\mathcal{G} (\epsilon/m)^{-d}e^{D\epsilon/m} \sum_{j=0}^{\infty} e^{-c\epsilon 2^j}e^{D\epsilon2^{j+1}}\\
			&\leq C'   \epsilon^{-d} \sum_{j=0}^{\infty} e^{\epsilon 2^j(-c+2D)},
		\end{align*}
		where $C' := C_\mathcal{G} m^d e^{D/m}$ is a constant depending on $\mathcal{G}$ and on $s$ and the series is convergent since we are assuming $c > 2D$.  Thus, by taking $K_{s} := C' $ and
		\begin{align}\label{Kec}
			K_{\epsilon,c} :=  \epsilon^{-d} \sum_{j=0}^{\infty} e^{\epsilon 2^j(-c+2D)},
		\end{align} we obtain \eqref{TwoPointOfViewBound}.
		
		Observe that, if $\epsilon$ is fixed, $K_{\epsilon,c} \to 0$ as $c \to \infty$. Now fix $c > 2D$ and define $c' = c - 2D$.
		Since the function $f : [0, \infty) \to (0,1]$ such that $f(x) = e^{-c'\epsilon x}$ is positive and strictly decreasing,
		\begin{align*}
			\sum_{j=0}^{\infty} e^{-c'\epsilon 2^j} \leq     \sum_{j=0}^{\infty} e^{-c'\epsilon j} \leq f(0) + \int_0^\infty f(x)\,dx = 1 + \int_{0}^\infty e^{-c'\epsilon x} \,dx = 1+ (c'\epsilon)^{-1}.
		\end{align*}
		This implies that, for $\epsilon \to 0^+$,
		\begin{align*}
			K_{\epsilon,c} \leq \epsilon^{-d} (1 + (c-2D)^{-1} \epsilon^{-1}) \lesssim \epsilon^{-(d+1)},
		\end{align*}
		as desired.
	\end{proof}
	For the proof of Theorem \ref{KnownKatoCharThm}, we need  Lemma \ref{lem power of bounded operator is bounded} below, which follows by \cite[Proposition 6.6.4]{Haase}.
	\begin{lem}\label{lem power of bounded operator is bounded}
		Let $T$ be a linear operator   on  a Banach space  $(\mathcal{B}, \lVert \cdot \rVert)$ such that the resolvent set $\rho(T)$ contains $(-\infty,0)$  and suppose there exist $C,M>0$ such that $
		\lVert T \rVert  \leq C $
		and
		\begin{align}\label{lambda and inverse unif bound M}
			\lVert cI(T + cI)^{-1} \rVert  \leq M, \quad \forall c >0.
		\end{align} Then,  for every $\alpha >0$, the operator $T^\alpha$, defined via holomorphic functional calculus, satisfies
		\begin{align}\label{Bound on Talpha}
			\lVert T^\alpha \rVert  \leq K_{C,M,\alpha}C^\alpha.
		\end{align}
	\end{lem}
	We can now prove Theorem \ref{KnownKatoCharThm}.
	\begin{proof}[Proof of Theorem \ref{KnownKatoCharThm}]
		Let $V$ be a measurable function on $\mathcal{G}$. We prove \eqref{Item 1 K} $\iff$ \eqref{Item 2 K} $\iff$ \eqref{Item 3 K} $\iff$ \eqref{Item 4 K} $\iff$ \eqref{Item 5 K}.
		
		\eqref{Item 1 K} $\Longrightarrow$ \eqref{Item 2 K}:
		Suppose $V \in \mathcal{K}_{s}$ and let $c \in (0, \infty)$ such that Proposition  \ref{BoundsOnDerivativesLandRofG}   holds for $m =0$. Then, for every $\epsilon \in (0,1]$ and every  $x \in \mathcal{G}$
		\begin{align}\label{Charact1implies2}
			\nonumber	(\Delta_\chi + cI)^{-s/2} \abs{V} (x) &= \abs{V} * G_{s,\chi}^c (x) \\
			\nonumber	&= \abs{V} * (G_{s,\chi}^c \mathds{1}_{B_{ \epsilon}}) (x) + \abs{V} * (G_{s,\chi}^c \mathds{1}_{B_{ \epsilon}^c}) (x)\\
			&\lesssim  \abs{V} * (G_{s,\chi}^c \mathds{1}_{B_{ \epsilon}}) (x)   + \kappa_0( \epsilon) \abs{V} * ( e^{-c_1\abs{.}} \mathds{1}_{B_{ \epsilon}^c}) (x)],
		\end{align}
		where  $c_1 \to 0$ as $c \to \infty$.
		
		If $s \leq  d$, by Proposition  \ref{BoundsAboveBelowG} 
		\begin{align*}
			\abs{V} * (G_{s,\chi}^c \mathds{1}_{B_{ \epsilon}}) (x) \lesssim   \abs{V} * (\omega_s \mathds{1}_{B_{ \epsilon}}) (x) \leq K_\epsilon \to 0, \quad \epsilon \to 0^+,
		\end{align*}
		by which
		\begin{align*}
			(\Delta_\chi + cI)^{-s/2} \abs{V} (x)	&\lesssim    K_\epsilon + \kappa_0(\epsilon)  (  \abs{V} *  e^{-c_1\abs{.}} \mathds{1}_{B_{\epsilon}^c} ) (x) .
		\end{align*}
		By Lemmata  $\ref{KatoImpliesSchechter}$ and \ref{lemma basic inclusions kato and schechter} item \eqref{InclusionNss}, $\sqrt{ \abs{V}} \in \mathcal{N}_{s} \subset   \mathcal{N}_{s,  \epsilon}$, so   assuming $c$ large enough ($c_1 > 2D$),  by Lemma \ref{primaUsata}
		\begin{align*}
			(  \abs{V} *  e^{-c_1\abs{\cdot}} \mathds{1}_{B_{ \epsilon}^c} )(x) \lesssim \mathcal{N}_{s, \epsilon}(\sqrt{\abs{V}})  K_{ \epsilon,c_1}.
		\end{align*}
		This gives us   
		\begin{align*}
			(\Delta_\chi + cI)^{-s/2} \abs{V} (x)  \lesssim K_\epsilon + \kappa_0( \epsilon) \mathcal{N}_{s, \epsilon}(\sqrt{\abs{V}}) K_{ \epsilon,c_1}.
		\end{align*}
		Since $K_\epsilon\to 0$ as $\epsilon \to 0^+$  and   $c \to \infty$ implies $c_1 \to \infty$, by \eqref{Kepsctendsto0withc}, we obtain condition \eqref{Item 2 K}.

		On the other hand, if $s >d$, by  \eqref{NewLocBoundonG} 
		\begin{align*}
			\abs{V} * (G_{s,\chi}^c \mathds{1}_{B_{ \epsilon}}) (x) \leq  |V| * \left( \frac{C_{s,d}}{(c-\omega)^{(s-d)/2}} \mathds{1}_{B_1} \right)(x) \leq \frac{C_{s,d,V}}{(c-\omega)^{(s-d)/2}} \to 0, \quad c \to \infty
		\end{align*}
		and we can treat the second term in \eqref{Charact1implies2} as in the previous case.
		
		\eqref{Item 2 K} $\Longrightarrow$ \eqref{Item 1 K}:
		Suppose that $\lim_{c \to \infty } \lVert (\Delta_\chi + cI)^{-s/2} \abs{V} \rVert_{\infty} = 0. $ If $s>d$, it suffices to observe that by Proposition \ref{BoundsAboveBelowG}, if $c$ is sufficiently large, 
		\begin{align*}
			[    \abs{V} * (\omega_s \mathds{1}_{B_1}  )](x)  &\lesssim[    \abs{V} * ( G_{s,\chi}^c \mathds{1}_{B_1}  )](x) \leq  (\abs{V} * G_{s,\chi}^c  ) (x) \leq \lVert  (\Delta_\chi + cI)^{-s/2} \abs{V} \rVert_{\infty}, \quad \forall x \in \mathcal{G}.
		\end{align*}
		If $s \leq d$, the conclusion follows similarly, also by Remark \ref{Remark on local bounds on G depending on c}.
		
		\eqref{Item 2 K} $\Longrightarrow$ \eqref{Item 3 K}: Let $\psi \in L^\infty$ and let $x \in \mathcal{G}$. Then
		\begin{align*}
			|     (\Delta_\chi + cI)^{-s/2} V (\psi) (x)| &= |[(V \psi) *  G_{s,\chi}^c] (x)| \leq [|(V \psi)| *  G_{s,\chi}^c] (x) \leq \lVert \psi \rVert_\infty  [|V| *  G_{s,\chi}^c] (x) \\
			&\leq \lVert \psi \rVert_\infty  \lVert (\Delta_\chi + cI)^{-s/2} \abs{V} \rVert_{\infty }.
		\end{align*}
		This implies that
		\begin{align*}
			\lVert  (\Delta_\chi + cI)^{-s/2} V \rVert_{\infty \to \infty} \leq \lVert (\Delta_\chi + cI)^{-s/2} \abs{V} \rVert_{\infty } \underset{c \to \infty
			}{\to} 0.
		\end{align*}
		\eqref{Item 3 K} $\Longrightarrow$ \eqref{Item 2 K}: We may assume $V \nequiv 0$.  Consider  for some representative of $V$ \begin{align*}
			\psi (x) = \begin{cases}
				1, & \text{ if }V(x) \geq 0\\
				-1, & \text{ if }V(x) < 0.
			\end{cases}
		\end{align*}
		We have that $\psi$ is bounded and $\lVert \psi \rVert_\infty = 1$. Then, for every $x \in \mathcal{G}$,
		\begin{align*}
			(\Delta_\chi + cI)^{-s/2} \abs{V}(x) &= (|V| * G_{s,\chi}^c) (x) = [(V \psi) * G_{s,\chi}^c] (x) =     |     (\Delta_\chi  + cI)^{-s/2} V (\psi) (x)|\\
			& \leq     \lVert  (\Delta_\chi + cI)^{-s/2} V \rVert_{\infty \to \infty} \lVert \psi \rVert_\infty =     \lVert  (\Delta_\chi + cI)^{-s/2} V \rVert_{\infty \to \infty} \underset{c \to \infty
			}{\to} 0.
		\end{align*}
		\eqref{Item 3 K} $\Longleftrightarrow$ \eqref{Item 4 K}:  follows by duality together with Lemma \ref{LemMovimentoProdScal}.
		
		\eqref{Item 4 K} $\Longrightarrow$ \eqref{Item 5 K}:     Take $\epsilon>0$ and $\psi \in \set{ \phi \in L^1(\mu_\chi) \colon \Delta_\chi ^{s/2}\phi \in L^1(\mu_\chi)}$. Then, by  \eqref{Sobolev norm equiv to norm of translated Lapl}, 
		\begin{align*}
			(\Delta_\chi + cI)^{s/2} \psi \in L^1(\mu_\chi ), \quad \forall c>0
		\end{align*}
		and
		\begin{align*}
			\lVert V \psi \rVert_{1,\chi } = \lVert V (\Delta_\chi + cI)^{-s/2}  (\Delta_\chi + cI)^{s/2} \psi \rVert_{1 ,\chi} \leq \lVert V(\Delta_\chi + cI)^{-s/2}  \rVert_{1 \to 1,\chi  } \lVert (\Delta_\chi + cI)^{s/2} \psi \rVert_{1 , \chi }.
		\end{align*}
		By \eqref{Bound equivalence of Sob norm and translated Laplacian},
		\begin{align*}
			\lVert V \psi \rVert_{1,\chi  } \leq 2 \lVert V(\Delta_\chi  + cI)^{-s/2}  \rVert_{1\to 1,\chi } [ \lVert \Delta_\chi  ^{s/2}\psi \rVert_{1,\chi  }+ K\lVert \psi \rVert_{1, \chi  }].
		\end{align*}
		Since we are assuming $\lim_{c \to \infty } \lVert V(\Delta_\chi + cI)^{-s/2}  \rVert_{1 \to 1,\chi} = 0,$  \eqref{Item 5 K} follows.
		
		\eqref{Item 5 K} $\Longrightarrow$ \eqref{Item 4 K}: We prove that
		\begin{align*}
			\lVert V (\Delta_\chi + cI)^{-s/2} v\rVert_{1,\chi} \leq C_c     \lVert v\rVert_{1,\chi}, \quad \forall v \in C^\infty_c,
		\end{align*}
		where $C_c \to 0$ as $c \to \infty$. Let $v \in C^\infty_c$. For every $c >0$, $(\Delta_\chi + cI)^{-s/2}v \in L^1(\mu_\chi)$ is such that $\Delta_\chi^{s/2}(\Delta_\chi + cI)^{-s/2}v \in L^1(\mu_\chi)$. Then, for every $\epsilon >0$,
		\begin{align*}
			\lVert V (\Delta_\chi  + cI)^{-s/2} v\rVert_{1,\chi} \leq \epsilon     \lVert \Delta_\chi^{s/2} (\Delta_\chi  + cI)^{-s/2} v\rVert_{1,\chi } + C_\epsilon     \lVert  (\Delta_\chi + cI)^{-s/2} v\rVert_{1,\chi}.
		\end{align*}
		By \eqref{Young's inequ Llambda},
		\begin{align*}
			\lVert  (\Delta_\chi  + cI)^{-s/2} v\rVert_{1,\chi}=     \lVert v * G_{s,\chi}^c\rVert_{1,\chi } = \lVert  (v\chi) * (G_{s,\chi}^c\chi)\rVert_1\leq \lVert v \rVert_{1,\chi } \lVert G_{s,\chi}^c \rVert_{1,\chi}.
		\end{align*}
		We have that $\lVert G_{s,\chi}^c \rVert_{1,\chi }\to 0$ as $c \to \infty$. Indeed, thanks to Tonelli's theorem and the properties of the heat kernel $p_t^\chi$,
		\begin{align}\label{L1 norm og Gc tends to 0}
			\lVert G_{s,\chi}^c \rVert_{1,\chi} \simeq \int_0^\infty t^{s/2-1}e^{-ct} \int_\mathcal{G} p_t^\chi(x) d\mu_\chi(x) dt = \int_0^\infty t^{s/2-1}e^{-ct}  dt \underset{c \to \infty
			}{\to} 0
		\end{align}
		by the dominated convergence theorem. This means that, to conclude the proof, it suffices to show that
		\begin{align}\label{Komatsu bound}
			\lVert \Delta_\chi ^{s/2} (\Delta_\chi + cI)^{-s/2} v\rVert_{1,\chi} \leq K' \lVert v \rVert_{1,\chi}, \quad \forall v \in C^\infty_c,
		\end{align}
		where $K'$ is independent of $c$. Set $T:= \Delta_\chi (\Delta_\chi + cI)^{-1}$. By \cite[Proposition 6.3, (6.4)]{Komatsu},
		\begin{align}\label{Komatsu 6.4}
			\Delta_\chi^{s/2} (\Delta_\chi + cI)^{-s/2} v = T^{s/2} v, \quad \forall v \in C^\infty_c.
		\end{align}
		Moreover,
		\begin{align}\label{Delta composition Delta + c inverse}
			T v = (\Delta_\chi + cI) (\Delta_\chi  + cI)^{-1} v - cI (\Delta_\chi + cI)^{-1} v= [I - cI (\Delta_\chi + cI)^{-1} ]v, \quad \forall v \in C^\infty_c.
		\end{align}
		By \eqref{Bounded resolvent lambda ineq} and   \eqref{Delta composition Delta + c inverse},   $T$ is  bounded on $L^1(\mu_\chi)$  uniformly in $c$ and by \cite[Proposition 6.2]{Komatsu} it satisfies \eqref{lambda and inverse unif bound M}. Thus, by  Lemma \ref{lem power of bounded operator is bounded},  $T^{s/2}$ is bounded uniformly in $c$. By \eqref{Komatsu 6.4}, this means that  \eqref{Komatsu bound} holds, which ends the proof.
	\end{proof}
	\subsection{Kato and Trudinger classes}\label{Small potentials wrt sub-Lapl}
	Here, we consider special classes of measurable functions $V$ on  $\mathcal{G}$, which  have quadratic form bound zero  with respect to the fractional sub-Laplacian of some order. Recall that we are assuming our potentials to be realvalued. For  $s>0$, $V$  is said to be bounded, with relative bound zero, with respect to  $\Delta_\chi^{s/2}$  for some character $\chi$ if, for every $\epsilon \in (0,1]$, there exists $C_\epsilon >0$ such that
	\begin{align*}
		\langle |V|\psi, \psi\rangle_\chi \leq \epsilon \langle \Delta_\chi^{s/2} \psi, \psi \rangle_\chi + C_\epsilon \langle \psi, \psi \rangle_{\chi}, \quad \forall \psi \in C^\infty_c
	\end{align*}
	or equivalently
	\begin{align}\label{Definition of potential bounded wrt subLaplacian}
		\lVert \sqrt{|V|}    \psi \rVert_{2,\chi}^2     \leq \epsilon \lVert \Delta_\chi^{s/4} \psi \rVert_{2,\chi}^2 + C_\epsilon \lVert \psi \rVert_{2,\chi}^2, \quad \forall \psi \in C^\infty_c.
	\end{align}
	The fact that a measurable function $V$ on $\mathcal{G}$ should satisfy  this property implies that the sesquilinear form $\beta_V$  defined on $C^\infty_c \subset   L^2(\mu_\chi)$ by
	\begin{align*}
		\beta_V (\phi, \psi) = \langle V \phi, \psi \rangle_\chi,\quad \forall  \phi,\psi \in C^\infty_c
	\end{align*}
	is bounded with arbitrarily small bound with respect to the form associated to the operator $\Delta_\chi^{s/2}$ on $C^\infty_c$. Since $\Delta_\chi^{s/2}$ is nonnegative, closable and the domain of its closure is $L_{s/2}^2(\mu_\chi)$, by \cite[Theorem 1.33]{KatoLI:tesi}, the form given by the sum is bounded from below and closable, where the domain of its closure is still $L_{s/2}^2(\mu_\chi)$. Then, applying \cite[Theorem 2.1]{KatoLI:tesi} to the closure, one gives meaning to the operator
	\begin{align*}
		\Delta_\chi^{s/2} + V
	\end{align*}
	on $L^2( \mu_\chi)$ and obtains existence of a domain of selfadjointness for it contained in $L^2_{s/2}(\mu_\chi)$. This argument will be used  in the proof of Theorem \ref{teoKato}, for $s=2$.
	\begin{remark}\label{Remark Trudinger indep of char}
		Let $s >0$.
		If a measurable function $V$ on $\mathcal{G}$  is form  bounded with   respect to $\Delta_\chi^{s/2}$ for some character $\chi$, then it satisfies the same property for any character. Indeed,  assume $V$ satisfies \eqref{Definition of potential bounded wrt subLaplacian} and let $\eta$ be a character on $\mathcal{G}$. Then, if $\psi \in C^\infty_c$,
		\begin{align*}
			\lVert  \sqrt{\abs{V}} \psi \rVert_{2,\eta}^2 &= \lVert  \sqrt{\abs{V}} \sqrt{\eta \chi^{-1}}\psi  \rVert_{2,\chi}^2
			\leq \epsilon  \Vert \Delta_\chi^{s/4} (\sqrt{\eta \chi^{-1}}\psi) \rVert_{2, \chi }^2 + C _\epsilon\lVert (\sqrt{\eta \chi^{-1}}\psi) \rVert_{2, \chi }^2\\
			& \leq \epsilon  \Vert  \sqrt{\eta \chi^{-1}}\psi \rVert_{L^2_{s/2}(\mu_\chi)}^2 + C_\epsilon\lVert \psi \rVert_{2, \eta }^2.
		\end{align*}
		By \cite[Proposition 3.5]{TB:Sobolev Embeddings}, $\Vert  \sqrt{\eta \chi^{-1}}\psi \rVert_{L^2_{s/2}(\mu_\chi)}  \simeq \Vert  \psi \rVert_{L^2_{s/2}(\mu_\eta)}$, so that, for some $K, K_\epsilon >0$,
		\begin{align*}
			\lVert  \sqrt{\abs{V}} \psi \rVert_{2,\eta}^2 \leq K \epsilon  \Vert  \psi \rVert_{L^2_{s/2}(\mu_\eta)}^2 + C_\epsilon\lVert \psi \rVert_{2, \eta }^2 \leq  K \epsilon  \Vert \Delta_\eta^{s/4} \psi \rVert_{2, \eta }^2 + K_\epsilon\lVert \psi \rVert_{2, \eta }^2.
		\end{align*}
	\end{remark}
	We are interested in two particular classes of functions with quadratic form bound zero with respect to the fractional sub-Laplacian. 
	\begin{defin}\label{Definition Trudinger class}
		Let $s >0$. Suppose  $V$ is bounded with relative bound zero with  respect to the fractional sub-Laplacian of order $s$  and that the constant $C_\epsilon$,  appearing in \eqref{Definition of potential bounded wrt subLaplacian}, depends on $\epsilon$ as follows: there exist $\alpha <1$ and $C, B >0$   such that
		\begin{align*}
			C_\epsilon = C e^{B\epsilon^{-\alpha}}, \quad \forall \epsilon \in (0,1].
		\end{align*}
		Then, we call $V$ an \textit{$\alpha$-potential} of order $s$. Moreover, if there exist $C>0$ and $N \in \mathbb{N}$ such that
		\begin{align*}
			C_\epsilon = C \epsilon^{-N}, \quad \forall \epsilon \in (0,1],
		\end{align*}
		then $V$ is said to be in the \textit{Trudinger class} $\mathcal{T}_s$ (or to be a \textit{Trudinger potential} of order $s$).
	\end{defin}
 The definition of Trudinger potential is inspired by \cite{Trudinger}. These   potentials    have also been referred to as potentials satisfying Trudinger's subordination property \cite{MazyaVerb}.
	
	Observe that a Trudinger potential is a $1/2$-potential of same order.	In what follows, we are going to relate  potentials   described in Definition \ref{Definition Trudinger class} to  those  in the Kato classes. In this direction, for $\mathcal{G}=\mathbb{R}^d$ equipped with  Lebesgue measure and  Laplacian, some results are known.  Aizenman and Simon proved in  \cite[Theorem 4.9]{BrownianMotionAizenmanSimon} that   an $\alpha$-potential of order 2  is a Kato potential of order 2, by which   $\mathcal{T}_2 \subset \mathcal{K}_2$. In \cite[Theorem 8]{KatoClassDaviesHinz}, Davies and Hinz used similar arguments  to obtain sufficient conditions for a measurable function on $\mathbb{R}^d$ to be in   $\mathcal{K}_{s}$ for $s \in (0,d)$. We dedicate the rest of this subsection to proving that, on general  $\mathcal{G}$, an $\alpha$-potential of order $s$ is in $\mathcal{K}_s$ for every $s>0$. For this, we need some preliminaries, which are of interest per se. In particular,   we show that the Sobolev norm  of the heat kernel at time $t \in (0,1)$ is bounded from above by a suitable power of $t$. Recall that, if $(X,\mu)$ is a measure space and  $f \in L^1(\mu) \cap L^\infty(\mu)$, then $f \in L^p(\mu)$ for every $p >1$ with
	\begin{align}\label{Lemma on measure space Lp norm}
		\lVert f \rVert_{L^p(\mu)} \leq \lVert f \rVert_{L^1(\mu)}^{1/p} \lVert f \rVert_{L^\infty(\mu)}^{1-1/p},
	\end{align}
	as can be seen by applying the decomposition $|f| = |f|^{1/p}|f|^{1-1/p}$.
	\begin{lem}\label{propBoundptNorm}
		Let  $\eta$ be a character on $\mathcal{G}$ and let $J \in \bm{\ell}^m$ for $m \in \mathbb{N}$. Then, for every $p \in [1, \infty]$, there exists $C_p>0$ such that
		\begin{align*}
			\lVert X_J p_t^\chi \rVert_{p,\eta} \leq C_p t^{-\frac{d}{2}\left( 1- \frac{1}{p}\right)}t^{-\frac{m}{2}}, \quad \forall t \in (0,1).
		\end{align*}
	\end{lem}\begin{proof}
		It suffices to show that there exist $C,C'>0$ such that for every $t \in (0,1)$
		\begin{align}\label{Bounds on L1 and Linf norm pt}
			\lVert X_J p_t^\chi \rVert_{1, \eta} \leq C t^{-m/2}, \quad    \lVert X_J p_t^\chi \rVert_{\infty} \leq C' t^{-(d+m)/2}.
		\end{align}
		In fact, if this is the case, given $p >1$,  \eqref{Lemma on measure space Lp norm} implies that
		\begin{align*}
			\lVert X_J p_t^\chi \rVert_{p, \eta}& \leq     \lVert X_J p_t^\chi \rVert_{1, \eta}^{1/p} \lVert X_J p_t^\chi \rVert_{\infty}^{1-1/p}\\
			&\leq C^{1/p} t^{-m/(2p)}C'^{1-1/p}t^{-\frac{d+m}{2}\left( 1- \frac{1}{p}\right)}\\
			&= C_p t^{-\frac{d}{2}\left( 1- \frac{1}{p}\right)}t^{-\frac{m}{2} \left( \frac{1}{p} + 1 -  \frac{1}{p} \right)} = C_p t^{-\frac{d}{2}\left( 1- \frac{1}{p}\right)}t^{-\frac{m}{2}},
		\end{align*}
		where $C_p = C^{1/p}C'^{1-1/p}.$
		
		By  \ref{Small time left derivative bounds},     for appropriate constant $ b >0$, given  $t \in (0,1)$ and $x \in \mathcal{G}$,
		\begin{align*}
			\abs{X_Jp_t^\chi(x)} \leq C t^{-(d+m)/2}  e^{-b \abs{x}^2/t} \leq  C t^{-(d+m)/2} ,
		\end{align*}
		i.~e.~the second estimate in \eqref{Bounds on L1 and Linf norm pt}.     This also gives us that
		\begin{align*}
			\lVert X_J p_t^\chi \rVert_{1, \eta} \lesssim t^{-(d+m)/2} \int_\mathcal{G} e^{-b\abs{x}^2/t}\eta(x) \,d\lambda(x).
		\end{align*}
		Arguing as in the proof of  \ref{Small time left derivative bounds}, for some $\Gamma , b'>0$,
		\begin{align*}
			e^{-b\abs{x}^2/t}\eta(x) \lesssim     e^{-b\abs{x}^2/t} e^{\Gamma\abs{x}} \lesssim  e^{-b'\abs{x}^2/t}, \qquad \forall x \in \mathcal{G},\quad\forall t \in (0,1).
		\end{align*}
		Then,
		\begin{align}\label{L1 bound of XJp}
			\nonumber    \lVert X_Jp_t^\chi \rVert_{1, \eta} &\lesssim  t^{-(d+m)/2} \int_\mathcal{G}  e^{-b'\abs{x}^2/t} \,d\lambda(x) \\
			\nonumber    &= t^{-(d+m)/2} \left[  \int_{B_{\sqrt{t}}} e^{-b'\abs{x}^2/t} \,d\lambda(x) + \sum_{j=0}^{\infty} \int_{B_{\sqrt{t}2^{j+1}} \setminus B_{\sqrt{t}2^{j}} } e^{-b'\abs{x}^2/t} \,d\lambda(x)\right]\\
			&\lesssim t^{-(d+m)/2} \left[ t^{d/2} + \sum_{j=0}^{\infty} \int_{B_{\sqrt{t}2^{j+1}} \setminus B_{\sqrt{t}2^{j}} } e^{-b'\abs{x}^2/t} \,d\lambda(x)\right].
		\end{align}
		For every $j \in \mathbb{N}$
		\begin{align*}
			\int_{B_{\sqrt{t}2^{j+1}} \setminus B_{\sqrt{t}2^{j}} } e^{-b'\abs{x}^2/t} \,d\lambda(x) &\leq e^{-b't2^{2j}/t} e^{D\sqrt{t}2^{j+1}}  (\sqrt{t}2^{j+1})^d\\
			&\leq t^{d/2} 2^{d(j+1)} e^{2^j(2D\sqrt{t} -b' 2^j)} \leq t^{d/2} 2^{d(j+1)} e^{2^j(2D -b' 2^j)},
		\end{align*}
		by which
		\begin{align*}
			\sum_{j=0}^{\infty} \int_{B_{\sqrt{t}2^{j+1}} \setminus B_{\sqrt{t}2^{j}} } e^{-b'\abs{x}^2/t} \,d\lambda(x) \leq     t^{d/2} \sum_{j=0}^{\infty}   2^{d(j+1)} e^{2^j(2D -b' 2^j)},
		\end{align*}
		where the series converges and does not depend on $t$. Then, by \eqref{L1 bound of XJp}, the first estimate in \eqref{Bounds on L1 and Linf norm pt} follows and the proof is done.
	\end{proof}
	
	\begin{cor}\label{Bound via powers of t of Sobolev norm of pt}
		Suppose that  $ \eta$ is a character on $\mathcal{G}$ and $s >0$, $p>1$. Then, for $t \in (0,1)$,
		\begin{align*}
			\lVert p_t^\chi \rVert_{L^p_{s}(\mu_\eta)} \lesssim t^{-\frac{d}{2}\left( 1- \frac{1}{p}\right)-\frac{s}{2}}.
		\end{align*}
	\end{cor}
	\begin{proof}
		Firstly assume that $n:= s \in \mathbb{N}$, so that, by \cite[Proposition 3.3]{TB:Sobolev Embeddings} and Lemma \ref{propBoundptNorm},
		\begin{align*}
			\lVert p_t^\chi \rVert_{L^p_{n}(\eta)} \simeq \sum_{J \in \bm{\ell}^m,  m \leq n} \Vert X_J p_t^\chi \rVert_{p, \eta } \lesssim \sum_{J \in \bm{\ell}^m,  m \leq n} t^{-\frac{d}{2}\left( 1- \frac{1}{p}\right)}t^{-\frac{m}{2}} \lesssim t^{-\frac{d}{2}\left( 1- \frac{1}{p}\right)}t^{-\frac{n}{2}}.
		\end{align*}
		If $s \notin \mathbb{N}$, let $n \in \mathbb{N}$ and $\theta \in (0,1)$ be such that $s = n+ \theta = (1-\theta) n +\theta (n+1)$. By \cite[Lemma 3.1 (i)]{TB:Sobolev Embeddings},
		\begin{align*}
			\lVert p_t^\chi \rVert_{L^p_{s}(\mu_\eta)} \lesssim t^{-\frac{d}{2}\left( 1- \frac{1}{p}\right)}t^{-\frac{n(1-\theta)}{2}} t^{-\frac{(n+1)\theta}{2}} =t^{-\frac{d}{2}\left( 1- \frac{1}{p}\right)} t^{-\frac{s}{2}},
		\end{align*}
		as desired.
	\end{proof}
	We can now prove that $\alpha$-potentials are in the Kato class. Set $\mathcal{L} := \Delta_1$.
	\begin{prop}\label{Proposition Trudinger implies Kato}
		Let $s >0$ and suppose $\alpha <1$.  Then, an $\alpha$-potential of order $s$ is a Kato potential of order $s$. In particular, $\mathcal{T}_s \subset   \mathcal{ K}_s$.
	\end{prop}
	\begin{proof}
		Assume $s \leq d$. We need to prove that
		\begin{align*}
			\abs{V} * (\omega_s \mathds{1}_{B_r}  )(x) \to 0, 
		\end{align*}
		as $r \to 0^+, \text{ uniformly with respect to  } x \in \mathcal{G}$.	Firstly note that, if $x \in B_{r^2}$ with  $r \in (0,1]$, setting $p_t := p_t^\chi$ for notational convenience,
		\begin{align}\label{omegas bounded above by integral of heat kernel}
			\omega_s(x) \lesssim \int_0^{r^2} t^\beta p_t^2(x)dt, \quad \beta = s/2 + d/2 -1.
		\end{align}
		In fact, in these assumptions, by \ref{Lemma pt estimates} and  as in \eqref{Integral of power and exponential bounds},
		\begin{align*}
			\int_0^{r^2} t^\beta p_t^2(x)dt \geq C \int_0^{r^2} t^\beta(t^{-d/2} e^{-c_2 \abs{x}^2/t} )^2dt \simeq   \abs{x}^{s-d} \int_0^{r^2/\abs{x}^2} w^{(s-d)/2 -1} e^{-2c_2 /w}  dw.
		\end{align*}
		Since $\abs{x} \leq r^2$, we can argue as in the proof of Proposition \ref{BoundsAboveBelowG} (see also Remark \ref{Remark on local bounds on G depending on c}), so that \eqref{omegas bounded above by integral of heat kernel} follows.     Now, since $\omega_s \mathds{1}_{B_{r^2}}$ is symmetric, by Fubini's theorem,
		\begin{align}\label{SimonTypeBoundIneq}
			\abs{V} * (\omega_s \mathds{1}_{B_{r^2}}  )(x) &= \int_\mathcal{G} \abs{V(y)}\omega_s(x^{-1}y) \mathds{1}_{B_{r^2}}(x^{-1}y) d\lambda(y) \lesssim \int_\mathcal{G} \abs{V(y)}    \int_0^{r^2} t^\beta p_t^2(x^{-1}y)dt  d\lambda(y)\\
			\nonumber    &= \int_0^{r^2} t^\beta  \int_\mathcal{G} \abs{V(y)}     (L_{x^{-1}}p_t(y) )^2 d\lambda(y)dt = \int_0^{r^2} t^\beta   \langle  \abs{V} \psi, \psi \rangle_\lambda dt,
		\end{align}
		where $\psi = L_{x^{-1}}p_t$. Since $V$ is an $\alpha$-potential of order $s$, for every $t \leq r^2$, we can choose $\epsilon = \epsilon(t) \in (0,1]$ to have
		\begin{align}\label{Ttrudinger}
			\langle \abs{V} \psi, \psi \rangle_\lambda \leq \epsilon(t) \Vert \mathcal{L}^{s/4}p_t \rVert_{2}^2 + C e^{B\epsilon(t)^{-\alpha}} \lVert p_t \rVert_{2}^2,
		\end{align}
		since $\lambda$ and $\mathcal{L}^{s/4}$ are left invariant.  By Lemma \ref{propBoundptNorm} and by Corollary \ref{Bound via powers of t of Sobolev norm of pt}
		\begin{align*}
			\lVert p_t \rVert_{2}^2 \lesssim t^{-d/2}, \qquad
			\Vert \mathcal{L}^{s/4}p_t \rVert_{2}^2 \lesssim \lVert p_t \rVert_{L^2_{s/2}(\lambda)}^2 \lesssim t^{-(d+s)/2}.
		\end{align*}
		This implies that \eqref{Ttrudinger} becomes
		\begin{align*}
			\langle \abs{V} \psi, \psi \rangle_\lambda \lesssim \epsilon(t) t^{-(s+d)/2} + C e^{B\epsilon(t)^{-\alpha}} t^{-d/2}.
		\end{align*}
		By  \eqref{SimonTypeBoundIneq}, to conclude that $V \in \mathcal{K}_{s}$, it is sufficient to show that, for appropriate choices of $\epsilon(t)$,
		\begin{align*}
			\int_0^{r^2} t^\beta
			[\epsilon(t) t^{-(s+d)/2} + C e^{B\epsilon(t)^{-\alpha}} t^{-d/2}]\,dt
		\end{align*}
		is convergent. If we recall the definition of $\beta$, this is
		\begin{align*}
			\int_0^{r^2}  [\epsilon(t) t^{-1} + C e^{B\epsilon(t)^{-\alpha}} t^{s/2-1}] \,dt.
		\end{align*}
		Thus, by taking $\epsilon(t) = \abs{\log t}^{-\gamma}$ for $\gamma > 1$, the integral converges and the statement follows.
		
		If $s >d$, we can argue as above with $r=1$.
	\end{proof}
	In Theorem \ref{Consequences of key estimate} in Subsection \ref{SectionKeyEstimate}  we shall prove a sharp converse of Proposition \ref{Proposition Trudinger implies Kato}.

	\subsection{Form boundedness of Kato and Schechter classes }\label{SectionKeyEstimate}
In 	this subsection  we prove Theorem \ref{MainTheoremBessel} below, an extension and refinement of   \cite[Theorem 7.3]{Spectra:tesi}. We   also  derive  Lemma \ref{Lem Kato potentials are form bounded} and Theorem \ref{Consequences of key estimate}, which can be viewed as consequences of 
	Theorem \ref{MainTheoremBessel}, at least under appropriate assumptions on $s>0$. That being said,  for both results  only the arguments in  Proposition  \ref{BesselPropInequ1} are necessary, so the reader   interested exclusively in Lemma \ref{Lem Kato potentials are form bounded} and Theorem  \ref{Consequences of key estimate} may skip Theorem \ref{MainTheoremBessel}. 
	
	As mentioned before, our integration by parts technique employed in the proof of Theorem \ref{MainTheoremBessel} enables us to keep track of the dependence on $\epsilon$ of $C_\epsilon$ in \eqref{disugSpectra} (see Remark \ref{Dependence on epsilon of C}), which is not possible if one applies  Plancherel's theorem, as done in \cite{Spectra:tesi}. 
	\begin{thm}\label{MainTheoremBessel}
		Suppose $s >0$ and let $\epsilon \in (0,1]$. Then, there are constants $K, C_\epsilon \in (0, \infty)$ such that, if $ q \in \mathcal{N}_{2s}$, for every $v \in L^2_s(\mu_\chi)$,
		\begin{align}\label{disugSpectra}
			\lVert qv \rVert_{2, \chi }^2 \leq K\mathcal{N}_{2s,\epsilon}(q) \lVert v \rVert^2_{L^2_s(\mu_\chi )} +C_\epsilon \mathcal{N}_{2s,\epsilon}(q)\lVert v \rVert_{2, \chi }^2.
		\end{align}
		The constant $C_\epsilon$ depends on $\epsilon$, while $K$ does not.
	\end{thm}
By Theorem \ref{MainTheoremBessel},  the square of a Schechter potential of order $2s$ is form bounded (with bound not necessarily zero) with respect to $\Delta_\chi^s.$

	If Theorem \ref{MainTheoremBessel} holds for the character $\chi$, by \cite[Proposition 3.5]{TB:Sobolev Embeddings} it holds for any character (see Remark \ref{Remark Trudinger indep of char}).  However,  instead of taking $\chi \equiv 1$, we keep the character general in the proof, as this allows us to highlight the use of $\eqref{InversionG}$. Still, to simplify the notation,  for the proof  we denote  $G_{s,\chi}^c$ by $G_{s}^c$.  
	
We make a few  remarks in anticipation of our  integration by parts  method.      Let  $k \in \mathbb{N}$ and $ c>0$. Then, if $f,g \in C^\infty_c$,
	\begin{align}\label{LeftLaplacianMovementInConv}
		(\Delta_\chi + cI)^kf * g =  f * (D_{\chi}^R +c I)^kg,
	\end{align}
	where
	\begin{align*}
		D_{\chi} := - \sum_{j = 1}^{\ell }(X_j + d_j)^2 -c_j(X_j + d_j).
	\end{align*}
	In fact, by Lemma \ref{MovingDiffInConv} for $m=1,2$ and since the convolution is bilinear,
	\begin{align*}
		(\Delta_\chi + cI)f * g &= -\sum_{j = 1}^\ell X_j^2 f * g -\sum_{j = 1}^\ell c_jX_j f * g + cf * g \\
		&= -\sum_{j = 1}^\ell f * (X_j^R - d_j)^2g -\sum_{j = 1}^\ell  f * c_j (X_j^R - d_j)g + f* cg\\
		&= f * (D_{\chi}^R + cI) g
	\end{align*}
	(see \eqref{DefofDRviaD}).    We obtain \eqref{LeftLaplacianMovementInConv} for $k >1$ by repeatedly applying the above argument. Now, since   $(D_\chi^R + cI)^k$ is right invariant of order $2k$,  for appropriate $a_J \in \mathbb{R}$,
	\begin{align}\label{Dchik explicit}
		(D_\chi^R + cI)^k = \sum_{\abs{J}\leq 2k}a_J X_J^R.
	\end{align}
	Then, if $f,h,g$ are as in Lemma \ref{LemMovimentoProdScal},
	\begin{align}\label{Movement of DchiR which becomes Pkflat}
		\nonumber    \langle f * (D_\chi^R + cI)^kg, h \rangle_{\chi} &= \sum_{\abs{J}\leq 2k}a_J  \langle f * X_J^Rg, h  \rangle_{\chi} = \sum_{\abs{J}\leq 2k}a_J (-1)^{\abs{J}} \langle f , h* X_J^\flat \overline{g} \rangle_{\chi} \\
		&= \langle f, h*     P_{k}^\flat \overline{g} \rangle_{\chi},
	\end{align}
	where
	\begin{align*}
		P_{k} := \sum_{\abs{J}\leq 2k}a_J (-1)^{\abs{J}} X_J
	\end{align*}
	is a left invariant operator of order $2k$.
	
	Let $n \in \mathbb{N}$ and take $g_i \in C^\infty_c$ for every $ i \in \set{1, \dots,n}$  such that $g_i^\vee = \chi g_i$. We have
	\begin{align}\label{InversionOfngs}
		(g_1 *\dots * g_n )^\vee = g_n^\vee *\dots * g_1^\vee = (\chi g_n) *\dots * (\chi g_1) = \chi (g_n * \dots * g_1).
	\end{align}
	\begin{lem}\label{Inverse of long H}
		Suppose $g_1, g_2 \in C^\infty_c$ are such that $g_i^\vee = \chi g_i$ for $i \in \set{1,2}$. Then, for every $c >0$ and $k \in \mathbb{N}$, the function
		\begin{align*}
			H :=  P_k^\flat g_1*g_2*(D_\chi^R + cI)^kg_1
		\end{align*}
		satisfies
		\begin{align*}
			H^\vee = \chi H.
		\end{align*}
	\end{lem}
	\begin{proof}
		We have that
		\begin{align*}
			H^\vee = ((D_\chi^R + cI)^kg_1)^\vee * g_2^\vee * (P_k^\flat g_1)^\vee.
		\end{align*}
		By \eqref{Dchik explicit} and item \eqref{LeftDiffOfInverse} in Lemma \ref{Lem 4 conditions left and right vect fields},
		\begin{align*}
			((D_\chi^R + cI)^kg_1)^\vee = \sum_{\abs{J}\leq 2k}a_J (X_J^Rg_1)^\vee = \sum_{\abs{J}\leq 2k}a_J (-1)^{\abs{J}}X_J(g_1^\vee).
		\end{align*}
		Since $g_1^\vee = \chi g_1$,
		\begin{align*}
			((D_\chi^R + cI)^kg_1)^\vee  = \chi \sum_{\abs{J}\leq 2k}a_J (-1)^{\abs{J}}X_J^\flat g_1 = \chi P_k^\flat g_1.
		\end{align*}
		Recalling  \eqref{TildeOperator}, one can similarly show that
		\begin{align*}
			(P_k^\flat g_1)^\vee = \chi     (D_\chi^R + cI)^kg_1.
		\end{align*}
		Then, since $g_2^\vee = \chi g_2$,
		\begin{align*}
			H^\vee = (\chi P_k^\flat g_1) * \chi g_2 * (\chi     (D_\chi^R + cI)^kg_1) = \chi ( P_k^\flat g_1 *  g_2 *     (D_\chi^R + cI)^kg_1) = \chi H,
		\end{align*}
		as desired.
	\end{proof}
	We now come  to  the proof of Theorem \ref{MainTheoremBessel}, which will occupy the remainder of this section. Note that, by 	\eqref{Sobolev norm equiv to norm of translated Lapl}  and \eqref{Lem convolution with G one to one}, for sufficiently large $c>0$ estimate \eqref{disugSpectra}    is equivalent to
	\begin{align}\label{disugSpectra2}
		\lVert q(u * G_{s}^c) \rVert^2_{2,\chi} \leq K\mathcal{N}_{2s,\epsilon}(q) \lVert u \rVert^2_{2,\chi} + C_\epsilon \mathcal{N}_{2s,\epsilon}(q)\lVert u*G_{s}^c \rVert^2_{2,\chi}, \quad \forall u \in L^2(\mu_\chi).
	\end{align}
	If we prove   \eqref{disugSpectra2}  for even larger $c $ if necessary, we obtain Theorem \ref{MainTheoremBessel}. To do this, we need a smooth localized  family $(\psi_\epsilon)_{0< \epsilon \leq 1}$ as in Definition  \ref{Defin smooth loc cut-off f}.
	
	Define accordingly
	\begin{itemize}
		\item $G_{s,\epsilon} = \psi_\epsilon G_{s}^c$;
		\item $G_{s,\epsilon}^c= (1-\psi_\epsilon)G_{s}^c.$
	\end{itemize}
	We will see that the dependence  on $c$ is more involved in $G_{s,\epsilon}^c$ than in $G_{s,\epsilon}$. This justifies the omission of $c$ in the notation. Moreover, for later use, note that, since $G_{s}^c$ is smooth on $\mathcal{G} \setminus \set{e}$ and $ \psi_\epsilon = 1 $ on $B_{\sigma \epsilon}$, we have that  $G_{s,\epsilon}^c$ is smooth on $\mathcal{G}$ and zero on $B_{\sigma \epsilon}$.  Finally, since $\psi_\epsilon$ is symmetric on  $\mathcal{G}$, both $G_{s,\epsilon}$ and $G_{s,\epsilon}^c$   satisfy the inverse relation  \eqref{InversionG}.
	
	As $G_{s}^c = G_{s,\epsilon} +G_{s,\epsilon}^c$, if we show that, for sufficiently large $c >0$,
	\begin{align}\label{triangle1}
		\lVert q(u * G_{s,\epsilon}) \rVert^2_{2,\chi}  \lesssim \mathcal{N}_{2s,\epsilon}(q) \lVert u \rVert^2_{2,\chi}, \quad \forall u \in L^2(\mu_\chi)
	\end{align}
	and
	\begin{align}\label{triangle2}
		\lVert q(u * G_{s,\epsilon}^c) \rVert^2_{2,\chi}  \leq  C_\epsilon \mathcal{N}_{2s,\epsilon}(q)\lVert u*G_{s}^c \rVert^2_{2,\chi},  \quad \forall u \in L^2(\mu_\chi),
	\end{align}
	then	\eqref{disugSpectra2} follows by the triangle inequality. Thus, in the following propositions we prove that \eqref{triangle1} and \eqref{triangle2} hold for appropriate $c >0$.
	\begin{prop}\label{BesselPropInequ1}
		Let $s>0$ and take $q \in \mathcal{N}_{2s}.$ If $c > \omega$, where $\omega$  satisfies  \ref{Bounds on left deriv of pt} for $m =0$,   there exists $K>0$ such that
		\begin{align*}
			\lVert q(u * G_{s,\epsilon}) \rVert^2_{2,\chi} \leq K \mathcal{N}_{2s,\epsilon}(q) \lVert u \rVert^2_{2,\chi}, \qquad \forall u \in L^2(\mu_\chi), \quad \forall \epsilon \in (0,1].
		\end{align*}
	\end{prop}
	
	\begin{proof}
		Assume $s$ and $q$ are as in the statement.     Consider    for $v \in C^\infty_c$
		\begin{align*}
			\int_\mathcal{G} q (u * G_{s,\epsilon}) \overline{v}\, d\mu_{\chi}.
		\end{align*} Notice that  $q$ and $G_{s,\epsilon}$ are realvalued. If Fubini's theorem holds (or for sufficiently large $c$), by \eqref{InversionG} and \eqref{MovementOfGScalProduct},
		\begin{align*}
			\int_\mathcal{G} q (u * G_{s,\epsilon}) \overline{v}\, d\mu_{\chi} =    	\int_\mathcal{G} u [ (q \overline{v})  * G_{s,\epsilon}] \, d\mu_{\chi}.
		\end{align*}
		Applying Cauchy--Schwarz's inequality,
		\begin{align*}
			\abs{	\int_\mathcal{G} u [ (q \overline{v})  * G_{s,\epsilon}] \, d\mu_{\chi} }  \leq  	\int_\mathcal{G}| u ||(q \overline{v})  * G_{s,\epsilon}| \, d\mu_{\chi} \leq   \lVert u \rVert_{2,\chi} \left(\int_\mathcal{G}|(q \overline{v})  * G_{s,\epsilon}|^2 \, d\mu_{\chi}\right)^{1/2}.
		\end{align*}
		Thus, to conclude the proof, it is sufficient to show that
		\begin{align}\label{Bound of convolution thanks to which we conclude}
			\int_\mathcal{G}|(q \overline{v})  * G_{s,\epsilon}|^2 \, d\mu_{\chi} \leq K  \mathcal{N}_{2s,\epsilon}(q) \lVert v \rVert^2_{2,\chi}.
		\end{align}
		Exactly as before, under the assumptions of Fubini's theorem,  \eqref{MovementOfGScalProduct} implies
		\begin{align*}
			\int_\mathcal{G}|(q \overline{v})  * G_{s,\epsilon}|^2 \, d\mu_{\chi} = \int_\mathcal{G} (qv)[ (q\overline{v}) * G_{s,\epsilon} * G_{s,\epsilon}]\,d\mu_{\chi}.
		\end{align*}
		Define $H= G_{s,\epsilon} * G_{s,\epsilon}$ and notice that $H \geq 0$.  Then
		\begin{align}\label{HArgument}
			&\left(	\int_\mathcal{G} (qv)[ (q\overline{v}) * H]\,d\mu_{\chi} \right)^2\\
			\nonumber    &= \left(\int_{\mathcal{G}}  \int_{\mathcal{G}} H(x^{-1}y)q(y)v(y)q(x)\overline{v}(x)d\lambda(x)\,d\mu_\chi(y)\right)^2\\
			\nonumber    &\leq \left(\int_{\mathcal{G}}  \int_{\mathcal{G}} H(x^{-1}y)\abs{q(y)}\abs{v(y)}\abs{q(x)}\abs{v(x)}d\lambda(x)\,d\mu_\chi(y)\right)^2.
		\end{align}
		Applying Cauchy--Schwarz twice (firstly on $L^2(\lambda)$ and then on $L^2(\mu_\chi)$) and by Fubini's theorem,
		\begin{align*}
			&	\left(	\int_\mathcal{G} (qv)[ (q\overline{v}) * H]\,d\mu_{\chi} \right)^2\\
			&\leq  \left(\int_{\mathcal{G}} \left(\int_{\mathcal{G}}H(x^{-1}y) \abs{q(x)}^2\abs{v(y)}^2d\lambda(x)\right)^{1/2} \left(\int_{\mathcal{G}}H(x^{-1}y) \abs{q(y)}^2\abs{v(x)}^2d\lambda(x)\right)^{1/2}d\mu_\chi(y)\right)^2\\
			&\leq \left(\int_{\mathcal{G}}  \int_{\mathcal{G}} H(x^{-1}y) \abs{q(x)}^2\abs{v(y)}^2d\lambda(x) \,d\mu_\chi(y) \right)\left(\int_{\mathcal{G}}  \int_{\mathcal{G}} H(x^{-1}y) \abs{q(y)}^2\abs{v(x)}^2d\lambda(x) \,d\mu_\chi(y)\right)\\
			&= \left(\int_{\mathcal{G}} \abs{v(y)}^2 [\abs{q}^2 * H](y)  \,d\mu_\chi(y)\right) \int_{\mathcal{G}}\abs{v(x)}^2  \int_{\mathcal{G}} H(x^{-1}y)  \abs{q(y)}^2 \,d\mu_\chi(y) d\lambda(x).
		\end{align*}
		Since $G_{s,\epsilon}$ satisfies \eqref{InversionG}, by applying \eqref{InversionOfngs} for $n = 2$  to $g_1 = g_2 = G_{s,\epsilon}$, we obtain
		\begin{align*}
			H^\vee = \chi H.
		\end{align*}
		This implies that
		\begin{align*}
			& 		\int_\mathcal{G}|(q \overline{v})  * G_{s,\epsilon}|^2 \, d\mu_{\chi}  \leq   \int_\mathcal{G} \abs{v(x)}^2 [\abs{q}^2 * H](x)  \,d\mu_\chi(x) .
		\end{align*}
		If we show that, for every $x \in \mathcal{G}$, $ [\abs{q}^2 * H](x) \leq K \mathcal{N}_{2s,\epsilon}(q)$, we obtain precisely \eqref{Bound of convolution thanks to which we conclude}. Note that, by definition of $H$ and since $G_{s,\epsilon}$ is supported in $B_{\epsilon/2}$, if $x \in \mathcal{G}$ is such that $\abs{x} > \epsilon$, then $H(x) = 0$. Moreover, since $G_{s,\epsilon} \leq G_{s}^c$,
		\begin{align*}
			H  \leq G_{s}^c * G_{s}^c = G_{2s}^c.
		\end{align*}
		We then have, by Proposition \ref{BoundsAboveBelowG},
		\begin{align*}
			\abs{q}^2 * H \leq \abs{q}^2 * G_{2s}^c \mathds{1}_{B_\epsilon} \leq K [\abs{q}^2 * \omega_{2s} \mathds{1}_{B_\epsilon}] \leq K \mathcal{N}_{2s,\epsilon}(q),
		\end{align*}
		which ends the proof.
	\end{proof}
	We now prove that \eqref{triangle2} holds for some $c >0,$ which will require some work.
	\begin{prop}\label{CENTRALPROP}
		Let $s>0$ and    suppose  $ q \in \mathcal{N}_{2s}$. Then, for sufficiently large $c$ depending on $\chi$ and on $s$,
		\begin{align}\label{BigIneq1}
			\lVert q(u * G_{s,\epsilon}^c) \rVert^2_{2,\chi} \leq  C \mathcal{N}_{2s,\epsilon}(q)\lVert u*G_{s}^c \rVert^2_{2,\chi}, \quad \forall u \in L^2(\mu_\chi),
		\end{align}
		for appropriate positive constant $C$ depending on $\epsilon$, $\chi$, $s$ and $c$.
	\end{prop}
	\begin{proof}
		Fix $s, \epsilon$ and $q$ as in the statement.
		We begin by noting that, for every $c'>0$,
		\begin{align*}
			\lVert u*G_{s}^c \rVert_{2,\chi} = \lVert (\Delta_\chi + cI)^{-s/2} u\rVert_{2,\chi}  \simeq_{c,c'} \lVert (\Delta_\chi + c'I)^{-s/2}u \rVert_{2,\chi}   = \lVert u*G_{s}^{c'} \rVert_{2,\chi}, \quad \forall u \in L^2(\mu_\chi),
		\end{align*}
		since  for every $c,c' >0$ the multiplier defined by $m(\xi) = \frac{\xi + c'}{\xi + c}$ is bounded  on $[0, \infty)$ with bounded inverse. This means we can prove the proposition by replacing inequality \eqref{BigIneq1} in the statement with
		\begin{align}\label{NewOldIneq}
			\lVert q(u * G_{s,\epsilon}^c) \rVert^2_{2,\chi} \leq  C_\epsilon \mathcal{N}_{2s,\epsilon}(q)\lVert u*G_{s}^{c'} \rVert^2_{2,\chi}, \quad \forall u \in L^2(\mu_\chi),
		\end{align}
		for some $c'>0$.
		
		By  \eqref{Lem convolution with G one to one}, for  $c'$ sufficiently large,   \eqref{NewOldIneq}   is equivalent to
		\begin{align}\label{NewNewOldIneq}
			\lVert q[((\Delta_\chi + c'I)^{s/2} f )* G_{s,\epsilon}^c] \rVert^2_{2,\chi} \leq  C \mathcal{N}_{2s,\epsilon}(q)\lVert f \rVert^2_{2,\chi}, \quad \forall f \in L^2_s(\mu_\chi).
		\end{align}
		The main  idea is to prove \eqref{NewNewOldIneq} by moving the action of the differential operators from $f$ onto $G_{s,\epsilon}^c$, which is smooth on $\mathcal{G}$ and zero on  $B_{\sigma\epsilon}$.  This approach allows us to take advantage of the cancellations, which would be lost if we were to make  direct use of pointwise estimates.
		
		We firstly treat the case of $s \in (0, \infty) \setminus 2 \mathbb{N}$. Let $k$ be the smallest integer strictly greater than $s/2$. For $f \in L^2_s(\mu_\chi)$ and $c'$  as above, 
		\begin{align*}
			(\Delta_\chi + c'I)^{s/2} f= (\Delta_\chi + c'I)^k (\Delta_\chi + c'I)^{s/2-k}f = (\Delta_\chi + c'I)^k (f * G_{2k-s}^{c'}) \in L^2(\mu_\chi).
		\end{align*}
		Then  \eqref{NewNewOldIneq} becomes
		\begin{align}\label{inequalityWithf}
			\lVert q([(\Delta_\chi + c'I)^k (f * G_{2k-s}^{c'})] * G_{s,\epsilon}^c) \rVert^2_{2,\chi} \leq  C \mathcal{N}_{2s,\epsilon}(q)\lVert f \rVert^2_{2,\chi}, \quad \forall f \in L^2_s(\mu_\chi).
		\end{align}
		We may assume $f \in C^\infty_c$. 	By the properties of  $G_{s,\epsilon}^c$,    by Lemma \ref{MovingDiffInConv} and by \eqref{LeftLaplacianMovementInConv}
		\begin{align*}
			[(\Delta_\chi + c'I)^k (f * G_{2k-s}^{c'})] * G_{s,\epsilon}^c = f * G_{2k-s}^{c'}* (D_\chi^R + c'I)^k {G_{s,\epsilon}^c},
		\end{align*}
		if $c$ and $c'$ are sufficiently large, depending on $\chi$ and on $s$ (or in the assumptions of Fubini's theorem). 	Therefore,  \eqref{inequalityWithf} becomes
		\begin{align}\label{LastIneqEquivTOPropSchechter}
			\lVert q(f * G_{2k-s}^{c'}* (D_\chi^R + c'I)^k {G_{s,\epsilon}^c} ) \rVert^2_{2,\chi} \leq  C \mathcal{N}_{2s,\epsilon}(q)\lVert f \rVert^2_{2,\chi},\quad \forall f \in C^\infty_c.
		\end{align}
		To estimate the norm on the left in \eqref{LastIneqEquivTOPropSchechter}, we proceed as in Proposition \ref{BesselPropInequ1}. From this point forward, for the sake of clarity, we  a priori use the norm and scalar product notations, which are justified only a posteriori. For $v \in C^\infty_c$, consider 
		\begin{align*}
			\langle q(f * G_{2k-s}^{c'}* (D_\chi^R + c'I)^k {G_{s,\epsilon}^c} ), v\rangle_\chi  =     \langle f * G_{2k-s}^{c'}* (D_\chi^R + c'I)^k {G_{s,\epsilon}^c} ,q v\rangle_\chi.
		\end{align*}
		Since both $G_{s,\epsilon}^c$ and $G_{2k-s}^{c'}$ satisfy condition \eqref{InversionG} and are realvalued, under the assumptions of Fubini's theorem, by \eqref{Movement of DchiR which becomes Pkflat}
		\begin{align*}
			\langle f * G_{2k-s}^{c'}* (D_\chi^R+ c'I)^k {G_{s,\epsilon}^c} ,q v\rangle_\chi& = \langle f * G_{2k-s}^{c'},(q v) * ( P_k^\flat {G_{s,\epsilon}^c}) \rangle_\chi\\
			& = \langle f ,(q v) *   (P_k^\flat {G_{s,\epsilon}^c}) * G_{2k-s}^{c'} \rangle_\chi.
		\end{align*}
		Then, by Cauchy--Schwarz,
		\begin{align*}
			|        \langle f * G_{2k-s}^{c'}* (D_\chi^R + c'I)^k {G_{s,\epsilon}^c} ,q v\rangle_\chi| &= | \langle f ,(q v) *   (P_k^\flat {G_{s,\epsilon}^c}) * G_{2k-s}^{c'} \rangle_\chi |\\
			&\leq \lVert f \rVert_{2, \chi } \lVert    (q v) *  ( P_k^\flat {G_{s,\epsilon}^c}) * G_{2k-s}^{c'}    \rVert_{2, \chi }.
		\end{align*}
		We now move on to prove that for large enough $c$ and  $c'$ and for appropriate  $C>0$
		\begin{align*}
			\lVert (q v) *  ( P_k^\flat {G_{s,\epsilon}^c}) * G_{2k-s}^{c'}       \rVert^2_{2, \chi } \leq  C \mathcal{N}_{2s,\epsilon}(q)   \lVert v \rVert^2_{2,\chi},
		\end{align*}
		which will end the proof of the proposition for the case $s \in (0, \infty) \setminus 2\mathbb{N}
		$.
		
		Consider
		\begin{align*}
			\lVert    (qv) *      (P_k^\flat {G_{s,\epsilon}^c}) * G_{2k-s}^{c'}     \rVert_{2, \chi }^2 &= \langle    (qv) *      (P_k^\flat {G_{s,\epsilon}^c}) * G_{2k-s}^{c'}    ,   (qv) *      (P_k^\flat{G_{s,\epsilon}^c} )* G_{2k-s}^{c'}     \rangle_\chi.
		\end{align*}
		By \eqref{MovementOfGScalProduct} and by \eqref{Movement of DchiR which becomes Pkflat}, if Fubini's theorem holds,
		\begin{align*}
			\lVert    (qv) *      (P_k^\flat {G_{s,\epsilon}^c}) &* G_{2k-s}^{c'}     \rVert_{2, \chi }^2 \\
			&= \langle    (qv)   ,   (qv) *      (P_k^\flat {G_{s,\epsilon}^c}) * G_{2k-s}^{c'} * G_{2k-s}^{c'}    *     (D_\chi^R + c'I)^k {G_{s,\epsilon}^c}   \rangle_\chi \\
			&= \langle    (qv)   ,   (qv) *      (P_k^\flat {G_{s,\epsilon}^c}) * G_{4k-2s}^{c'}    *     (D_\chi^R + c'I)^k {G_{s,\epsilon}^c}   \rangle_\chi.
		\end{align*}
		Let
		\begin{align*}
			H =  (P_k^\flat {G_{s,\epsilon}^c} )* G_{4k-2s}^{c'}    *     (D_\chi^R + c'I)^k {G_{s,\epsilon}^c}  .
		\end{align*}
		By applying Cauchy--Schwarz twice, as in the argument starting from \eqref{HArgument},
		\begin{align*}
			\lVert    (qv) &*      (P_k^\flat{G_{s,\epsilon}^c} )* G_{2k-s}^{c'}     \rVert_{2, \chi }^4
			= \langle qv , (qv) *H \rangle_{\chi}^2\\
			&\leq \int_{\mathcal{G}} \abs{v(y)}^2
			[ \abs{q}^2* \abs{H}] (y) \,d\mu_\chi(y) \int_{\mathcal{G}}\abs{v(x)}^2  \int_{\mathcal{G}}  \abs{H(x^{-1}y)} \abs{q(y)}^2 \,d\mu_\chi(y) d\lambda(x).
		\end{align*}
		By Lemma \ref{Inverse of long H} with $g_1 = G_{s,\epsilon}^c$ and $g_2 = G_{4k-2s}^{c'}$, we obtain $    H^\vee = \chi H$,
		since both functions involved satisfy \eqref{InversionG}. This implies that
		\begin{align}\label{IneqNormaAllaQartaConH}
			\lVert    (qv) *      (P_k^\flat{G_{s,\epsilon}^c}) * G_{2k-s}^{c'}     \rVert_{2, \chi }^2 \leq   \int_{\mathcal{G}}\abs{v(x)}^2                                                          [\abs{q}^2 * \abs{H}] (x)        d\mu_\chi(x)  .
		\end{align}
		As in Proposition \ref{BesselPropInequ1}, if we show that
		\begin{align}\label{Estimate of convolution with H bounded by const and N}
			\abs{q}^2 * \abs{H}  \leq C \mathcal{N}_{2s,\epsilon}(q),
		\end{align} we conclude the proof for $s \in (0, \infty) \setminus 2\mathbb{N}$.     Observe that
		\begin{align*}
			|q|^2 * |H|
			\leq |q|^2 *|  P_k^\flat {G_{s,\epsilon}^c}| * G_{4k-2s}^{c'}    *     |(D_\chi^R + c'I)^k {G_{s,\epsilon}^c} |.
		\end{align*}
		We now estimate  $|  P_k^\flat {G_{s,\epsilon}^c}| $ and  $ |(D_\chi^R + c'I)^k {G_{s,\epsilon}^c} |$. By definition of $G_{s,\epsilon}^{c}$,
		\begin{align*}
			P_k^\flat {G_{s,\epsilon}^c} =  P_k^\flat [(1-\psi_\epsilon)G_{s}^c].
		\end{align*}
		Since the operator $P_k^\flat$ is left invariant of order $2k$, for appropriate $b_J  \in \mathbb{R}$, for every $J \in \ell^m$ and $m \in \set{0, \dots,2k}$,
		\begin{align*}
			P_k^\flat {G_{s,\epsilon}^c} &= \sum_{0 \leq |J|\leq 2k}b_J X_{J } [(1-\psi_\epsilon)G_{s}^c] = b_0(1-\psi_\epsilon)G_{s}^c + \sum_{1 \leq |J|\leq 2k}b_J \sum_{ |J_1|+|J_2| =|J|}(-X_{J_1 } \psi_\epsilon)( X_{J_2}G_{s}^c).
		\end{align*}
		By the triangle inequality and  since  $G_{s,\epsilon}^{c}$ is zero on $B_{\sigma \epsilon}$, it suffices to bound $G_{s}^c$ and  $\abs{X_{J_i}\psi_\epsilon}\abs{X_{I_i}G_{s}^c}$ on $B_{\sigma \epsilon}^c$. By \eqref{BoundsOnDerivatOfPsiepsilon},
		\begin{align*}
			\abs{X_{J_i}\psi_\epsilon} \leq C_{ J_i }  \epsilon^{-| J_i|}.
		\end{align*}
		Moreover, by Proposition \ref{BoundsOnDerivativesLandRofG}, if $c$ is large enough,
		\begin{align*}
			\abs{G_{s}^c} \lesssim e^{-c_1\abs{\cdot}}\kappa_{0}(\sigma \epsilon) \qquad	\abs{X_{I_i}G_{s}^c} \leq C_{I_i}  e^{-c_1\abs{\cdot}} \kappa_{|I_i|}(\sigma \epsilon) \text{ on }B_{\sigma \epsilon}^c,
		\end{align*}
		for appropriate $c_1 >0$ such that $c_1 \to \infty$ as $c \to \infty$. Then, on $B_{\sigma \epsilon}^c$,
		\begin{align*}
			\abs{X_{J_i}\psi_\epsilon}\abs{X_{I_i}G_{s}^c} \leq C_{J_i, I_i } e^{-c_1\abs{\cdot}} \epsilon^{-| J_i|} \kappa_{|I_i|}(\sigma \epsilon).
		\end{align*}
		This implies that, for	  such $c$ and appropriate $c_1>0$,
		\begin{align}\label{DchiOfGBoundedByExp}
			|    P_k^\flat {G_{s,\epsilon}^c} | \leq C_{\chi,s} e^{-c_1|\cdot|} \epsilon^{-N},
		\end{align}
		where $N>0$ depends on $s$.
		
		Now, consider  $    |(D_\chi^R + c'I)^k {G_{s,\epsilon}^c} |$. Since $(D_\chi^R + c'I)^k$ is right invariant of order $2k$, as before,  thanks to   \eqref{BoundsOnRightDerivatOfPsiepsilon} and Proposition \ref{BoundsOnDerivativesLandRofG}, if $c$ is large enough, for appropriate $c_2 >0$,
		\begin{align}\label{DROfGBoundedByExp}
			|(D_\chi^R + c'I)^k {G_{s,\epsilon}^c}| \leq  C_{\chi,s}' e^{-c_2 |\cdot|} \epsilon^{-N} \text{ on }B_{\sigma \epsilon}^c.
		\end{align}
		
		We can thus deduce estimates for $    |q|^2 * | P_k^\flat {G_{s,\epsilon}^c}|$. Note that $q \in \mathcal{N}_{2s,\sigma\epsilon}$. We may assume in \eqref{DchiOfGBoundedByExp}  that $c_1 > 2D$ (otherwise we take a larger $c$). Then, by Lemma \ref{primaUsata},
		\begin{align*}
			|q|^2 * |P_k^\flat {G_{s,\epsilon}^c}|   \leq C_{\chi,s}\epsilon^{-N} [\abs{q}^2 *   e^{-c_1 |\cdot|} \mathds{1}_{B_{\sigma\epsilon}^c}] \leq C_{\chi,s}\epsilon^{-N} \mathcal{N}_{2s,\sigma\epsilon}(q) K_{\sigma\epsilon,c_1}.
		\end{align*}
		For $G_{4k-2s}^{c'}    *   |(D_\chi^R + c'I)^k {G_{s,\epsilon}^c} |$, by \eqref{DROfGBoundedByExp}, for $x \in \mathcal{G}$,
		\begin{align*}
			G_{4k-2s}^{c'}    *     |(D_\chi^R + c'I)^k {G_{s,\epsilon}^c} | (x) \leq C_{\chi,s}'\epsilon^{-N} \int_\mathcal{G} G_{4k-2s}^{c'} (y)  e^{-c_2 \abs{y^{-1}x}} d\lambda(y).
		\end{align*}
		Thanks to the bounds from above on  $G_{4k-2s}^{c'}$ given by Propositions \ref{BoundsAboveBelowG} and \ref{BoundsOnDerivativesLandRofG}, for $c'$ sufficiently large there exists $c''>0$ such that $c'' \to \infty$ as $c' \to \infty$ and we have
		\begin{align*}
			G_{4k-2s}^{c'}    *     |(D_\chi^R + c'I)^k {G_{s,\epsilon}^c} | (x)
			&\leq C_{\chi,s}'\epsilon^{-N}   \int_\mathcal{G} \omega_{4k-2s}(y) e^{-c''\abs{y}}  e^{-c_2 \abs{y^{-1}x}}  d\lambda (y)\\
			&\leq C_{\chi,s}'\epsilon^{-N}   e^{-c_2 \abs{x}}  \int_\mathcal{G} \omega_{4k-2s}(y) e^{-c''\abs{y}}  e^{c_2 \abs{y}}  \,d\lambda (y).
		\end{align*}
		If $c'$ is large enough so that $c''>c_2$, the last integral is convergent, since $\omega_{4k-2s}$ is integrable on $B_1$.
		If we consider such $c'$,
		\begin{align*}
			G_{4k-2s}^{c'}    *     |(D_\chi^R + c'I)^k {G_{s,\epsilon}^c} |  \leq C_{\chi,s}'\epsilon^{-N}   e^{-c_2 |\cdot|}.
		\end{align*}

		Coming back to $|q|^2 *|H|$, we have obtained that
		\begin{align*}
			|q|^2 *|H|  &\leq|q|^2 *| P_k^\flat {G_{s,\epsilon}^c}| * G_{4k-2s}^{c'}    *     |(D_\chi^R + c'I)^k {G_{s,\epsilon}^c} |\\
			&\leq C_{\chi,s}\epsilon^{-N} \mathcal{N}_{2s,\sigma\epsilon}(q) K_{\sigma\epsilon,c_1} * C_{\chi,s}'\epsilon^{-N}   e^{-c_2 |\cdot|} \\
			&= C_{\chi,s}'' \epsilon^{-2N} \mathcal{N}_{2s,\sigma\epsilon}(q) K_{\sigma\epsilon,c_1} [1 * e^{-c_2 |\cdot|}].
		\end{align*}
		For larger $c$ if necessary, 
		\begin{align}\label{1 conv exp leq 1}
			[1 * e^{-c_2 |\cdot|}] (x) =  \int_\mathcal{G} e^{-c_2 \abs{x^{-1} y}}d \lambda(y) =\int_\mathcal{G} e^{-c_2 \abs{z}} d\lambda(z) \lesssim 1, \quad \forall x \in \mathcal{G},
		\end{align}
		thanks to the change of variables $z = x^{-1}y$.     If we observe that $\mathcal{N}_{2s,\sigma\epsilon}(q) \leq \mathcal{N}_{2s,\epsilon}(q)$, we are led to \eqref{Estimate of convolution with H bounded by const and N} with
		\begin{align}\label{CepsilonOfProofWithK}
			C := C_{\chi,s} \epsilon^{-2N}  K_{\sigma\epsilon,c_1},
		\end{align}
		which is what we wanted to prove.

		We now consider the case of $s \in 2\mathbb{N}$. Suppose that $s = 2l$, with $ l \in \mathbb{N}$ and recall that we want to prove that
		\begin{align}\label{Last norm in big proof}
			\lVert q[(\Delta_\chi + c'I)^l f * G_{s,\epsilon}^c] \rVert^2_{2,\chi} \leq  C \mathcal{N}_{2s,\epsilon}(q)\lVert f \rVert^2_{2,\chi}, \quad \forall f \in L^2_s(\mu_\chi).
		\end{align}
		Much like before, referring to the convolution on the left, we want to move the differential operator acting on $f$ away from $f$ and onto $G_{s,\epsilon}^c$. Assuming  $f \in C^\infty_c$,   by   \eqref{LeftLaplacianMovementInConv}, under the assumptions of Fubini's theorem,
		\begin{align*}
			(\Delta_\chi + c'I)^l f * G_{s,\epsilon}^c = f * (D_\chi^R +c'I )^l G_{s,\epsilon}^c,
		\end{align*}
		so that \eqref{Last norm in big proof} becomes
		\begin{align*}
			\lVert q[ f * (D_\chi^R +c'I )^lG_{s,\epsilon}^c] \rVert^2_{2,\chi} \leq  C \mathcal{N}_{2s,\epsilon}(q)\lVert f \rVert^2_{2,\chi}, \quad \forall f \in C^\infty_c.
		\end{align*}
		To conclude the proof, we proceed as in the case of $s \notin 2 \mathbb{N}$, according to the arguments starting from \eqref{LastIneqEquivTOPropSchechter}. Now the convolution with the kernel $G_{2k-s}^{c'}$  on the left hand side is missing. This implies that there is no need to impose any further condition on $c'$. Indeed, once we get to \eqref{IneqNormaAllaQartaConH}, where now
		\begin{align*}
			H =  P_l^\flat {G_{s,\epsilon}^c}  *     (D_\chi^R + c'I)^l {G_{s,\epsilon}^c},
		\end{align*}
		by \eqref{DchiOfGBoundedByExp} and \eqref{DROfGBoundedByExp} we get, for sufficiently large $c$ and appropriate $c_1,c_2>0$,
		\begin{align*}
			|q|^2 * |H| \leq C_{\chi,s}   \epsilon^{-2N}[|q|^2* e^{-c_1 |\cdot|}  \mathds{1}_{B_{\sigma\epsilon}^c}  *     e^{-c_2 |\cdot|}  \mathds{1}_{B_{\sigma\epsilon}^c}].
		\end{align*}
		If $c$ is such that $c_1 > 2D$, Lemma \ref{primaUsata} implies that
		\begin{align*}
			|q|^2 * |H| &\leq C_{\chi,s}   \epsilon^{-2N}\mathcal{N}_{2s,\sigma\epsilon}(q) K_{\sigma\epsilon,c_1}[1 *     e^{-c_2 |\cdot|}  \mathds{1}_{B_{\sigma\epsilon}^c}]\\
			& \lesssim_{\chi,s} \epsilon^{-2N}\mathcal{N}_{2s,\sigma\epsilon}(q) K_{\sigma\epsilon,c_1},
		\end{align*}
		where we have also made use of \eqref{1 conv exp leq 1}, taking  $c$ even larger if needed. This concludes the proof.
	\end{proof}
	The proof of Theorem \ref{MainTheoremBessel} is now done.
	\begin{remark}\label{Dependence on epsilon of C}
		The constant $C$, which appears in \eqref{BigIneq1}, satisfies
		\begin{align*}
			C \lesssim \epsilon^{-N_{s,d}}, \quad \epsilon \to 0^+,
		\end{align*} as can be seen by  \eqref{CepsilonOfProofWithK} and by \eqref{KepscDependenceOneps}.
	\end{remark}
	
		Lemma \ref{Lem Kato potentials are form bounded} below is obtained through Theorem \ref{KnownKatoCharThm}, the spectral theorem and  by following  the above argument, specifically   Proposition \ref{BesselPropInequ1}. In \cite{Kato:tesi}, where potentials in the Kato class were assumed to satisfy a stronger assumption for $d=1$, the following result was obtained precisely as a  consequence of Theorem \ref{MainTheoremBessel}. 
		\begin{lem}\label{Lem Kato potentials are form bounded}
			Let $s >0$ and suppose $V \in \mathcal{K}_s$. Then $V$ has  quadratic form bound zero with respect to  $\Delta_\chi^{s/2}$ and 
			\begin{align*}
				\lVert  \sqrt{|V|}  u  \rVert_{2, \chi}^2 \lesssim K_c  \left( \lVert  \Delta_\chi ^{s/4} u \rVert_{2,\chi}^2  + c^{s/2}  \lVert    u \rVert_{2,\chi}^2  \right),  \quad \forall u \in L^2_{s/2}(\mu_{\chi}), 
			\end{align*}
			where $K_c \to 0$ as $c \to \infty$.
		\end{lem}
		\begin{proof}
			Let $c$ be large enough so that
			\begin{align}\label{One to one Delta c s/4}
				(\Delta_\chi + cI)^{s/4} \colon L^2_{s/2}(\mu_{\chi}) \to L^2(\mu_{\chi})
			\end{align}  is   a surjective isomorphism   with inverse given by right convoltion with $	G_{s/2,\chi}^c$ (see \eqref{Lem convolution with G one to one}). We consider  $u \in L^2(\mu_{\chi})$ and proceed as in Proposition \ref{BesselPropInequ1} to estimate
			\begin{align*}
				\int_\mathcal{G} |V|(u * G_{s/2,\chi}^c)^2\,d\mu_\chi.
			\end{align*} 
			It follows that $\sqrt{|V|} (u * G_{s/2,\chi}^c) \in L^2(\mu_{\chi})$ and 
			\begin{align*}
				\lVert  \sqrt{|V|} (u * G_{s/2,\chi}^c) \rVert_{2, \chi}^2 \leq \sup_{ x \in \mathcal{G}} (|V| * G_{s,\chi}^c )(x)    \lVert u \rVert_{2,\chi}^2,
			\end{align*} 
			if $ \sup_{ x \in \mathcal{G}} (|V| * G_{s,\chi}^c )(x)  < \infty.$  By Theorem \ref{KnownKatoCharThm},  we have
			\begin{align*}
				K_c :=  \sup_{ x \in \mathcal{G}} (|V| * G_{s,\chi}^c )(x) \to 0, \quad c \to \infty,
			\end{align*}
			since $V \in \mathcal{K}_s$. Thus, for large enough $c$, by \eqref{One to one Delta c s/4},
			\begin{align}\label{Application of spectral thm}
				\lVert  \sqrt{|V|}  u  \rVert_{2, \chi}^2 \leq K_c   \lVert  (\Delta_\chi + cI)^{s/4} u \rVert_{2,\chi}^2, \quad \forall u \in L^2_{s/2}(\mu_{\chi}).
			\end{align}
			By the spectral theorem,
			\begin{align*}
				\lVert  \sqrt{|V|}  u  \rVert_{2, \chi}^2 \leq K_c   \lVert  (\Delta_\chi + cI)^{s/4} u \rVert_{2,\chi}^2 \leq K_c  C_s \left( \lVert  \Delta_\chi ^{s/4} u \rVert_{2,\chi}^2  + c^{s/2}  \lVert    u \rVert_{2,\chi}^2  \right),  \quad \forall u \in L^2_{s/2}(\mu_{\chi}),
			\end{align*}
			where $	K_c   \to 0$ as $ c \to \infty$, as desired.
		\end{proof}
		Theorem \ref{Consequences of key estimate} below completes the analysis  of the relation between Kato and Trudinger classes (see also   Proposition  \ref{Proposition Trudinger implies Kato}). It can be obtained as a consequence of item \ref{inclusion and bounds of Ks} in Lemma \ref{lemma basic inclusions kato and schechter},  together with either   Theorem \ref{MainTheoremBessel} or   Lemma \ref{Lem Kato potentials are form bounded}. In the second case, we are led to a sharper estimate.
		\begin{thm}\label{Consequences of key estimate}
			Let $s \in (0, d)$. Then,  for every $s' > s$, $\mathcal{K}_s \subset   \mathcal{T}_{s'}$.
		\end{thm}
		\begin{proof}
			Let $s \in (0,d)$ and suppose $V \in \mathcal{K}_s$.     By Lemma \ref{KatoImpliesSchechter}, $\sqrt{ \abs{V}} \in \mathcal{N}_{s}$. Item \ref{inclusion and bounds of Ks} in Lemma \ref{lemma basic inclusions kato and schechter}  (see  \eqref{Ns'r leq Nseps})  implies that $\sqrt{ \abs{V}} \in \mathcal{N}_{s', \epsilon}$ for every $\epsilon \in (0,1]$ and that there exists $\alpha >0$ such that
			\begin{align*} \mathcal{N}_{s',\epsilon}(\sqrt{\abs{V}}) \leq \epsilon^\alpha \mathcal{N}_{s,\epsilon}(\sqrt{\abs{V}}) \leq \epsilon^\alpha \mathcal{N}_{s}(\sqrt{\abs{V}}).
			\end{align*}
			As before, we argue as in Proposition \ref{BesselPropInequ1} to obtain that, for large enough $c$,
			\begin{align*}
				\lVert  \sqrt{|V|} (u * G_{s'/2,\chi}^c) \rVert_{2, \chi}^2 \leq \sup_{ x \in \mathcal{G}} (|V| * G_{s',\chi}^c )(x)    \lVert u \rVert_{2,\chi}^2, \quad \forall u \in L^2(\mu_{\chi}),
			\end{align*}
			if $ \sup_{ x \in \mathcal{G}} (|V| * G_{s',\chi}^c )(x)  < \infty.$  For $c$ large, by Proposition \ref{BoundsOnDerivativesLandRofG} and Lemma \ref{primaUsata}, for $x \in \mathcal{G}$ and $\epsilon : =  1/\sqrt{c}$
			\begin{align*}
				(|V| * G_{s',\chi}^c )(x)  &\lesssim \mathcal{N}_{s', \epsilon }(\sqrt{\abs{V}}) +  \kappa_{0}(\epsilon)(|V|* e^{-c'|\cdot|})(x)\\
				&\lesssim \mathcal{N}_{s', \epsilon}(\sqrt{\abs{V}}) + \mathcal{N}_{s',\epsilon}(\sqrt{\abs{V}})K_{s'} K_{\epsilon,c'}\\
				&\lesssim \epsilon^\alpha (1+ K_{\epsilon,c'}),
			\end{align*}
			where $K_{\epsilon,c'} \to 0$ as $c \to \infty$. By  \eqref{Kec}, for $c_0 >0$ large enough and  $c \geq c_0$, we have   $K_{\epsilon,c'} \lesssim \epsilon^{-d} e^{-c\epsilon}$, by which 
			\begin{align*}
				(|V| * G_{s',\chi}^c )(x) \leq K_{s'} \epsilon^\alpha, \quad \forall x \in \mathcal{G}.
			\end{align*}
			As by \eqref{Application of spectral thm}, we obtain 
			\begin{align*}
				\lVert  \sqrt{|V|}  u  \rVert_{2, \chi}^2  \leq K_{s'} \epsilon^\alpha \left( \lVert  \Delta_\chi ^{s'/4} u \rVert_{2,\chi}^2  + c^{s'/2}  \lVert    u \rVert_{2,\chi}^2  \right),  \quad \forall u \in L^2_{s'/2}(\mu_{\chi}).
			\end{align*}
			Since $\epsilon^\alpha = c^{-\alpha/2},$ renaming the variables
			\begin{align*}
				\lVert  \sqrt{|V|}  u  \rVert_{2, \chi}^2  \leq   \epsilon \lVert  \Delta_\chi^{s'/4} u \rVert_{2,\chi}^2   + \epsilon^{(s'-\alpha)/\alpha}  \lVert    u \rVert_{2,\chi}^2   ,
				\qquad \forall u \in L^2_{s'/2}(\mu_{\chi}), \quad \forall \epsilon \in (0,1],
			\end{align*}
			as desired.
		\end{proof}
		Theorem \ref{Consequences of key estimate} is sharp.  Indeed, for instance on $\mathbb{R}^3$, (see the proof of Proposition \ref{Proposition Trudinger implies Kato}), for every $V \in \mathcal{T}_2$ we have that
		\begin{align*}
			\int_0^1  \sup_{x \in \mathbb{R}^3}[|V|*  p_t](x)\,dt < \infty.
		\end{align*}
		However, by \cite[Appendix 1, Example 2]{BrownianMotionAizenmanSimon}, not every potential in the Kato class satisfies this property, meaning  the quantity in Definition \ref{Definition of Kato class} need not tend to zero of some order.

		\section{An extension of  a theorem by Kato}\label{Section first extension of Kato theorem}
		In this section, we prove the following theorem.
		\begin{thm}\label{teoKato}
		Let $V: = q_1 + q_2$, where $q_2$ satisfies \ref{condition2} or \ref{condition2'}, while $q_1 \in L^1_{\loc}$ and  
		\begin{itemize}	\myitem{$\mathrm{(K1')}$}\label{condition1} $
			 	q_1  \geq - q^* , \quad \forall  x \in \mathcal{G},$
			 \end{itemize}
		for some $q^*>0$. 	 Then $\mathcal{L_\chi}$ is selfadjoint on $\mathcal{D_\chi}$.
		\end{thm}
		As mentioned in the introduction, Theorem \ref{New Katothm For qstar General} builds upon  Theorem \ref{teoKato}. Both results     extend   \cite{Kato:tesi} and   \cite{Kato2}, as we now explain.   As done in \cite{Kato2}, in  our theorems we prove that  the  Schrödinger operator $\mathcal{L}_\chi$ defined in \eqref{definition of Schrod oper} is selfadjoint on its maximal domain $\mathcal{D_\chi}$  (recall \eqref{definition of Dchi}), if the potential satisfies  appropriate  conditions.   Under our assumptions, it is not obvious that $\mathcal{D_\chi}$ is dense in $L^2(\mu_\chi)$, nor is it obvious that $\mathcal{L_\chi}$ is symmetric on $\mathcal{D_\chi}$. However, if we assume $q_1 \in L^2_{\loc}$, we can take  $\mathcal{    L}_\chi$ acting on $C_c^\infty$, where it is  densely defined and symmetric as an operator on  $L^2(\mu_\chi)$. It can be shown that, in this case,  the  adjoint of $\mathcal{    L}_\chi$ on $C^\infty_c$ is the operator $\mathcal{L_\chi}$ on $\mathcal{D_\chi}$ we are considering. By \cite[Theorem VIII.3(b) and its Corollary]{ReedSimon1},  when $q_1 \in L^2_{\loc}$, we have that  $\mathcal{L}_\chi$ is selfadjoint taken on $\mathcal{    D}_\chi$ if and only if it is essentially selfadjoint taken  on $C_c^\infty$. In this sense, we also generalize Kato's previous work \cite{Kato:tesi}, where essential selfadjointness of the Schrödinger operator taken on $C^\infty_c$ is proved for the same potentials treated in \cite{Kato2}, under the additional assumption that they belong to $L^2_{\loc}$.
		
		To prove Theorem \ref{teoKato}, we primarily need theory of sesquilinear forms (see e.~g.~\cite[Chapter VI]{KatoLI:tesi}),  
		Proposition \ref{EstimateBesselForqconstant} and  Kato's distributional inequality together with Proposition \ref{prop3}. Proposition \ref{EstimateBesselForqconstant} below is a consequence of Lemma \ref{Lem Kato potentials are form bounded} if $q_2$ satisfies condition \ref{condition2}, while it follows from the Sobolev embeddings in \cite[Theorem 1.1]{TB:Sobolev Embeddings} if we are assuming \ref{condition2'}. In both cases, we obtain that $q_2$ is form bounded with relative bound zero with respect to $\Delta_\chi$. 
		\begin{prop}\label{EstimateBesselForqconstant}
			If $u \in L^2_1(\mu_\chi)$ and $q_2$ satisfies \ref{condition2} or \ref{condition2'}, then $\sqrt{ \abs{q_2}} u \in L^2(\mu_\chi)$. Moreover, if $\epsilon > 0$, there exists $M_\epsilon>0$ such that
			\begin{align*}
				\lVert \sqrt{ \abs{q_2}} u \rVert^2_{2,\chi}  \leq \epsilon      \lVert u \rVert^2_{L^2_1(\mu_\chi)} + M_\epsilon    \lVert u \rVert^2_{2,\chi}, \quad \forall u \in L^2_1(\mu_\chi).
			\end{align*}
		\end{prop}
		\begin{proof}
			Assume $q_2$ to be as in condition \ref{condition2}. Then the statement is Lemma \ref{Lem Kato potentials are form bounded} with $s=2$.

			Suppose we are assuming \ref{condition2'}. By the Sobolev embedding theorem (see \cite[Theorem 1.1(a)]{TB:Sobolev Embeddings}), since $u \in L^2_1(\mu_\chi)$, we have that $u \in L^q(\mu_{\chi^{q/2}} )$, where $    q \geq 2 $ and
			\begin{align*}
				\frac{1}{q} = \frac{1}{2} - \frac{1}{d}.
			\end{align*}
			In particular, the $L^q(\mu_{\chi^{q/2}} )$-norm is bounded by the $L^2_1(\mu_\chi)$-norm. Since
			\begin{align*}
				\frac{1}{2} =\frac{1}{d}  +  \frac{1}{q},
			\end{align*}
			we have that
			\begin{align*}
				1= \frac{2}{d}  + \frac{2}{q},
			\end{align*} whence, by Hölder's inequality for the measure space $(\mathcal{G},\lambda)$,
			\begin{align*}
				\int_{\mathcal{G}} \abs{q_2} \abs{u}^2  \,d\mu_\chi &= \lVert q_2 \abs{u}^2 \chi \rVert_{1}  \leq \lVert q_2 \rVert_{d/2} \lVert  \abs{u}^2 \chi \rVert_{q/2}= \lVert q_2 \rVert_{d/2} \lVert u \rVert^2_{L^q(\mu_{\chi^{q/2}} )} \lesssim \lVert q_2 \rVert_{d/2}  \lVert u \rVert^2_{L^2_1(\mu_\chi)}.
			\end{align*}
			To show that the inequality holds for any choice of $\epsilon$, observe that, by Remark \ref{Remark decomposition of function in Lp},  $q_2 \in L^{d/2}(\lambda)$ can be expressed as $q_2 = q' + q''$, where $q' \in L^{d/2}(\lambda)$,  $q'' \in L^\infty$ and  $\lVert q' \rVert_{d/2}$ can be made arbitrarily small,  $\lVert q'' \rVert_\infty$ consequently larger. Then, by the above argument,
			\begin{align*}
				\int_{\mathcal{G}} \abs{q_2} \abs{u}^2 \,d\mu_\chi &\leq \int_{\mathcal{G}} \abs{q'} \abs{u}^2  \,d\mu_\chi + \int_{\mathcal{G}} \abs{q''} \abs{u}^2 \,d\mu_\chi \\
				&\lesssim \lVert q' \rVert_{d/2}  \lVert u \rVert^2_{L^2_1(\mu_\chi)}  + \lVert q'' \rVert_\infty \lVert u \rVert^2_{2,\chi},
			\end{align*}
			and the desired result follows.
		\end{proof}
		We now concentrate on proving  Proposition \ref{prop3} below.
		\begin{prop}
			\label{prop3}
			Let $V$ be as in Theorem \ref{teoKato}. There is a sufficiently large $\zeta \in \mathbb{R}$ such that, if $u \in L^2(\mu_\chi)$, $Vu \in L^1_{\loc}$ and $(\mathcal{L_\chi} + \zeta I)u = 0$, (where $ \mathcal{L_\chi}$ is taken in the sense of distributions,) then $u =0$.
		\end{prop}
		For the proof of Proposition \ref{prop3} we need Kato's distributional inequality and a few preparatory results. Kato's inequality is  stated in Lemma \ref{Theorem Kato inequ} below,  a proof of which  can be found in \cite[Theorem X.27]{vonNeumann:tesi} for the case of  $\mathbb{R}^d$ equipped  with  the Laplacian. The extension of this inequality to the case of a  Lie group $\mathcal{G}$  with  the sub-Laplacian $\Delta_\chi$  is straightforward. Indeed,   $\mathcal{G}$ admits an approximate unity, as shown in \cite{Schrödinger operators on Lie groups with purely discrete spectrum}, where the inequality is used  for $\chi \equiv 1$  (see also \cite{Weighted sub-Laplacians on Métivier groups: Essential self-adjointness and spectrum}).
		\begin{lem}[Kato's inequality]\label{Theorem Kato inequ}
			Let $u \in L^1_{\loc}$ and suppose $\Delta_\chi u \in L^1_{\loc}$. Then, the following inequality holds in the distributional sense:
			\begin{align*}
				\Delta_\chi \abs{u} \leq \re ((\Delta_\chi u)\sgn(u)),
			\end{align*}
			where, for $x \in \mathcal{G}$,
			$$
			\sgn(u) (x) :=
			\begin{cases}
				0 \qquad\quad &\text{if } u(x) =0\\
				\frac{\overline{u(x)}}{\abs{u(x)}} &\text{otherwise.} \\
			\end{cases}
			$$
		\end{lem}
		To prove Proposition \ref{prop3}, we also need the following results, which in case of assumption \ref{condition2} only rely on condition \eqref{condition2.1}.
		\begin{lem}\label{Prop q2u in S'}
			Suppose that $q_2 \in L^2_{\loc}$ satisfies \eqref{condition2.1} or that \ref{condition2'} holds. Then, $\abs{q_2 u}  \in L^1_{\loc}$  for every $u \in L^2(\mu_\chi)$ and there exists $a = a_{q_2} \in (0, \infty)$ such that
			\begin{align*}
				\lVert q_2 u \rVert_{L^1(B_R,\mu_\chi)} \lesssim e^{aR}, \quad \forall R \geq 1.
			\end{align*}
		\end{lem}
		\begin{proof}
			Assume that $q_2$ satisfies condition \eqref{condition2.1} and take   $R \geq 1$. Then, by Cauchy--Schwarz's inequality
			\begin{align*}
				\lVert q_2u \rVert_{L^1(B_R, \mu_\chi)} \leq  \lVert q_2 \rVert_{L^2(B_R,\mu_\chi)} \lVert u \rVert_{L^2(B_R,\mu_\chi)} \leq \left(\int_{B_R} \abs{q_2}^2 \chi d\lambda \right)^{1/2}  \lVert u \rVert_{2,\chi}, \quad \forall u \in L^2(\mu_\chi).
			\end{align*}
			By \eqref{condition2.1} and \eqref{Prop on exponential bound of character}, for some $\Gamma >0$,    \begin{align*}
				\lVert q_2u \rVert_{L^1(B_R, \mu_\chi)} \lesssim e^{\Gamma/2 R} e^{sR} \lVert u \rVert_{2,\chi} \lesssim e^{(\Gamma/2 + s) R} , \quad \forall u \in L^2(\mu_\chi),
			\end{align*}
			which ends the proof of the lemma in case of $q_2$ satisfying condition \eqref{condition2.1}. 
			If we are assuming \ref{condition2'}, note that, if $q \in \mathbb{R}$ satisfies
			\begin{align*}
				\frac{1}{2} = \frac{2}{d} + \frac{1}{q},
			\end{align*}
			then  $q > 2$. We then have, by applying Hölder's inequality twice, firstly on $(\mathcal{G},\mu_\chi)$ and then on $(\mathcal{G},\lambda)$,
			\begin{align*}
				\lVert q_2u \rVert_{L^1(B_R, \mu_\chi)} &\leq  \lVert q_2 \rVert_{L^2(B_R,\mu_\chi)} \lVert u \rVert_{2,\chi} \\
				&= \lVert q_2 \sqrt{\chi} \rVert_{L^2(B_R,\lambda)}
				\lVert u \rVert_{2,\chi}\\
				& \leq \lVert q_2 \rVert_{d/2} \lVert \sqrt{\chi} \rVert_{L^q(B_R,\lambda)}     \lVert u \rVert_{2,\chi}\\
				&\lesssim \lVert q_2 \rVert_{d/2}     \lVert u \rVert_{2,\chi} e^{(\Gamma/2 + D/q)R} \lesssim e^{(\Gamma/2 + D/q)R},
			\end{align*}
			for every $u \in L^2(\mu_\chi)$,	as desired. 
		\end{proof}
		
		\begin{cor}\label{Cor of Prop q2u in S' L1loc}
			Assume that $q_2 \in L^2_{\loc}$ satisfies \eqref{condition2.1} or  \ref{condition2'}. Take    $c > 2a$, where $a>0$ is as in Lemma \ref{Prop q2u in S'}. Then, for every $u \in L^2(\mu_\chi)$,
			\begin{align*}
				v_c := e^{-c \abs{.}}q_2 u
			\end{align*}
			is in $L^1(\mu_\chi)$.
		\end{cor}
		\begin{proof}
			By Lemma \ref{Prop q2u in S'}, for appropriate $a>0$, for $u \in L^2(\mu_\chi)$,
			\begin{align*}
				\int_\mathcal{G} \abs{v_c}\,d \mu_\chi &=     \int_{B_1} \abs{v_c} \,d\mu_\chi + \sum_{j=0}^\infty     \int_{B_{2^{j+1}} \setminus B_{2^j}} \abs{v_c}\,d\mu_\chi\\
				&\leq e^a +  \sum_{j=0}^\infty e^{-c2^j}     \int_{B_{2^{j+1}} } \abs{q_2 u} \,d\mu_\chi \leq  e^a + \sum_{j=0}^\infty e^{2^j(-c+2a)},
			\end{align*}
			where the series converges if $c >2a$.
		\end{proof}
		Before moving forward, notice the following, which we will also make  use  of later.
		\begin{remark}\label{LeibnizRule}
			Let $u \in L^2(\mu_\chi)$ and suppose $\phi$ is  smooth on  $\mathcal{G}$. Then,  
			\begin{align}\label{LeibnizEquality}
				\mathcal{L_\chi} (\phi u) &= \phi \mathcal{L_\chi} u -2 \sum_{i=1}^{\ell}(X_i \phi) (X_i u) + u(\Delta_\chi \phi) \\
				\nonumber    &= \phi \mathcal{L_\chi} u -2 \nabla u \cdot \nabla \phi + u(\Delta_\chi \phi), 
			\end{align}
			where we use the notation 
			\begin{align*}
				\nabla u \cdot \nabla \phi : = \sum_{i=1}^{\ell}(X_i \phi) (X_i u).
			\end{align*}
		\end{remark}
		\begin{lem}\label{Lemma Kato distrib ineq implies ae ineq}
			Suppose that $q_2 \in L^2_{\loc}$ satisfies \eqref{condition2.1} or that \ref{condition2'} holds. Then, for large enough $c$, the distributional inequality
			\begin{align*}
				(\Delta_\chi + cI)|u| \leq |q_2u|, 
			\end{align*}
			for  any $u \in L^2(\mu_\chi)$ 
			implies that pointwise a.~e.
			\begin{align*}
				|u| \leq |q_2u|* G_{2,\chi}^c.
			\end{align*}
		\end{lem}
		
		\begin{proof}
			Let $u \in L^2(\mu_\chi)$.	It is sufficient to prove that 
			\begin{align}\label{inequal to be proved for psi Kato ineq}
				\int_\mathcal{G}|u|\psi \,d\mu_\chi \leq \int_\mathcal{G} |q_2u|(\psi * G_{2,\chi}^c ) \,d\mu_\chi, \qquad \forall \psi \in C^\infty_c, \psi \geq 0.
			\end{align}
			Indeed, as to the right-hand side, if $c$ is sufficiently large (depending on $q_2$ and on $\chi$), by \eqref{convolution of psi and G bounded by exp} and Corollary \ref{Cor of Prop q2u in S' L1loc} we can apply Fubini's theorem to obtain  \eqref{MovementOfGScalProduct}.
			
			Let $\psi \in C^\infty_c$, $\psi \geq 0$. For any $c>0$, the function $\Psi:= \psi * G_{2,\chi}^c$ is nonnegative and smooth since $G_{2,\chi}^c \in L^1(\mu_\chi)$. By \cite[page 174]{BPVGAHA}, there is a sequence of nonnegative functions $(\eta_n)_{n \in \mathbb{N}}$ belonging to $ C^\infty_c$ such that,  for every $n \in \mathbb{N}$,
			\begin{itemize}
				\item $\eta_n = 1$ on $B_{n-1}$;
				\item  $\eta_n = 0$ on $B_{n+1}^c$;
				\item for every multiindex $J$, we have  $\lVert X_J \eta_n \rVert_\infty \lesssim 1$.
			\end{itemize}
			Consider  the sequence of nonnegative functions  $(\Psi_n)_{n \in \mathbb{N}}$, where  $\Psi_n := \eta_n \Psi$  for every $n \in \mathbb{N}$ and let $n \in \mathbb{N}$. We have that $\Psi_n \in C^\infty_c$, so that by assumption
			\begin{align}\label{distribut ineq applied to Psi n}
				\int_\mathcal{G} |u|[(\Delta_\chi + cI) \Psi_n]\, d\mu_{\chi} = \langle (\Delta_\chi + cI)|u|, \Psi_n \rangle_\chi \leq  \int_\mathcal{G} |q_2u| \Psi_n\, d\mu_{\chi}.
			\end{align}
			As in \eqref{LeibnizEquality}, we have
			\begin{align*}
				(\Delta_\chi + cI) \Psi_n = \eta_n  	(\Delta_\chi + cI) \Psi -  2\nabla \Psi \cdot \nabla \eta_n + \Psi \Delta_\chi \eta_n.
			\end{align*}
			Since $C^\infty_c \subset L^2(\mu_\chi)$, it follows that $(\Delta_\chi + cI) \Psi = \psi$ and  \eqref{distribut ineq applied to Psi n} becomes
			\begin{align}\label{inequality in which one passes to the limit ineqality kato}
				\int_\mathcal{G} |u|\eta_n \psi \,d\mu_{\chi}+	\int_\mathcal{G} |u| E_n \,d\mu_{\chi} &\leq \int_\mathcal{G} |q_2u| \Psi_n\, d\mu_{\chi} ,
			\end{align}
			where $E_n :=  - 2\nabla \Psi \cdot \nabla \eta_n  + \Psi \Delta_\chi \eta_n.$ By the properties of $\eta_n$ and by \eqref{convolution of psi and G bounded by exp}, for sufficiently large $c$ (depending on $\chi$), 
			\begin{align*}
				|	E_n(x) |\leq 2\sum_{i=1}^{\ell}|(X_i \Psi) (x)||(X_i \eta_n)(x)| + \Psi(x) |\Delta_\chi \eta_n| \lesssim \sum_{i=1}^{\ell}|(X_i \Psi)(x)| + C_\psi e^{-k|x|},
			\end{align*} 
			for appropriate $k >0$ such that $k \to \infty $ as $c \to \infty$. To bound $|(X_i \Psi)(x)|$, notice that $E_n$ is zero outside of $B_{n+1} \setminus B_{n-1}$, so it is sufficient to consider $x \in B_{n+1} \setminus B_{n-1}$. Since $\psi$ has compact support, say $K_\psi$, if $n$ is sufficiently large, depending on $\psi$, by Proposition \ref{BoundsOnDerivativesLandRofG}, 
			\begin{align*}
				|(X_i G_{2,\chi}^c)(y^{-1}x) | \leq C_i e^{-c'| y^{-1}x |} \leq C_i e^{-c'| x |}  e^{c'| y |},  \qquad \forall x \in B_{n+1} \setminus B_{n-1},\forall y \in K_\psi,
			\end{align*}
			for large enough $c$ depending on $\chi$ and on $i$ and where   $c' \to \infty$ as $c \to \infty$. Then,
			\begin{align*}
				|X_i \Psi (x)|    &\leq \int_{K_\psi} \psi(y) |(X_i G_{2,\chi}^c)(y^{-1}x) |dy  \leq C_i e^{-c'|x |}\int_{K_\psi} \psi(y) e^{c'| y|}  dy \leq C_{i,\psi, c'} e^{-c'|x |},
			\end{align*}
			for $x \in B_{n+1} \setminus B_{n-1}.$ This implies that, for $n$ sufficiently large depending on $\psi$ and for $c$ sufficiently large depending on $\chi$,  there exists $c'>0$, (where $c'\to \infty$ as $c\to \infty$) such that
			\begin{align*}
				|	E_n(x) |\leq  C_{\psi,c'} e^{-c'|x|}.
			\end{align*}
			We then have 
			\begin{align*}
				\abs{\int_\mathcal{G} |u| E_n \,d\mu_{\chi}}\leq \int_\mathcal{G} |u| |E_n| \,d\mu_{\chi} \leq \lVert u \rVert_{2,\chi} \left(\int_\mathcal{G} |E_n|^2 \,d\mu_{\chi} \right)^{1/2} = \lVert u \rVert_{2,\chi} \left(\int_{B_{n+1} \setminus B_{n-1}} |E_n|^2 \,d\mu_{\chi} \right)^{1/2},
			\end{align*}
			where
			\begin{align*}
				\int_{B_{n+1} \setminus B_{n-1}} |E_n|^2 \,d\mu_{\chi} &\leq C_{\psi,c'} 	 \int_{B_{n+1} \setminus B_{n-1}} e^{-2c'|x|}  \,d\mu_{\chi} \leq C_{\psi,c'} 	 \mu_\chi (B_{n+1})  e^{-2c'(n-1)}  \\
				& \leq C_{\psi,c'} 	e^{M(n+1)} e^{-2c'(n-1)}
			\end{align*}
			and  $M>0$ depends on $\chi$. We choose ($c$ such that) $c'>M/2$ and obtain    \eqref{inequal to be proved for psi Kato ineq}   by passing  to the limit for $n \to \infty$ in \eqref{inequality in which one passes to the limit ineqality kato}. Indeed,  Corollary \ref{Cor of Prop q2u in S' L1loc} allows us to  apply the dominated convergence theorem.
		\end{proof}
		We are now ready to prove Proposition \ref{prop3}. 
		\begin{proof}[Proof of Proposition \ref{prop3}]
			In this proof, we use the notation $G^c := G_{2, \chi}^c$ for $c>0.$	Consider  $\zeta \in \mathbb{R}$  and suppose that $u \in L^2(\mu_\chi)$,  $Vu \in L^1_{\loc}$ and  $ (\mathcal{L_\chi}+\zeta I)u = 0$. We have that $u \in L^1_{\loc}$ and that
			$ (\mathcal{L_\chi}+\zeta I)u = 0$ implies  $$\Delta_\chi u = -(\zeta  + V) u.$$ Then $ \Delta_\chi u \in L^1_{\loc}$, so the hypotheses of Kato's inequality are satisfied by $u$ and
			\begin{align*}
				\Delta_\chi \abs{u} &\leq \re ((\Delta_\chi u)\sgn(u)) = -\re (\sgn(u)(\zeta  + V) u) = -(\zeta  + q_1 + q_2 ) \abs{u}\\
				&\leq  ( -\zeta + q^* - q_2) \abs{u},
			\end{align*}
			where we have used \ref{condition1} in the last inequality.
			If we define $c^2 =   \zeta -q^*$, it follows that
			\begin{align*}
				(\Delta_\chi + c^2I) \abs{u} \leq -q_2 \abs{u} \leq \abs{q_2 u} .
			\end{align*}
			By Lemma \ref{Lemma Kato distrib ineq implies ae ineq}, for $c^2$ sufficiently large (independently of $u$),  we have  pointwise  a.~e.
			\begin{align}\label{inequalityS'2}
				\abs{u} \leq  \abs{q_2 u} * G^{c^2}.
			\end{align}
			
			We now distiguish case of assumption \ref{condition2} from case of assumption \ref{condition2'}.
			
			Step 1: Suppose $q_2$ satisfies \ref{condition2} and that $d>1$. For appropriate $c'>0$, by Propositions  \ref{BoundsOnDerivativesLandRofG} and \ref{BoundsAboveBelowG},
			\begin{align*}
				G^{c^2} \lesssim \omega_2 e^{-c'|\cdot|/2}
			\end{align*}
			if $c^2$ is large enough. Let
			\begin{align*}
				v_{c'}(x) := e^{-c'\abs{x}/4}\abs{q_2(x)u(x)},\quad \forall x \in \mathcal{G}.
			\end{align*}
			By Corollary \ref{Cor of Prop q2u in S' L1loc}, if $c'$  is sufficiently large, $v_{c'} \in L^1(\mu_\chi)$. We now prove that $v_{c'}=0$ for even larger $c'$, if necessary, which will imply that $u=0$ a.~e.~by  \eqref{inequalityS'2}. Since requiring $c'$ to be large enough means requiring the same condition for $c^2$ and $c^2 =   \zeta -q^*$, this will conclude the proof in the case of assumption \ref{condition2}.
			
			By \eqref{inequalityS'2},
			\begin{align*}
				v_{c'}(x) &\leq e^{-c'\abs{x}/4}|q_2(x)|\int_{\mathcal{G}} |q_2(y)u(y)| G^{c^2}(y^{-1}x)\,d\lambda(y)  \\
				& \lesssim e^{-c'\abs{x}/4}|q_2(x)| \int_{\mathcal{G}} |q_2(y)u(y)| \omega_2(y^{-1}x) e^{-c'|y^{-1}x|/2}\,d\lambda(y)\\
				& = |q_2(x)|\int_{\mathcal{G}}\omega_2(y^{-1}x) v_{c'}(y) e^{c' \abs{y}/4} e^{-c'|x|/4}  e^{-c'|y^{-1}x|/2}\,d\lambda(y)\\
				& \lesssim \abs{q_2(x)}\int_{\mathcal{G}}\omega_2(y^{-1}x) v_{c'}(y) e^{-c'|y^{-1}x|/4}\,d\lambda(y).
			\end{align*}
			Integrating the inequality with respect to $x \in \mathcal{G}$,
			\begin{align*}
				\int_{\mathcal{G} } v_{c'}(x)\,d\mu_\chi(x) & \lesssim  	\int_{\mathcal{G} }|q_2(x)| \int_{\mathcal{G}}v_{c'}(y)\omega_2(y^{-1}x)e^{-c'|y^{-1}x|/4}d\lambda(y)\,d\mu_\chi(x).
			\end{align*}
			Note that, by the change of variables $w = y^{-1}x$,
			\begin{align*}
				\int_{\mathcal{G}}|q_2(x)| \omega_2(y^{-1}x) e^{-c'|y^{-1}x|/4}d\mu_\chi(x)= \chi(y)\int_{\mathcal{G}}\abs{q_2(yw)} \omega_2(w) e^{-c'\abs{w}/4}d\mu_\chi(w).
			\end{align*}
			Then, to conclude that $v_c=0$, by Fubini's theorem, it is sufficient to show that $$\int_{\mathcal{G}}\abs{q_2(yw)} \omega_2(w) e^{-c'\abs{w}/4}d\mu_\chi(w)$$
			can be made arbitrarily small for large enough $c'$, uniformly in $y$.
			
			Note that, for appropriate $r >0$ small,  since $q_2 \in \mathcal{K}_2$,
			\begin{align*}
				\int_{\mathcal{G}}|q_2(yw)|& \omega_2(w) e^{-c'|w|/4}d\mu_\chi(w) \\
				&\lesssim \int_{B_r}|q_2(yw)| \omega_2(w) e^{-c'|w|/4}d\lambda(w) + \int_{B_r^c}|q_2(yw)| \omega_2(w) e^{-c'|w|/4}d\mu_\chi(w),
			\end{align*}
			where the first integral can be made arbitrarily small, uniformly in $y$. We then focus on the second integral and show that, for large enough $c'$, it too can be made arbitrarily small,  uniformly in $y$. Firstly, consider the decomposition
			\begin{align}\label{decomposition of integral outside of ball, proof Kato}
				\int_{B_r^c}|q_2(yw)| \omega_2(w) e^{-c'|w|/4}d\mu_\chi(w) &= \sum_{j=0}^{\infty}    \int_{B_{2^{j+1}r} \setminus B_{2^jr}}|q_2(yw)| \omega_2(w) e^{-c'|w|/4} d\mu_\chi(w) \\
				\nonumber    &    \leq \sum_{j=0}^{\infty} e^{-c'2^jr/4}    \int_{B_{2^{j+1}r} \setminus B_{2^jr}}|q_2(yw)| \omega_2(w) d\mu_\chi(w)\\
				\nonumber        & \leq \sum_{j=0}^{\infty} e^{-c'2^jr/4} e^{\Gamma2^{j+1}r}    \int_{B_{2^{j+1}r} \setminus B_{2^jr}}|q_2(yw)|  \omega_2(w) d\lambda(w),
			\end{align}
			where $\Gamma >0$ is as in  \eqref{Prop on exponential bound of character}.   By Lemma \ref{pallecubi}, for every $j \in \mathbb{N}$ there is a covering of $B_{2^{j+1}r} \setminus B_{2^jr}$ made up of $S_{2^{j+1}r, r'}$ balls of radii $r' >0$. Notice that we can choose $r'$ to be independent of $j$. Let $X_j$ denote the set of centers of the covering of  $B_{2^{j+1}r} \setminus B_{2^jr}$. We may assume that, if $x_j \in X_j$,
			$$|x_j| \geq 2^jr-r'.$$
			We then have that
			\begin{align*}
				\int_{B_{2^{j+1}r} \setminus B_{2^jr}}|q_2(yw)|& \omega_2(w) d\lambda(w) \leq    \sum_{i=1}^{S_{ 2^{j+1}r, r'}}\int_{x_{j_i}B_{r'}}|q_2(yw)| \omega_2(w) d\lambda(w).
			\end{align*}
			By the change of variables $z = x_{j_i}^{-1}w$,
			\begin{align*}
				\int_{x_{j_i}B_{r'}}|q_2(yw)| \omega_2(w) d\lambda(w) &= \int_{B_{r'}}|q_2(yx_{j_i}z)|\omega_2(x_{j_i}z )d\lambda(z).
			\end{align*}
			Since $|x_{j_i}|\geq 2^jr-r'$ for every $i$ and $j$,
			$$|x_{j_i}z| \geq |x_{j_i}|-|z| \geq 2^jr-r' - r' \geq r' \geq \abs{z},$$
			for $r' \leq r/3$.
			Then $\omega_2(x_{j_i}z) \leq \omega_2(z),$
			by which
			\begin{align*}
				\int_{x_{j_i}B_{r'}}|q_2(yw)| \omega_2(w) d\lambda(w) &\leq  \int_{B_{r'}}|q_2(yx_{j_i}z)|\omega_2(z)d\lambda(z) \leq \sup_{x \in \mathcal{G}}\hspace{1mm} [    \abs{q_2} * (\omega_s \mathds{1}_{B_{r'}}  )](x)  \leq C_{r'}
			\end{align*}
			since $q_2 \in \mathcal{K}_2$.
			Thus, for $r'$ fixed and small, uniformly in $y$,
			\begin{align*}
				\int_{B_{2^{j+1}r} \setminus B_{2^jr}}|q_2(yw)|& \omega_2(w)d\lambda(w) \leq C_{r'}    S_{2^{j+1}r, r'}   \lesssim e^{D2^{j+1}r} \quad \forall j \in \mathbb{N}.
			\end{align*}
			By \eqref{decomposition of integral outside of ball, proof Kato}, uniformly in $y$,
			\begin{align*}
				\int_{B_r^c}|q_2(yw)| \omega_2(w) e^{-c'|w|/4}d\mu_\chi(w)   \lesssim  \sum_{j=0}^{\infty}e^{2^jr (-c/4 + 2\Gamma + 2D)}.
			\end{align*}
			To conclude,  it is sufficient to observe that for $c' > 8(\Gamma + D)$, the series is convergent and that for large enough $c'$ it converges to an arbitrarily small sum.
			
			When $d=1$, we can argue in a similar way. Firstly note that, if $c^2$ is sufficiently large,  by Proposition   \ref{BoundsOnDerivativesLandRofG} and \eqref{NewLocBoundonG}, for appropriate $c'>0$
			\begin{align*}
				G^{c^2} \lesssim \left(\frac{C }{(c^2-\omega)^{1/2}} \mathds{1}_{B_1} +   \mathds{1}_{B_1^c}\right)e^{-c'|\cdot|/2}.
			\end{align*}
			Thus, proceeding as in the case of $d>1$, we mean to show  that
			$$\int_{\mathcal{G}}\abs{q_2(yw)} \left(\frac{C }{(c^2-\omega)^{1/2}} \mathds{1}_{B_1}(w) +   \mathds{1}_{B_1^c}(w)\right) e^{-c'\abs{w}/4}d\mu_\chi(w)$$
			can be made arbitrarily small for large enough $c'$, uniformly in $y$. Since $q_2 \in \mathcal{K}_2$, the integral is bounded from above by
			\begin{align*}
				\frac{C_\chi }{(c^2-\omega)^{1/2}}&\int_{yB_1}\abs{q_2(w)} d\lambda(w)  +  \int_{B_1^c}  \abs{q_2(yw)} e^{-c'\abs{w}/4}d\mu_\chi(w)\\
				&\leq \frac{C_{\chi,q_2} }{(c^2-\omega)^{1/2}} +  \int_{B_1^c}  \abs{q_2(yw)} e^{-c'\abs{w}/4}d\mu_\chi(w),
			\end{align*}
			where the first term does not depend on $y$ and tends to zero as $c^2\to \infty$ and the second term can be treated as in the case of $d>1$.
			
			Step 2: Now suppose that \ref{condition2'} holds. We have that \eqref{inequalityS'2} can be reformulated as
			\begin{align*}
				|u|\leq Q_{c^2} |u|,
			\end{align*}
			where $Q_{c^2}$ is the linear operator on $L^2(\mu_\chi)$ given by multiplication with $\abs{
				q_2}$ and then convolution with $G^{c^2}$. If we show that  $Q_{c^2}$ is bounded on $L^2(\mu_\chi)$ and has norm strictly smaller than $1$ for large enough $c^2$, we obtain that $u = 0$ in $L^2(\mu_\chi)$ and conclude as in Step 1. Note that a linear operator on a Hilbert space is bounded if and only if its adjoint is bounded, and in this case the two operators have the same norm. This means that we can equivalently consider the adjoint $Q_{c^2}^*$ on $L^2(\mu_\chi)$ instead of $Q_{c^2}$.     We show that, for sufficiently large $c^2$,
			\begin{align}\label{L2 norm of dual Qc2 tends to 0}
				\lVert    Q_{c^2}^* v \rVert_{2,\chi} \leq K_{c^2}    \lVert     v \rVert_{2,\chi} \quad \forall v \in C^\infty_c,
			\end{align}
			where $K_{c^2}$ can be made arbitrarily small for  large enough  $c^2$. Let $v \in C^\infty_c$. Since $G^{c^2}$ satisfies \eqref{InversionG} and is realvalued, by \eqref{MovementOfGScalProduct} under the assumptions of Fubini's theorem (or for sufficiently large $c^2$),
			\begin{align*}
				Q_{c^2}^* v= \abs{q_2} (v * G^{c^2}).
			\end{align*}
			By Remark \ref{Remark decomposition of function in Lp}, there exist $q_2' \in L^{d/2}(\lambda)$ and $q_2'' \in L^\infty$ such that $q_2 = q_2' + q_2''$ and $\lVert q_2' \rVert_{d/2}$ can be made arbitrarily small. Then
			\begin{align}\label{Qc2star two terms}
				\lVert Q_{c^2}^* v  \rVert_{2,\chi} \leq \lVert |q_2'|( v * G^{c^2}) \rVert_{2,\chi}+ \lVert|q_2''| (v * G^{c^2}) \rVert_{2,\chi},
			\end{align}
			so we bound the two terms separately.
			For the first term, we want to use Proposition \ref{Prop Holder Young} item \ref{HolderYoung} with $d/2$ as $p$ and $2$ as $q$.      Notice that $d \geq 5$ implies
			\begin{align*}
				\frac{d}{d-2} =    \left(\frac{d}{2} \right)' < 2 < \frac{d}{2}.
			\end{align*}
			Moreover, by the bounds on $G^{c^2}$ in Propositions \ref{BoundsAboveBelowG} and \ref{BoundsOnDerivativesLandRofG} together with  \eqref{Prop on exponential bound of character}, for every character $\gamma$, we have that $\gamma G^{c^2} \in L^{(d/2) ', \infty}$ for sufficiently large $c^2$.
			Thus, by  Proposition \ref{Prop Holder Young} item \ref{HolderYoung},    for appropriate $\alpha, \beta \in (0, \infty)$ such that $\alpha + \beta =1$,
			\begin{align}\label{K2' in proof prop3}
				\lVert |q_2'|( v * G^{c^2})      \rVert_{2,\chi    } &=     \lVert |q_2'|(\chi^{1/2}v * \chi^{1/2} G^{c^2}) \rVert_{2} \\
				\nonumber		&\leq C_{d/2,2} \lVert q_2'\rVert_{d/2, \infty} \lVert \chi^{1/2}v \rVert_2 \lVert \chi^{1/2 } G^{c^2} \rVert_{(d/2)', \infty}^\alpha \lVert \chi^{-1/2 }( G^{c^2})^\vee \rVert_{(d/2)', \infty}^\beta\\
				\nonumber		&\leq  C_{d/2,2} \lVert q_2'\rVert_{d/2} \lVert v \rVert_{2,\chi} \lVert \chi^{1/2 }  G^{c^2} \rVert_{(d/2)', \infty},
			\end{align}
			since $G^{c^2}$ satisfies \eqref{InversionG}. As $\lVert q_2'\rVert_{d/2}$ can be made arbitrarily small, the same holds for  \eqref{K2' in proof prop3}.
			
			Now, consider the second term in \eqref{Qc2star two terms}. By \eqref{Young's inequ Llambda},
			\begin{align*}
				\lVert|q_2''| (v * G^{c^2}) \rVert_{2,\chi} \leq \lVert q_2'' \rVert_\infty     \lVert  v * G^{c^2} \rVert_{2,\chi} = \lVert q_2'' \rVert_\infty     \lVert (\chi^{1/2} v) * (\chi^{1/2} G^{c^2}) \rVert_{2} \leq \lVert q_2'' \rVert_\infty \lVert v \rVert_{2,\chi} \lVert G^{c^2} \rVert_{1,\chi}.
			\end{align*}
			Arguing as in \eqref{L1 norm og Gc tends to 0}, $\lVert G^{c^2} \rVert_{1,\chi} \to 0$, as $c^{2} \to \infty$, which implies \eqref{L2 norm of dual Qc2 tends to 0} and we are done.
		\end{proof}
		We now come to the proof of Theorem \ref{teoKato}.
		As mentioned above, we use theory of sesquilinear forms. Specifically,  through the representation theorem   \cite[Theorem 2.1 VI]{KatoLI:tesi}, we show that $\mathcal{L_\chi}$,  defined  on $\mathcal{D_\chi}$,  is associated  to an appropriate densely defined, symmetric, bounded from below and closed form on $L^2(\mu_\chi)$.  The form $h$ in question, which we will also need in Section \ref{Estimates for  q1 bounded from below}, is  defined by     \begin{align}\label{definition of form h}
			h = h_0 + h', \quad h' = h_1 + h_2,
		\end{align}
		where
		\begin{align*}
			h_0[u] = \sum_{i=1}^{\ell}\lVert X_i u \rVert_{2, \chi }^2, \qquad h_j[u] = \int_\mathcal{G} q_j \abs{u}^2 \,d\mu_\chi \hspace{2mm}\text{ for } j =1,2,
		\end{align*}
		and $u \in \mathcal{D}(h):= L^2_1(\mu_\chi) \cap \mathcal{D}((q_1 + q^*)^{1/2}) $.      By     Proposition \ref{EstimateBesselForqconstant}, $h$ is well defined on $\mathcal{D}(h)$. Moreover, $h$ is densely defined,  as $q_1 \in L^1_{\loc}$ implies that $C^\infty_c \subset   \mathcal{D}(h)$. Since the potentials we consider are realvalued, $h$ is symmetric on $L^2(\mu_\chi)$.  Proposition \ref{EstimateBesselForqconstant} also implies that, for every $\epsilon>0$,   there exists $M_\epsilon>0$ such that, for  $u \in \mathcal{D}(h)$,
		\begin{align*}
			h[u] &= \sum_{i=1}^\ell \lVert X_i u \rVert_{2,\chi}^2 + \int_\mathcal{G} q_1 \abs{u}^2\,d\mu_\chi+ \int_\mathcal{G} q_2 \abs{u}^2\,d\mu_\chi\\
			& \geq  \sum_{i=1}^\ell \lVert X_i u \rVert_{2,\chi}^2 - q^* \lVert u \rVert_{2, \chi }^2 -[\epsilon \lVert u \rVert_{L^2_1(\mu_\chi)}^2 + M_\epsilon \lVert u \rVert_{2, \chi }^2].
		\end{align*}
		Since by \cite[Proposition 3.3]{TB:Sobolev Embeddings} there exists
		$C>0$ such that
		\begin{align*}
			\lVert u \rVert_{2, \chi}^2 + \sum_{i=1}^\ell \lVert X_iu \rVert_{2,\chi }^2  \geq C    \lVert u \rVert_{L^2_1(\mu_\chi)}^2,
		\end{align*}
		then
		\begin{align}\label{Bound from below of h[u] in terms of eps}
			h[u] &\geq  \left(C- \epsilon\right) \lVert u \rVert_{L^2_1(\mu_\chi)}^2 - (1+q^*+M_\epsilon) \lVert u \rVert_{2, \chi }^2.
		\end{align}
		In particular, $h$ is bounded from below.
		
		We can now prove Theorem \ref{teoKato}.
		\begin{proof}[Proof of Theorem \ref{teoKato}] To apply  \cite[Theorem 2.1 VI]{KatoLI:tesi}, we need to prove that $h$ is closed. By  \cite[Theorem 1.11 VI]{KatoLI:tesi}, $h_0 + h_1$ is closed. Then,
			\cite[Theorem  1.33]{KatoLI:tesi}, together with  Proposition \ref{EstimateBesselForqconstant}, implies that $h$ is closed. Thus, we can apply \cite[Theorem  2.1]{KatoLI:tesi} and obtain there exists a selfadjoint operator $\mathcal{H}$ associated to $h$,  bounded from below (see \cite[Theorem 2.6 VI]{KatoLI:tesi}), with  domain $\mathcal{D}(\mathcal{H}) \subset   \mathcal{D}(h)$.  We conclude the proof by showing that $\mathcal{H }= \mathcal{L_\chi}$. This is where Proposition \ref{prop3} comes into play.     We firstly show that $\mathcal{H} \subset   \mathcal{L_\chi}$. Let $u \in \mathcal{D}(\mathcal{H})$. For every $v \in C^\infty_c \subset   \mathcal{D}(h)$, since $u \in L^2_1(\mu_\chi)$,
			\begin{align*}
				\langle \mathcal{H}u, v \rangle_{\chi} = h[u,v] =  \langle u, \Delta_\chi v \rangle_{\chi} + \int_\mathcal{G} V u \overline{v} \,d \mu_\chi
			\end{align*}
			and so
			\begin{align}\label{equality which states that H is in Lchi}
				\langle u, \Delta_\chi v \rangle_{\chi} = \int_\mathcal{G} (\mathcal{H}u -V u) \overline{v}  \,d\mu_\chi.
			\end{align}
			Note that $Vu \in L^1_{\loc}$  since
			\begin{align}\label{qu in L1loc if u in Dh}
				2 \abs{Vu} \leq \abs{V} (1 + \abs{u}^2) = \abs{V} + \abs{V}\abs{u}^2,
			\end{align}
			where $\abs{V} \in L^1_{\loc}$ and $u \in \mathcal{D}(h)$ implies that $\abs{V}\abs{u}^2 \in L^1(\mu_\chi)$. Since $\mathcal{H}u \in L^2(\mu_\chi)\subset    L^1_{\loc}$, \eqref{equality which states that H is in Lchi} means that  $\Delta_\chi u $ can be defined as a distribution which agrees with the function $\mathcal{H}u -V u$ in $L^1_{\loc}$. Thus,   $\mathcal{H}u = \Delta_\chi u + Vu \in L^2(\mu_\chi)$ so that,  by definition, $u \in\mathcal{D_\chi}$ and $\mathcal{L_\chi} u = \mathcal{H}u$.
			
			Now suppose that $u \in \mathcal{D_\chi}$. It suffices to show that $u \in \mathcal{D}(\mathcal{H})$. Since  $\mathcal{H}$ is selfadjoint and bounded from below (thus m-sectorial), if $\zeta >0$ is large enough, $\mathcal{H}+ \zeta I$ is bijective  and  $(\mathcal{H} + \zeta I)^{-1}$ is bounded on $L^2(\mu_\chi)$. Setting $v_\zeta := (\mathcal{H} + \zeta I)^{-1}(\mathcal{L_\chi} + \zeta I)u$, we have that $(\mathcal{H} + \zeta I)v_\zeta = (\mathcal{L_\chi} + \zeta I)u$. Since we have already shown that $\mathcal{H} \subset   \mathcal{L_\chi}$,
			\begin{align*}
				(\mathcal{L_\chi} + \zeta I)w = 0,
			\end{align*}
			where $w := u-v_\zeta$. By Proposition \ref{prop3}, for $\zeta$ even larger if necessary, we obtain $w = 0$, meaning that $u = v_\zeta\in \mathcal{D}(\mathcal{H})$.
		\end{proof}
		
		\section{Some estimates with  $q_1$ bounded from below}\label{Estimates for  q1 bounded from below}    In this section, we obtain estimates for functions in $L^2(\mu_\chi)$ satisfying further regularity  properties (such as  belonging to $\mathcal{ D}_\chi$). We will need these results to extend Theorem \ref{teoKato}  to Theorem \ref{New Katothm For qstar General}. For now, we continue to assume $q_1$ to be as in condition \ref{condition1},  so that, by Theorem \ref{teoKato}, the associated operator  $\mathcal{L_\chi}$  is selfadjoint on $\mathcal{D_\chi}$.
		
		We denote by $L^2_{-1}(\mu_\chi)$ the antidual of the Hilbert space $L^2_1(\mu_\chi)$. Since $L^2_1(\mu_\chi) \subset    L^2(\mu_\chi)$ is dense and $L^2_1(\mu_\chi)$ is reflexive,
		\begin{align*}
			L^2_1(\mu_\chi) \subset   L^2(\mu_\chi) \subset   L^2_{-1}(\mu_\chi)
		\end{align*}
		are dense. We may consider the elements of $L^2_{-1}(\mu_\chi)$ distributions since $C^\infty_c  \subset      L^2_1(\mu_\chi)$.
		
		Lemma \ref{FirstEstimate} is  the first estimate we  need to refine Theorem \ref{teoKato}.
		\begin{lem}\label{FirstEstimate}
			Suppose $u \in L^2(\mu_\chi)$, $Vu \in L^1_{\loc}$ and $\mathcal{L}_\chi u \in L^2_{-1}(\mu_\chi)$. Then $u \in L^2_1(\mu_\chi
			) \cap \mathcal{D}((q_1 + q^*)^{1/2})$ and
			\begin{align}\label{FirstEstimateIneq}
				\lVert u \rVert_{L^2_1(\mu_\chi)} \lesssim \lVert \mathcal{L}_\chi u \rVert_{L^2_{-1}(\mu_\chi)} +  (q^* + 1 +M)^{1/2} \lVert u \rVert_{2, \chi } ,
			\end{align}
			for appropriate $M \in (0, \infty)$.
		\end{lem}
		\begin{proof}
			Let $h$ be the form as in \eqref{definition of form h}, defined on the   vector space $\mathcal{D}(h)$. By  \eqref{Bound from below of h[u] in terms of eps},  if $\epsilon$ is small enough,
			\begin{align}\label{h + c2 norm}
				h[u] + (2+q^*+M_\epsilon) \lVert u \rVert_{2, \chi }^2 \geq \lVert u \rVert_{2, \chi }^2.
			\end{align}
			Fixing such $\epsilon$, it follows that  $\mathcal{D}(h)$ endowed with the norm
			\begin{align*}
				[h[\cdot] + c^2\lVert \cdot \rVert_{2, \chi }^2]^{1/2},
			\end{align*}
			where $c^2 \geq (2+q^*+M_\epsilon)$ is  a Hilbert space. Thus,  considering   the domain $\mathcal{D_\chi}$ of $\mathcal{L_\chi}$ with the same norm, we  have the continuous inclusions
			\begin{align*}
				\mathcal{    D}_\chi \subset  \mathcal{D}(h) \subset  L^2_1(\mu_\chi) \subset  L^2(\mu_\chi) \subset  L^2_{-1}(\mu_\chi) \subset  \mathcal{D}(h)',
			\end{align*}
			which are dense    since $\mathcal{    D}(h)$  is  reflexive.  The operator $\mathcal{L_\chi}$ on $\mathcal{D_\chi}$ taking values in $L^2(\mu_\chi)$ can be extended to a  linear map $\mathcal{L_\chi}'\colon \mathcal{D}(h) \to  \mathcal{D}(h)'$ in the following way
			\begin{align*}
				(     \mathcal{L_\chi}'w, u )_{\chi} =h[w,u] \in \mathbb{C} \qquad \forall w,u \in \mathcal{D}(h).
			\end{align*}
			We have that  $\mathcal{L_\chi}'$ coincides with $\mathcal{L}_\chi$ taken in the distributional sense on $\mathcal{D}(h)$, as we now show. As seen in \eqref{qu in L1loc if u in Dh}, $Vw \in L^1_{\loc}$ for every $w \in \mathcal{D}(h)$.  Take $\psi \in C^\infty_c$. Then
			\begin{align*}
				( \mathcal{L_\chi}'w, \psi )_{\chi} =\sum_{i=1}^\ell \int_\mathcal{G} X_i w \overline{X_i \psi} \, d\mu_\chi + \int_\mathcal{G} V w \overline{\psi} \, d\mu_\chi = \langle w, \mathcal{L}_\chi \psi \rangle_{\chi},
			\end{align*}
			since $X_i \psi \in C^\infty_c$ and $w \in L^2_1(\mu_\chi)$, which means that   $\mathcal{L_\chi}'$ coincides with $ \mathcal{L}_\chi$ on $\mathcal{D}(h)$.
			
			By \eqref{h + c2 norm},   $ \mathcal{L_\chi}'+ c^2I$ is injective, and so is $ \mathcal{L_\chi}+ c^2I$ on $\mathcal{D}_\chi$. Moreover,  $ \mathcal{L_\chi}'+ c^2I$  is bounded with norm equal to one and, by the Riesz representation theorem on $D(h)$,  it is surjective. This means that it is bicontinuous.

			Now, take $u$ as in the hypotheses. We want to prove that $u \in L^2_1(\mu_\chi) \cap \mathcal{D}((q_1 + q^*)^{1/2})$ by showing that $u \in \mathcal{D}(h)$.  Since $( \mathcal{L}_\chi + c^2)u \in L^2_{-1}(\mu_\chi) \subset  \mathcal{D}(h)'$,  there is $w \in \mathcal{D}(h)$ such that
			\begin{align*}
				( \mathcal{L}_\chi + c^2)w = (  \mathcal{L_\chi}' + c^2I) w = ( \mathcal{L}_\chi + c^2)u.
			\end{align*}
			If we show that $u = w$, we obtain that $u \in L^2_1(\mu_\chi) \cap \mathcal{D}((q_1 + q^*)^{1/2})$.
			Let  $v := u-w$. We  have that $\mathcal{L}_\chi v = -c^2 v$. Note that $v \in \mathcal{D_\chi}$ since $v \in L^2(\mu_\chi)$ and $Vu, Vw \in L^1_{\loc}$. Then  $v = 0$ since $\mathcal{L }_\chi+ c^2I $ is injective on $\mathcal{D}_\chi$. Thus, $ u = w \in \mathcal{D}(h) = L^2_1(\mu_\chi
			) \cap \mathcal{D}((q_1 + q^*)^{1/2})$.
			
			We now focus on \eqref{FirstEstimateIneq} and firstly prove that it is satisfied by elements of $ \mathcal{D_\chi}$. Indeed, given $w \in \mathcal{D_\chi}$, for every $N \in (0, \infty)$,
			\begin{align*}
				h[w] = \langle\mathcal{ L}_\chi w, w\rangle_{\chi} \leq \lVert \mathcal{L_\chi} w \rVert_{L^2_{-1}(\mu_\chi)} \lVert w \rVert_{L^2_1(\mu_\chi)} \leq N \lVert \mathcal{L_\chi} w \rVert_{L^2_{-1}(\mu_\chi)}^2 + \frac{1}{4N} \lVert w \rVert_{L^2_1(\mu_\chi)}^2.
			\end{align*}
			By  \eqref{Bound from below of h[u] in terms of eps}, for every $\epsilon >0$,
			\begin{align*}
				\left(C-\epsilon - \frac{1}{4N}\right)    \lVert w \rVert_{L^2_1(\mu_\chi)}^2  \leq N \lVert\mathcal{ L }_\chi w \rVert_{L^2_{-1}(\mu_\chi)}^2 + (1 + q^* + M_\epsilon) \lVert w \rVert_{2, \chi }^2.
			\end{align*}
			Then, for appropriate choices of $\epsilon$ and $N$, there exists $M >0$ such that
			\begin{align}\label{FirstL21 and dual estimate for Dchi}
				\lVert w \rVert_{L^2_1(\mu_\chi)} \lesssim \lVert \mathcal{L_\chi} w \rVert_{L^2_{-1}(\mu_\chi)} + (1 + q^* + M)^{1/2} \lVert w \rVert_{2, \chi },
			\end{align}
			which is  \eqref{FirstEstimateIneq} for $w$ in place of $u$.  Define $f := (\mathcal{L_\chi} + c^2I ) w \in L^2(\mu_\chi).$  Then $ w =(\mathcal{L_\chi} + c^2I )^{-1}f$ (see m-sectoriality) and
			\begin{align*}
				\mathcal{    L}_\chi w =  f- c^2w = f - c^2 (\mathcal{L_\chi} + c^2I )^{-1}f.
			\end{align*}
			Thus, \eqref{FirstL21 and dual estimate for Dchi} becomes
			\begin{align}\label{Second21 and dual estimate for Dchi}
				\lVert  (\mathcal{L_\chi} + c^2I )^{-1}f \rVert_{L^2_1(\mu_\chi)} \lesssim \lVert f - c^2(\mathcal{L_\chi} + c^2 I )^{-1}f \rVert_{L^2_{-1}(\mu_\chi)} + (1 + q^* + M)^{1/2} \lVert  (\mathcal{L_\chi} + c^2 I )^{-1}f \rVert_{2, \chi }.
			\end{align}
			Note that $f$ can be any element of $L^2(\mu_\chi)$   since $(\mathcal{L_\chi} + c^2 I) \mathcal{D_\chi} = L^2(\mu_\chi)$.
			
			Since $(\mathcal{L_\chi}' + c^2I )^{-1}$  maps $\mathcal{D}(h)'$ into $\mathcal{D}(h)$  continuously, a fortiori it is continuous   acting on   $L^2_{-1}(\mu_\chi)$ taking values in $L^2_1(\mu_\chi)$.  Moreover, $(\mathcal{L_\chi}' + c^2I )^{-1}$ is an extension of  $(\mathcal{L_\chi} + c^2I )^{-1}$, which, by the first part of the statement, maps $L^2_{-1}(\mu_\chi)$  into  $L^2_1(\mu_\chi)$. Thus,   if $\mathcal{L_\chi}$ is replaced by $\mathcal{L_\chi}'$ in \eqref{Second21 and dual estimate for Dchi}, the same inequality holds for every $f \in L^2_{-1}(\mu_\chi)$, since $L^2(\mu_\chi)$ is dense in $L^2_{-1}(\mu_\chi)$. If we write $g := (\mathcal{L_\chi}' + c^2 )^{-1}f$ for such $f$, then  \eqref{Second21 and dual estimate for Dchi} becomes \eqref{FirstEstimateIneq} for $g$ in place of $u$. We have that $g$ may be any element of $\mathcal{D}(h)$ such that $(\mathcal{L_\chi}  + c^2 )g \in L^2_{-1}(\mu_\chi)$ or equivalently such that $\mathcal{L}_\chi g \in L^2_{-1}(\mu_\chi)$. Since $u$ in the hypotheses satisfies this, we are done.
		\end{proof}

		From this point forward, we work towards refining Theorem \ref{teoKato} through a limiting  argument  determined by   an exhaustion family  $(\phi_n)_{n \in \mathbb{N}}$ as in Definition \ref{defin regular exhaustion couple}.  Let $C\in \mathbb{N}$ be such that $\phi_n = 0 $ on $(B_{2n + C})^c$ for every $n \in \mathbb{N} $. We still have $q_1$  as in \ref{condition1}.
		
		Consider
		\begin{align}\label{defin of L21loc}
			&    L^2_1(\mu_\chi)_{\loc}:= \set{f \in \mathcal{D}' : \phi f \in     L^2_1(\mu_\chi) \text{ for every }\phi \in C^\infty_c }\\
			\nonumber&= \set{f\in \mathcal{D}' :  \forall U \subset
				G \text{ precompact and open  }\exists g \in     L^2_1(\mu_\chi) \text{ such that }f=g \text{ on }U},
		\end{align}
		where precompact sets are taken with respect to the manifold topology. The two sets in \eqref{defin of L21loc} are equal. Indeed, let $f \in \mathcal{D}'$ such that, for every $\phi \in C^\infty_c$,   $ \phi f \in L^2_1(\mu_\chi)$ and take a precompact set $U$ in $\mathcal{G}$. Then, there exists $\phi \in C^\infty_c$ such that $\phi =1$ on $\overline{U}$, by which $g := \phi f = f \in L^2_1(\mu_\chi)$ on $U$. On the other hand assume $f \in \mathcal{D}'$ is such that, for any precompact $U$ in  $\mathcal{G}$, $f$ agrees with a function $g \in L^2_1(\mu_\chi)$ on  $U$. Then, given $\phi \in C^\infty_c$, $f$ agrees with a function $g_\phi \in L^2_1(\mu_\chi)$ on a neighborhood of $\supp\phi$. Since $L^2_1(\mu_\chi)$ is closed with respect to multiplication by functions in $C^\infty_c$, $\phi f \in L^2_1(\mu_\chi)$.

	To show that $u \in L^2(\mu_\chi)$ is in $L^2_1(\mu_\chi)_{\loc}$, it suffices to prove that $\phi_n u \in L^2_1(\mu_\chi)$ for every $n \in \mathbb{N}$. Given $n \in \mathbb{N}$, let
		\begin{align*}
			L^2_1(B_n, \mu_\chi) := \set{ f \in \mathcal{D}' \colon \exists g \in L^2_1(\mu_\chi) \text{ such that }f=g \text{ on }B_n}
		\end{align*}
		and, for $f \in     L^2_1(B_n, \mu_\chi)$, 
		\begin{align*}
			\lVert f \rVert_{L^2_1(B_n,\mu_\chi )} := \lVert g \rVert_{L^2(B_n, \mu_\chi)} + \sum_{j=1}^{\ell}\lVert X_jg \rVert_{L^2 (B_n, \mu_\chi)}.
		\end{align*}
		\begin{prop}\label{Local estimate prop Bn}
			Let $\mathcal{L_\chi}$ be such that $q_1$ satisfies \ref{condition1}. Suppose  $u \in L^2(\mu_\chi)$, $Vu \in L^1_{\loc}$ and $\mathcal{L}_\chi u \in L^2_{\loc}$. Then, $u \in L^2_1(\mu_\chi)_{\loc}$ and there exists $M>0$ such that, for every $n \in \mathbb{N}  $,
			\begin{align*}
				\lVert u \rVert_{L^2_1(B_n,\mu_\chi )} \lesssim    \lVert  \mathcal{L_\chi} u \rVert_{L^2(B_{2n+C},\mu_\chi)} + C_n\lVert u \rVert_{2,\chi} + (q^* + 1 +M)^{1/2} \lVert  u \rVert_{2, \chi },
			\end{align*}
			where $C_n \lesssim 1$ uniformly in $n$.
		\end{prop}
		\begin{proof}
			Consider $u$ as in the hypotheses. We prove that, for every $n \in  \mathbb{N} $, $\phi_n u \in L^2_1(\mu_\chi)$. Let $n \in  \mathbb{N}$. By \eqref{LeibnizEquality} applied to $u$ and to $\phi_n$,
			\begin{align}\label{Leibnitz rule for phin}
				\mathcal{    L}_\chi (\phi_n u) = \phi_n \mathcal{L_\chi} u -2 \nabla \phi_n \cdot \nabla u + (\Delta_\chi \phi_n) u.
			\end{align}
			We want to apply Lemma \ref{FirstEstimate} to $\phi_n u$.
			Naturally, $\phi_n u \in L^2(\mu_\chi)$ and $V \phi_n u \in L^1_{\loc}$. We have that $\phi_n \mathcal{L_\chi} u, (\Delta_\chi \phi_n) u \in L^2(\mu_\chi)$ and
			\begin{itemize}
				\item $\lVert \phi_n \mathcal{L_\chi} u \rVert_{2, \chi } \leq \lVert  \mathcal{L_\chi} u \rVert_{L^2(B_{2n+C},\mu_\chi)}$;
				\item $ \lVert (\Delta_\chi \phi_n) u \rVert_{2, \chi } \leq  \lVert \Delta_\chi \phi_n \rVert_\infty  \lVert  u \rVert_{2, \chi }$.
			\end{itemize}
			By \eqref{Leibnitz rule for phin}, to conclude   that $\mathcal{L}_\chi (\phi_n u) \in L^2_{-1}(\mu_\chi)$, it suffices to show that $\nabla \phi_n \cdot \nabla u \in L^2_{-1}(\mu_\chi).$ As in  Remark \ref{LeibnizRule},  $\nabla \phi_n \cdot \nabla u $ is the distribution
			\begin{align*}
				\psi \in C^\infty_c \mapsto \sum_{i=1}^\ell  \int_\mathcal{G} u X_i^{*,\chi} [(X_i \phi_n) \overline{\psi} ] d \mu_\chi.
			\end{align*} We have
			\begin{align*}
				\int_\mathcal{G} u X_i^{*,\chi} [(X_i \phi_n) \overline{\psi} ]d \mu_\chi = \int_\mathcal{G} u [-(X_i \phi_n) (X_i\overline{\psi} ) - (X_i^2 \phi_n + c_i X_i \phi_n) \overline{\psi}]d \mu_\chi,
			\end{align*}
			by which
			\begin{align*}
				\sum_{i=1}^\ell  \int_\mathcal{G} u X_i^{*,\chi} [(X_i \phi_n) \overline{\psi} ] d \mu_\chi = \sum_{i=1}^{\ell} \int_\mathcal{G} u(-X_i \phi_n) (X_i \overline{\psi}) d \mu_\chi + \int_\mathcal{G} u (\Delta_\chi \phi_n) \overline{\psi}d \mu_\chi.
			\end{align*}
			Then, by Cauchy--Schwarz
			\begin{align*}
				&    \abs{\sum_{i=1}^\ell  \int_\mathcal{G} u  X_i^{*,\chi} [(X_i \phi_n) \overline{\psi} ] d \mu_\chi} \leq \sum_{i=1}^{\ell} \int_\mathcal{G} \abs{u}\abs{X_i \phi_n} \abs{X_i \psi }\chi d\lambda + \int_\mathcal{G}\abs{ u }\abs{\Delta_\chi \phi_n} \abs{\psi}\chi d\lambda \\
				&\leq  \lVert u \rVert_{2,\chi}  \left( \sum_{i=1}^\ell\lVert X_i \phi_n \rVert_\infty \right)\left( \sum_{i=1}^\ell \lVert X_i  \psi \rVert_{2,\chi}\right) + \lVert u \rVert_{2,\chi} \lVert \psi \rVert_{2,\chi} \lVert \Delta_\chi \phi_n \rVert_\infty\\
				&\leq \lVert u \rVert_{2,\chi} \left(  \lVert \Delta_\chi \phi_n \rVert_\infty + \sum_{i=1}^\ell\lVert X_i \phi_n \rVert_\infty \right)    \left(\sum_{i=1}^\ell  \lVert X_i \psi \rVert_{2, \chi } +  \lVert  \psi \rVert_{2, \chi } \right)\\
				&\lesssim\lVert u \rVert_{2,\chi} \left(  \lVert \Delta_\chi \phi_n \rVert_\infty + \sum_{i=1}^\ell\lVert X_i \phi_n \rVert_\infty \right)     \lVert \psi\rVert_{L^2_1(\mu_\chi)},
			\end{align*}
			where we have also used     \cite[Proposition 3.3]{TB:Sobolev Embeddings}.
			Thus,  $\nabla \phi_n \cdot \nabla u\in L^2_{-1}(\mu_\chi)$ with norm bounded from above by
			\begin{align*}
				K \lVert u \rVert_{2,\chi} \left(  \lVert \Delta_\chi \phi_n \rVert_\infty + \sum_{i=1}^\ell\lVert X_i \phi_n \rVert_\infty \right)
			\end{align*}
			for some $K>0$. By \eqref{Leibnitz rule for phin},
			this implies that $\mathcal{L_\chi} (\phi_n u) \in L^2_{-1}(\mu_\chi)$,  so 
			Lemma \ref{FirstEstimate} gives that $\phi_n u \in L^2_1(\mu_\chi) \cap \mathcal{D}((q_1 + q^*)^{1/2})$ and
			\begin{align}\label{Local estimate for phin u }
				\lVert &\phi_n u \rVert_{L^2_1(\mu_\chi)} \lesssim \lVert \mathcal{L }(\phi_n u) \rVert_{L^2_{-1}(\mu_\chi)} + (q^* + 1 +M)^{1/2} \lVert\phi_n u \rVert_{2, \chi } \\
				\nonumber    &\lesssim \lVert  \mathcal{L_\chi} u \rVert_{L^2(B_{2n+C},\mu_\chi)} + \lVert u \rVert_{2,\chi} \left(  \lVert \Delta_\chi \phi_n \rVert_\infty + \sum_{i=1}^\ell\lVert X_i \phi_n \rVert_\infty \right) + (q^* + 1 +M)^{1/2} \lVert\phi_n u \rVert_{2, \chi }.
			\end{align}
			Since $\phi_n u \in L^2_1(\mu_\chi)$ for every $n \in \mathbb{N}$, $u \in L^2_1(\mu_\chi)_{\loc}$. Moreover, since $\phi_n u = u $ on $B_n$,
			\begin{align*}
				\lVert u \rVert_{L^2_1(B_n,\mu_\chi)} =     \lVert \phi_n u \rVert_{L^2_1(B_n,\mu_\chi)} \lesssim  \lVert \phi_n u \rVert_{L^2_1(\mu_\chi)},
			\end{align*}
			once again by \cite[Proposition 3.3]{TB:Sobolev Embeddings}.
			Together with \eqref{Local estimate for phin u }, this gives
			\begin{align*}
				\lVert &u \rVert_{L^2_1(B_n,\mu_\chi)}  \\
				&\lesssim \lVert \mathcal{ L} u \rVert_{L^2(B_{2n+C},\mu_\chi)} + \lVert u \rVert_{2,\chi} \left(  \lVert \Delta_\chi \phi_n \rVert_\infty + \sum_{i=1}^\ell\lVert X_i \phi_n \rVert_\infty \right) + (q^* + 1 +M)^{1/2} \lVert\phi_n u \rVert_{2, \chi }\\
				&\leq \lVert \mathcal{ L} u \rVert_{L^2(B_{2n+C},\mu_\chi)} + C_n \lVert u \rVert_{2,\chi} + (q^* + 1 +M)^{1/2} \lVert u \rVert_{2, \chi },
			\end{align*}
			where $C_n \lesssim 1$ uniformly in $n$ by definition of  exhaustion family.
		\end{proof}
		\section{A further extension of  Kato's theorem}\label{Section second extension of Kato thm}
		In this section we prove Theorem \ref{New Katothm For qstar General}.    In this case, we prove that $\mathcal{L_\chi}$ is selfadjoint by showing that it satisfies  \cite[Theorem VIII.3]{ReedSimon1}: we show that $\mathcal{L_\chi}$ is densely defined, symmetric and that
		\begin{align*}
			\Ran(\mathcal{L_\chi} + i I) = \Ran(\mathcal{L_\chi} - i I) = L^2(\mu_\chi).
		\end{align*}
	From here on out,  $q_1$ will be as in \ref{General q* condition}.	 Recall that we have fixed  an  exhaustion  family of cut-off functions  $ (\phi_n)_{n \in \mathbb{N}}$ (see Definition \ref{defin regular exhaustion couple}).  	  The first step  is to consider truncations of $\mathcal{L_\chi}$ defined according to  $  (\phi_n)_{n \in \mathbb{N}}$. Let $n \in \mathbb{N}$ and set
		\begin{align}\label{Truncated Lchi n}
			\mathcal{    L}^{(n)}_\chi= \Delta_\chi + V^{(n)},
		\end{align}
		where $V^{(n)} = q_1^{(n)} + q_2$ and
		\begin{equation*}
			q_1^{(n)}(x) =
			\begin{cases*}
				q_1(x) & if $x \in B_{2n+C}$ \\
				q_1(x) + q^*(\abs{x}) - q^*( 2n +C )  &  if $x \in (B_{2n+C})^c$.
			\end{cases*}
		\end{equation*}
		The truncation $\mathcal{L}^{(n)}_\chi  $ satisfies some useful properties:
		\begin{enumerate}
			\myitem{$\mathrm{(L1)}$}\label{Property1Ln} For every $n \in \mathbb{N}$, $\mathcal{L}^{(n)}_\chi  $ coincides with $\mathcal{L_\chi}$ on $B_{2n+C}$ and $q_1^{(n)} \geq -q^*( 2n +C )$;
			\myitem{$\mathrm{(L2)}$} \label{Property2 Ln} If $k,n \in \mathbb{N}$, $k < n$,
			\begin{equation*}
				q_1^{(n)} - q_1^{(k)}     =
				\begin{cases*}
					0 & on $B_{2k+C} $ \\
					q^*( 2k +C ) - q^*(\abs{\cdot})&  on $B_{2n+C} \setminus B_{2k+C}$\\
					q^*( 2k +C ) - q^*( 2n +C )& on $(B_{2n+C})^c$.
				\end{cases*}
			\end{equation*}
			Since  $q^*$ is monotone, $q_1^{(n)} - q_1^{(k)}$ is bounded and $q_1^{(n)} - q_1$ is locally   bounded.
		\end{enumerate}
		Item \ref{Property1Ln} means that, for every $n \in \mathbb{N} $,  $\mathcal{L_\chi}$ coincides on $B_{2n+C}$ with a Schrödinger operator of the form considered so far,  with $q^*$ replaced by $q^*( 2n +C )$.
		
		The next proposition is an extension of Proposition \ref{Local estimate prop Bn} to the case of $q_1$ as in \ref{General q* condition}. The statement is almost identical, the only difference being that $q^*$ is replaced by $q^*( 2n +C )$.
		
		\begin{prop}\label{SecondEstimateRr}
			Suppose $\mathcal{L_\chi}$ is such that $q_1$ satisfies \ref{General q* condition}.     Let $u \in L^2(\mu_\chi)$ such that $Vu \in L^1_{\loc}$ and $\mathcal{L_\chi} u \in L^2_{\loc}$. Then $u \in L^2_1(\mu_\chi)_{\loc}$ and there exists $M>0$ such that, for every $ n \in \mathbb{N}$,
			\begin{align*}
				\lVert u \rVert_{L^2_1(B_n,\mu_\chi)} \lesssim   \lVert \mathcal{ L}_\chi u \rVert_{L^2(B_{2n+C},\mu_\chi)} +C_n \lVert u \rVert_{2,\chi} + (q^*( 2n +C ) + 1 +M)^{1/2} \lVert  u \rVert_{2, \chi },
			\end{align*}
			where $C_n \lesssim 1$ uniformly in $n$.
		\end{prop}
		\begin{proof}
			Let $n \in \mathbb{N} $. We  make use of the operator $\mathcal{L}^{(n)}_\chi  $ defined in \eqref{Truncated Lchi n}.
			Let $u$ be as in the hypotheses. Then, item \ref{Property2 Ln} implies that
			\begin{align*}
				\mathcal{L}^{(n)}_\chi   u = \mathcal{L_\chi} u + (    q_1^{(n)}  - q_1) u \in L^2_{\loc}.
			\end{align*}
			By item \ref{Property1Ln},
			we can apply Proposition \ref{Local estimate prop Bn} to $u$ with $\mathcal{L}^{(n)}_\chi  $ in place of $\mathcal{L_\chi}$ and $q^*( 2n +C )$ in place of $q^*$, by which $u \in L^2_1(\mu_\chi)_{\loc}$ and
			\begin{align}\label{estimate with ns}
				\lVert u \rVert_{L^2_1(B_n,\mu_\chi)} \lesssim   \lVert  \mathcal{L}^{(n)}_\chi   u \rVert_{L^2(B_{2n+C},\mu_\chi)} + C_n\lVert u \rVert_{2,\chi} + (q^*( 2n +C ) + 1 +M)^{1/2} \lVert  u \rVert_{2, \chi },
			\end{align}
			where $C_n \lesssim 1$ uniformly in $n$.
			Finally, since $\mathcal{L}^{(n)}_\chi   u = \mathcal{L_\chi} u$ on $B_{2n+C}$, \eqref{estimate with ns} becomes
			\begin{align*}
				\lVert u \rVert_{L^2_1(B_n,\mu_\chi)} \lesssim   \lVert \mathcal{ L}_\chi u \rVert_{L^2(B_{2n+C},\mu_\chi)} + C_n\lVert u \rVert_{2,\chi} + (q^*( 2n+C ) + 1 +M)^{1/2} \lVert  u \rVert_{2, \chi },
			\end{align*}
			as desired.
		\end{proof}
		\begin{remark}\label{phin maps Dchi in Dchi q* const}
			Suppose $u \in \mathcal{D_\chi}$ and let  $n \in \mathbb{N}$. Then,   $\phi_n u \in \mathcal{D_\chi}$. In fact, we have that $\phi_n u \in L^2(\mu_\chi
			)$ and $V \phi_n u \in L^1_{\loc}$. Moreover, $u \in L^2_1(\mu_\chi)_{\loc}$ by Proposition \ref{SecondEstimateRr},  so the right hand side of \eqref{LeibnizEquality} applied to $u$ and to $\phi_n$ is in $L^2(\mu_\chi)$.
		\end{remark}
		To show that $\mathcal{L_\chi}$ is densely defined and symmetric on $\mathcal{D_\chi}$, we need Lemma \ref{Weak convergence of Lphin u} and the following observation.    Let $(f_n)_{n \in \mathbb{N}}$ be a bounded sequence in $L^2(\mu_\chi)$.
		Then, given $f \in L^2(\mu_\chi)$, if
		\begin{align}\label{Remark weak conv with dense}
			\langle f_n, w \rangle_\chi \underset{n}{\to}     \langle f, w \rangle_\chi \quad \forall w \in C^\infty_c,
		\end{align}
		then	$(f_n)_{n \in \mathbb{N}}$ converges  weakly in $L^2(\mu_\chi)$ to $f$.
		\begin{lem}\label{Weak convergence of Lphin u}
			Let  $u \in \mathcal{D_\chi}$. Then
			\begin{align*}
				\mathcal{L_\chi}(\phi_n u) \underset{n}\rightharpoonup\mathcal{ L} u, \quad \text{in }L^2(\mu_\chi).
			\end{align*}
		\end{lem}
		\begin{proof}
			By Remark \ref{phin maps Dchi in Dchi q* const}, if $u \in \mathcal{D_\chi}$ and $n\in \mathbb{N}$, then  $\phi_n u \in\mathcal{ D_\chi }$ and so 	$\mathcal{L_\chi}(\phi_n u) \in L^2(\mu_{\chi})$.  We apply   \eqref{LeibnizEquality} to $\phi_n$ and $u$ and pass to the weak limit for $n \to \infty$.
			Since $\phi_n$ and $\Delta_\chi \phi_n$ are bounded uniformly in $n$ and $\phi_n(x) \to_n 1$ and $\Delta_\chi \phi_n(x) \to_n 0$ for every $x \in \mathcal{G}$,  by the dominated convergence theorem, $ \phi_n \mathcal{L_\chi} u  \to_n \mathcal{L_\chi} u $ and $ (\Delta_\chi \phi_n)u \to_n 0$ in $L^2(\mu_\chi)$. Moreover, by Proposition \ref{SecondEstimateRr}, $u \in L^2_1(\mu_\chi)_{\loc}$, so that, for every $i \in \bm{\ell}$, $(X_i \phi_n)(X_i u) \in L^2(\mu_\chi)$.
			Thus,    it suffices to show that
			\begin{align}\label{weakconvOfDiff}
				(X_i \phi_n) (X_i u) \underset{n}\rightharpoonup 0\quad \forall i \in \bm{\ell}
			\end{align}
			for the statement to follow. We make use of  \eqref{Remark weak conv with dense}, firstly showing that the sequence $(    (X_i \phi_n) (X_i u))_{n}$ is bounded in $L^2(\mu_\chi)$.  By Proposition \ref{SecondEstimateRr} and by the properties of $\phi_n$,
			\begin{align*}
				\lVert& (X_i \phi_n) (X_i u) \rVert_{2,\chi} \lesssim \frac{1}{n} \lVert  u \rVert_{L^2_1(B_{2n+C},\mu_\chi)}\\
				& \lesssim \frac{1}{n}\left[ \lVert  \mathcal{L_\chi} u \rVert_{L^2(B_{4n+3C},\mu_\chi)} +C_{2n+C} \lVert u \rVert_{2,\chi} + (q^*(4n+3C) + 1 +M)^{1/2} \lVert  u \rVert_{2, \chi } \right]\\
				& \lesssim \frac{1}{n}\left[ \lVert  \mathcal{L_\chi} u \rVert_{2,\chi}   + (q^*( 4n+3C ) + 1 +M)^{1/2} \lVert  u \rVert_{2, \chi } \right]\\
				&\lesssim \frac{1 + \sqrt{q^*( 4n+3C )}}{n} \lesssim 1,
			\end{align*}
			since $q^*(n) = O(n^2)$ for $n \to \infty$. We also have that, for every $w \in C_c^\infty$,
			\begin{align*}
				\langle (X_i \phi_n) (X_i u),w\rangle_{\chi} \underset{n}{\to} 0.
			\end{align*}
			Indeed, since $\phi_n$ is constant outside of $B_{2n+C} \setminus B_n$, for every $n \in \mathbb{N}$ the function $(X_i \phi_n) (X_i u)$ is zero on $(B_{2n+C} \setminus B_n)^c$. Then, the sequence  $    (\langle (X_i \phi_n) (X_i u),w\rangle_{\chi})_{n}$ is eventually zero, as the support of $w$ does not intersect $B_{2n+C} \setminus B_n$ for large enough $n$.
			We have obtained \eqref{weakconvOfDiff}, which ends the proof.
		\end{proof}
		\begin{lem}\label{Dom Ln equal to Dom Lk and inclusions}
			Consider $\mathcal{L}^{(n)}_\chi  $ for $n \in \mathbb{N}$ and let $\mathcal{D}^{(n)}_\chi    $ be its  maximal domain
			\begin{align*}
				\mathcal{    D}^{(n)}_\chi := \set{u \in L^2(\mu_\chi) \colon \mathcal{L}^{(n)}_\chi   u \in L^2(\mu_\chi)\text{ and }Vu \in L^1_{\loc}}.
			\end{align*}
			Then,  $\mathcal{D}^{(n)}_\chi    $ does not depend on $n$ and, if we set $\widetilde{\mathcal{D_\chi}} = \mathcal{D}^{(n)}_\chi    $ for some $n$,
			\begin{align*}
				u \in \mathcal{D_\chi} \cup \widetilde{\mathcal{D_\chi}} \implies \phi_m u \in \mathcal{D_\chi} \cap \widetilde{\mathcal{D_\chi}}\quad \forall m \in \mathbb{N}.
			\end{align*}
			Moreover, if $\supp\phi_m \subset  B_{2n+C}$, then $\mathcal{L}^{(n)}_\chi   (\phi_m u) = \mathcal{L_\chi} (\phi_m u)$.
		\end{lem}
		\begin{proof}
			Let $n,k \in \mathbb{N}$, $k<n$. Since
			\begin{align*}
				\mathcal{L}^{(n)}_\chi   = \mathcal{L}^{(k)}_\chi  + q^{(n)} - q^{(k)},
			\end{align*}
			and $q^{(n)} - q^{(k)}$ is bounded by \ref{Property2 Ln},  $\mathcal{L}^{(n)}_\chi  $ and $\mathcal{L}^{(k)}_\chi $ have the same domain $\widetilde{\mathcal{D_\chi}}$. By \ref{Property1Ln},    if $f \in L^2(\mu_{\chi})$ is such that $\supp f \subset  B_{2n+C}$, we have that  $f \in \mathcal{D_\chi}$ if and only if $f \in \widetilde{\mathcal{D_\chi}}$, in which case  $\mathcal{L}^{(n)}_\chi   f = \mathcal{L_\chi} f$. By Remark  \ref{phin maps Dchi in Dchi q* const},
			\begin{align*}
				u \in \mathcal{D_\chi} \cup \widetilde{\mathcal{D_\chi}} \implies \phi_m u \in \mathcal{D_\chi} \cap \widetilde{\mathcal{D_\chi}}\quad \forall m \in \mathbb{N},
			\end{align*}
			as desired.
		\end{proof}
		\begin{cor}
			$\mathcal{D_\chi}$ is dense in $L^2(\mu_\chi)$.
		\end{cor}
		\begin{proof}
			By Theorem \ref{teoKato}, $\mathcal{L}^{(n)}_\chi  $ is selfadjoint for any $n \in \mathbb{N}$, so $\widetilde{\mathcal{D_\chi}}$ is dense in $L^2(\mu_\chi)$. Moreover, adapting  Lemma \ref{Dom Ln equal to Dom Lk and inclusions} and Remark \ref{phin maps Dchi in Dchi q* const} we get
			$C_c^\infty \widetilde{\mathcal{D_\chi}} \subset  \mathcal{D }_\chi.$
			Since $C_c^\infty \widetilde{\mathcal{D_\chi}}$ is dense in $L^2(\mu_\chi)$,  $\mathcal{D_\chi}$ too is dense in $L^2(\mu_\chi)$.
		\end{proof}
		We can now prove Theorem \ref{New Katothm For qstar General}.
		\begin{proof}[Proof of Theorem \ref{New Katothm For qstar General}] To conclude by \cite[Theorem VIII.3]{ReedSimon1},  we  need to prove that $\mathcal{L_\chi}$ is symmetric on $\mathcal{D_\chi}$ and that
			\begin{align*}\Ran(\mathcal{L_\chi} + i I) = \Ran(\mathcal{L_\chi} - i I) = L^2(\mu_\chi).
			\end{align*}
			Step 1: $\mathcal{L_\chi}$ is symmetric on $\mathcal{D_\chi}$.

			Let $u,v \in \mathcal{D_\chi}$. We need to prove that
			\begin{align*}
				\langle \mathcal{L_\chi}u, v \rangle_\chi =     \langle u,\mathcal{ L}_\chi v \rangle_\chi.
			\end{align*}
			Note that, for every $n \in \mathbb{N} $, we have $\phi_n u, \phi_n v \in \widetilde{\mathcal{D_\chi}}$  by Lemma \ref{Dom Ln equal to Dom Lk and inclusions}.     We firstly show that
			\begin{align}\label{convergence of double index sequence}
				\langle \mathcal{L}^{(n)}_\chi   (\phi_n u), \phi_n v \rangle_{\chi} \underset{n}{\to} \langle \mathcal{L_\chi}u,v \rangle_\chi.
			\end{align}
			We have
			\begin{align*}
				|    \langle \mathcal{L}^{(n)}_\chi   (\phi_n u), \phi_n v \rangle_{\chi} - \langle \mathcal{L_\chi}u,v \rangle_\chi| &\leq    |\langle \mathcal{L}^{(n)}_\chi   (\phi_n u), \phi_n v -v \rangle_{\chi}| + |\langle  \mathcal{L}^{(n)}_\chi   (\phi_n u) - \mathcal{L_\chi}u,v \rangle_\chi|\\
				&\leq \lVert  \mathcal{L}^{(n)}_\chi   (\phi_n u) \rVert_{2,\chi} \lVert \phi_n v -v \rVert_{2,\chi} + |\langle  \mathcal{L}^{(n)}_\chi   (\phi_n u) - \mathcal{L_\chi}u,v \rangle_\chi|.
			\end{align*}
			By Lemma \ref{Weak convergence of Lphin u},    $\mathcal{L_\chi}(\phi_n u) \rightharpoonup_n \mathcal{L_\chi} u$, which implies that
			\begin{align*}
				|\langle  \mathcal{L}^{(n)}_\chi   (\phi_n u) - \mathcal{L}_\chi u,v \rangle_\chi| \underset{n}{\to} 0
			\end{align*}
			and that the sequence $(\mathcal{L}^{(n)}_\chi   (\phi_n u))_{n \in \mathbb{N} }$ is bounded, say by $B>0$. Then,
			\begin{align*}
				\lVert  \mathcal{L}^{(n)}_\chi   (\phi_n u) \rVert_{2,\chi} \lVert \phi_n v -v \rVert_{2,\chi} \leq B    \lVert \phi_n v -v \rVert_{2,\chi} \underset{n}{\to} 0,
			\end{align*}
			since $\phi_n v \to_n v$ in $L^2(\mu_\chi)$. This gives us \eqref{convergence of double index sequence}.     Similarly
			\begin{align*}
				\langle \phi_n u, \mathcal{L}^{(n)}_\chi   (\phi_n v) \rangle_{\chi} \underset{n}{\to} \langle u,\mathcal{L_\chi}v \rangle_\chi.
			\end{align*}
			Thus, to conclude, notice that
			\begin{align*}
				\langle \mathcal{L}^{(n)}_\chi  (\phi_n u),  \phi_n v \rangle_{\chi}    =    \langle \phi_n u, \mathcal{L}^{(n)}_\chi   (\phi_n v) \rangle_{\chi},
			\end{align*}
			since $\mathcal{L}^{(n)}_\chi  $ is selfadjoint on $\widetilde{\mathcal{D_\chi}}$ by Theorem \ref{teoKato}.
			
			Step 2: $\mathcal{L_\chi}$ is closed.
			
			Assume that $(u_n)_{n \in \mathbb{N}} $ is a sequence in $\mathcal{D_\chi}$ converging in $L^2(\mu_\chi)$ to $u \in L^2(\mu_\chi)$ and that $(\mathcal{L_\chi} u_n)_{n \in \mathbb{N}}$ converges in $L^2(\mu_\chi)$ to $f \in L^2(\mu_\chi)$. We must show that $u \in \mathcal{D_\chi}$ and $\mathcal{L_\chi} u = f$. Firstly, $(u_n)_{n \in \mathbb{N}} $ and $(\mathcal{L}_\chi u_n)_{n \in \mathbb{N}}$  are Cauchy sequences in $L^2(\mu_\chi)$.  Proposition \ref{SecondEstimateRr} implies that $(u_n)_{n \in \mathbb{N}} $ is a Cauchy sequence in $L^2_1(B_{m},\mu_\chi)$ for every $m \in \mathbb{N} $, thus   $u \in L^2_1(\mu_\chi)_{\loc}$. For $k \in \mathbb{N}$, by \eqref{LeibnizEquality} applied to $\phi_k$ and $u_n$,
			\begin{align*}
				\mathcal{L}^{(k)}_\chi  (\phi_k u_n) = \mathcal{L_\chi} ( \phi_k u_n)= \phi_k \mathcal{L_\chi} u_n -2 \nabla \phi_k \cdot \nabla u_n   + (\Delta_\chi \phi_k) u_n.
			\end{align*}
			Now fix $k$ and let $n \to \infty$. Since $u_n \to_n u$ in $L^2(\mu_\chi)$,  $\mathcal{L_\chi} u_n \to_n f$ in $L^2(\mu_\chi)$ and $ X_i u_n \to_n X_i u$ for every $i \in \bm{\ell}$ in $L^2(B_{2k+C},\mu_\chi)$, we have that
			\begin{align}\label{Lkphikun converges in L2}
				\mathcal{L}^{(k)}_\chi  ( \phi_k u_n) \underset{n}{\to} \phi_k f -2  \nabla \phi_k \cdot \nabla u + (\Delta_\chi \phi_k) u
			\end{align} in $L^2(\mu_\chi
			)$.
			By Lemma \ref{Dom Ln equal to Dom Lk and inclusions},       $\phi_k u \in \widetilde{\mathcal{D_\chi}}$  and  $\phi_k u_n \to_n \phi_k u$ in $L^2(\mu_\chi)$. Moreover, \eqref{Lkphikun converges in L2} states that $    \mathcal{L}^{(k)}_\chi  ( \phi_k u_n)$ converges in $L^2(\mu_\chi)$. Then, since $ \mathcal{L}^{(k)}_\chi $ is closed, 
			\begin{align}\label{Leibnitz n and k only k}
				\mathcal{L}^{(k)}_\chi  (  \phi_k u) = \phi_k f -2  \nabla \phi_k \cdot \nabla u + (\Delta_\chi \phi_k) u.
			\end{align}
			Since $\phi_k u \in \widetilde{\mathcal{D_\chi}}$, equality \eqref{Leibnitz n and k only k} holds a.~e. In particular,  for a.~e.~$x \in B_k$,  noting that $\phi_k (x) =1$, $q_1^{(k)}(x) = q_1(x)$ and the derivatives of $\phi_k$ are zero,
			\begin{align*}
				\mathcal{L_\chi} u(x) =     \mathcal{L}^{(k)}_\chi  (   u) = f(x).
			\end{align*}
			We have that $\phi_k V u \in L^1(\mu_\chi)$ since $\phi_k u \in \widetilde{\mathcal{D_\chi}}$. Then, since $k$ is arbitrary, $\mathcal{L_\chi} u = f$ a.~e.~and $Vu \in L^1_{\loc}$. Since $f \in L^2(\mu_\chi)$, $u \in \mathcal{D_\chi}$.
			
			Step 3: $\Ran(\mathcal{L_\chi} + i I) = \Ran(\mathcal{L_\chi} - i I) = L^2(\mu_\chi).$

			Let $f \in L^2(\mu_\chi)$. Since $\Ran(\mathcal{L_\chi} - iI)$ is (weakly) closed, it suffices to show that $f$ is the weak limit of a sequence of elements in $\Ran(\mathcal{L_\chi} - iI)$.
			
			For every $n \in \mathbb{N}$, since $\mathcal{L}^{(n)}_\chi  $ is selfadjoint by Theorem \ref{teoKato}, there exists $u_n \in \widetilde{\mathcal{D_\chi}}$ such that
			\begin{align*}
				[    \mathcal{L}^{(n)}_\chi   -i I]u_n = f
			\end{align*}
			and
			\begin{align*}
				\lVert f \rVert_{2,\chi}^2 &=    \lVert        [    \mathcal{L}^{(n)}_\chi   -iI ]u_n \rVert_{2,\chi}^2\\
				&= \lVert \mathcal{L}^{(n)}_\chi   u_n  \rVert_{2, \chi }^2 + \lVert u_n  \rVert_{2, \chi }^2 + \langle  -iu_n, \mathcal{L}^{(n)}_\chi   u_n \rangle + \langle \mathcal{L}^{(n)}_\chi   u_n , -iu_n  \rangle \\
				&= \lVert \mathcal{L}^{(n)}_\chi   u_n  \rVert_{2, \chi }^2 + \lVert u_n  \rVert_{2, \chi }^2.
			\end{align*}
			Thus,
			\begin{align}\label{Bounds of norms of un and Lun with f}
				\lVert u_n \rVert_{2,\chi} \leq     \lVert f \rVert_{2,\chi} \qquad    \lVert \mathcal{L}^{(n)}_\chi   u_n \rVert_{2,\chi} \leq     \lVert f \rVert_{2,\chi}.
			\end{align}
			By \eqref{LeibnizEquality} applied to $\phi_n$ and to $u_n$
			\begin{align}\label{Leibnitz with two ns}
				\mathcal{L}_\chi  (\phi_n u_n) = \phi_n \mathcal{L}_\chi u_n -2 \nabla \phi_n \cdot \nabla u_n  + (\Delta_\chi \phi_n) u_n.
			\end{align}
			Since $u_n \in\widetilde{\mathcal{ D}_\chi}$, by Proposition \ref{Local estimate prop Bn}, $(X_i \phi_n) (X_i u_n) \in L^2(\mu_\chi)$ for every $i \in \bm{\ell}$.
			Note that
			\begin{align*}
				\phi_n \mathcal{L_\chi} u_n = \phi_n \mathcal{L}^{(n)}_\chi   u_n = \phi_n (i u_n + f).
			\end{align*}
			Then \eqref{Leibnitz with two ns} becomes
			\begin{align*}
				\mathcal{    L}_\chi  (\phi_n u_n) = i\phi_n  u_n + \phi_n f -2 \nabla \phi_n \cdot \nabla u_n   + (\Delta_\chi \phi_n) u_n,
			\end{align*}
			by which
			\begin{align}\label{equality with ns in rank}
				\phi_n f -2  \nabla \phi_n \cdot \nabla u_n  + (\Delta_\chi \phi_n) u_n =     (\mathcal{L }_\chi-iI) (\phi_n u_n) \in \Ran(\mathcal{L_\chi} -iI).
			\end{align}
			Since $    \phi_n f \to_n f$ in $L^2(\mu_\chi)$, to conclude the proof  we show that, for every $i \in \bm{\ell}$,  $(X_i \phi_n) (X_i u_n)$ and $(\Delta_\chi \phi_n) u_n$ tend to $0$ weakly in $L^2(\mu_\chi)$.
			
			Consider $((X_i \phi_n) (X_i u_n))_n$ for $i \in \bm{\ell}$. We proceed as in the proof of Lemma \ref{Weak convergence of Lphin u} starting from \eqref{weakconvOfDiff}. Notice that $X_i \phi_n$ is zero outside of $B_{2n+C}\setminus B_n$ and that $u_n \in \widetilde{\mathcal{D_\chi}}$, so that Proposition \ref{Local estimate prop Bn} applies to $u$ for the operator $\mathcal{L}^{(n)}_\chi  $. Then, by the properties of $\phi_n$, by  \eqref{Bounds of norms of un and Lun with f}
			\begin{align*}
				\lVert& (X_i \phi_n) (X_i u_n) \rVert_{2,\chi} \leq \lVert X_i \phi_n \rVert_\infty \lVert X_i u_n \rVert_{L^2(B_{2n+C},\mu_\chi)} \\
				&\lesssim \frac{1}{n}     \lVert u_n \rVert_{L^2_1(B_{2n+C},\mu_\chi)}\\
				& \lesssim \frac{1}{n} \left[  \lVert  \mathcal{L}^{(n)}_\chi   u_n \rVert_{L^2(B_{4n +3C},\mu_\chi)} +C_{2n + C} \lVert u_n\rVert_{2,\chi} + (q^*(4n+3C) + 1 +M)^{1/2} \lVert  u_n \rVert_{2, \chi }\right]\\
				&\lesssim \frac{1}{n} \left[  \lVert  \mathcal{L}^{(n)}_\chi   u_n \rVert_{2,\chi}   + (q^*( 4n+3C ) + 1 +M)^{1/2} \lVert  u_n \rVert_{2, \chi }\right]\\
				&\leq \frac{1}{n} \left[  \lVert  f \rVert_{2,\chi}   + (q^*( 4n+3C ) + 1 +M)^{1/2} \lVert  f \rVert_{2, \chi }\right]\\
				&\lesssim \frac{1+ \sqrt{q^*( 4n+3C )}}{n} \lVert  f \rVert_{2,\chi}.
			\end{align*}
			As in  the proof of Lemma \ref{Weak convergence of Lphin u}, we obtain by  \eqref{Remark weak conv with dense} that  $(X_i \phi_n) (X_i u_n) \rightharpoonup_n 0$ in $L^2(\mu_\chi)$.
			We argue similarly for  $((\Delta_\chi \phi_n) u_n)_{n \in \mathbb{N}  }$. Note that by  \eqref{Bounds of norms of un and Lun with f} it is bounded in $L^2(\mu_\chi)$:
			\begin{align*}
				\lVert (\Delta_\chi \phi_n) u_n \rVert_{2,\chi} \leq \lVert \Delta_\chi \phi_n \rVert_\infty \lVert  u_n \rVert_{2,\chi} \lesssim  \lVert  f \rVert_{2,\chi}.
			\end{align*}
			Once again, since $\Delta_\chi \phi_n$ is zero outside of $B_{2n+C}\setminus B_n$,    for every $w \in C^\infty_c$, the sequence
			$$    (    \langle (\Delta_\chi \phi_n) u_n, w \rangle_{\chi} )_n$$
			is eventually zero. Whence, by  \eqref{Remark weak conv with dense}, we have $(\Delta_\chi \phi_n) u_n \rightharpoonup_n 0$ in $L^2(\mu_\chi)$. Passing to the weak limit in \eqref{equality with ns in rank}, it follows that $f \in \Ran(\mathcal{L_\chi} - iI)$. The case of $ \Ran(\mathcal{L_\chi} + iI)$ is similar.
		\end{proof}
		As mentioned before, through the proof of Theorem \ref{teoKato} we obtain extensions of the essential selfadjointness results  \cite{KatoNF:tesi, KNelsonF:tesi, KNFaris:tesi, Simon:tesi}, that is,  Theorem \ref{KatoNelsonFaris thm} below. To see this, notice that, for $p \geq 2$,
		\begin{align}\label{inclusion Lp space in local Lp space}
			L^p(\lambda) + L^\infty \subset u\text{-}L_\loc^r  + L^\infty \quad \forall r \in [1, p).
		\end{align}
		\begin{thm}\label{KatoNelsonFaris thm}
			Suppose $V$ satisfies one of the following conditions:
			\begin{itemize}
				\item $V \in L^2(\lambda) + L^\infty$, $d \leq 3$;
				\item  $V \in L^p(\lambda) + L^\infty$, $d = 4,$ $ p>2$.
			\end{itemize}
			Then, $\mathcal{L}_\chi$ is  essentially selfadjoint on $C^\infty_c$.
		\end{thm}
		\begin{proof}
			The statement is a consequence of \eqref{inclusion Lp space in local Lp space}, Lemma \ref{Lem on integrable functions in Kato} and of Proposition \ref{EstimateBesselForqconstant} together with \cite[Theorem X.17]{vonNeumann:tesi}.
		\end{proof}    Since  $L^s(\lambda) \subset  L^p(\lambda) + L^\infty$ for $s > p \geq 1$, Theorem \ref{KatoNelsonFaris thm} can be extended accordingly.
		
		Applying  Sobolev's embeddings \cite[Theorem 1.1]{TB:Sobolev Embeddings} and arguing as in the proof of Proposition \ref{EstimateBesselForqconstant}  when  \ref{condition2'} holds, by the Kato--Rellich theorem, one can actually derive a stronger result than Theorem \ref{KatoNelsonFaris thm}. Indeed, in the same assumptions on the potential, $\mathcal{L}_\chi$ is   selfadjoint on $L^2_2(\mu_\chi)$ and essentially selfadjoint on any core of $L^2_2(\mu_\chi)$.

		\subsection*{Acknowledgements}
		I am deeply grateful to my advisor, Tommaso Bruno, for introducing  me to selfadjointness of Schrödinger operators and to analysis on Lie groups,  as well as for his guidance and constant  encouragement during the development of this work. 
		\subsection*{Declaration}
		I wish to state that this work  has been carried out without the use of AI and will be part of my PhD thesis.

	\end{document}